\documentclass[reqno,12pt]{amsart}
\usepackage{amsfonts}
\usepackage{upgreek}
\usepackage{bbm}
\DeclareMathAlphabet{\mathbbl}{U}{bbold}{m}{n}
\usepackage{amsmath}
\usepackage{tikz}

\usepackage{} 
\numberwithin{equation}{section}
\usepackage{indentfirst}
 \usepackage{color}
\usepackage{amssymb}
\usepackage{mathrsfs}
\usepackage{xy}
\usepackage{hyperref}
\hypersetup{colorlinks=true,linkcolor=blue}
\xyoption{all}
\def\Ext{\mbox{\rm Ext}} \def\Hom{\mbox{\rm Hom}} \def\dim{\mbox{\rm dim}} 
\def\lr#1{\langle #1\rangle}    \def\mod{\mbox{\rm \textbf{mod}}\,}
\def\Ker{\mbox{\rm Ker}\,}   \def\im{\mbox{\rm Im}\,} \def\Coker{\mbox{\rm Coker}\,}
\def\End{\mbox{\rm End}\,}

\def\M{\mathcal{M}}\def\N{\mathcal{N}}\def\L{\mathcal{L}}\def\G{\mathcal{G}}\def\K{\mathcal{K}}\def\E{\mathcal{E}}\def\F{\mathcal{F}}\def\W{\mathcal{W}}\def\C{\mathcal{C}}
\def\Dim{\mbox{\rm \textbf{dim}}}\def\A{\mathcal{A}} \def\D{\mathcal{D}}
\def\P{\mathcal{P}}\def\I{\mathcal{I}}\def\X{\mathbb X}

\def\x{{\bf x}}

\theoremstyle{plain} 
\newtheorem{theorem}{\bf Theorem}[section]
\newtheorem{lemma}[theorem]{\bf Lemma}
\newtheorem{corollary}[theorem]{\bf Corollary}
\newtheorem{proposition}[theorem]{\bf Proposition}

\theoremstyle{definition} 
\newtheorem{definition}[theorem]{\bf Definition}
\newtheorem{remark}[theorem]{\bf Remark}
\newtheorem{example}[theorem]{\bf Example}

\newcommand{\bt}{\begin{theorem}}
\newcommand{\et}{\end{theorem}}
\newcommand{\bl}{\begin{lemma}}
\newcommand{\el}{\end{lemma}}
\newcommand{\bd}{\begin{definition}}
\newcommand{\ed}{\end{definition}}
\newcommand{\bc}{\begin{corollary}}
\newcommand{\ec}{\end{corollary}}
\newcommand{\bp}{\begin{proof}}
\newcommand{\ep}{\end{proof}}
\newcommand{\bx}{\begin{example}}
\newcommand{\ex}{\end{example}}
\newcommand{\br}{\begin{remark}}
\newcommand{\er}{\end{remark}}
\newcommand{\be}{\begin{equation}}
\newcommand{\ee}{\end{equation}}
\newcommand{\ba}{\begin{align}}
\newcommand{\ea}{\end{align}}
\newcommand{\bn}{\begin{enumerate}}
\newcommand{\en}{\end{enumerate}}
\newcommand{\bcs}{\begin{cases}}
\newcommand{\ecs}{\end{cases}}

\makeatletter
\renewcommand{\section}{\@startsection{section}{1}{0mm}
  {-\baselineskip}{0.5\baselineskip}{\bf\leftline}}
\makeatother

\begin{document}
\title[Quantum cluster algebras via Hall algebras]{Quantum cluster algebras via Hall algebras\\ associated to weighted projective lines}

\author{Changjian Fu and Haicheng Zhang}
\address{Department of Mathematics\\ SiChuan University\\ Chengdu 610064, P.~R.~China}
\email{changjianfu@scu.edu.cn (C. Fu)}
\address{Ministry of Education Key Laboratory of NSLSCS, School of Mathematical Sciences, Nanjing Normal University, Nanjing 210023, P.R.China}
\email{zhanghc@njnu.edu.cn (H. Zhang)}

%
\dedicatory{Dedicated to Professor Liangang Peng on the Occasion of his 70th Birthday}

\begin{abstract}
Let $\X$ be a weighted projective line over a finite field
with all weights odd. We introduce and study a cluster-like
Hall algebra $\mathcal {D}\mathcal {H}_{\mathbbl{\Lambda}}^{{\rm cl}}(\X)$,
defined as a quotient of the twisted Hall algebra of $\X$
by certain relations arising from its cluster category.
The resulting algebra exhibits a form of $2$-Calabi--Yau
symmetry. In particular, the Auslander--Reiten translation
induces an algebra automorphism.
Using this construction, we prove that the algebra
$\A_{\mathbbl{\Lambda}}(\X)$ introduced by Xu and Yang admits a quantum cluster
algebra structure in the sense of Berenstein and Zelevinsky.
When $\X$ has three weights, we further prove that
$\mathcal {D}\mathcal {H}_{\mathbbl{\Lambda}}^{{\rm cl}}(\X)$ is generated by
the elements corresponding to indecomposable rigid sheaves
and is isomorphic to $\A_{\mathbbl{\Lambda}}(\X)$.
As a result of independent interest, we prove that the
cluster-like Hall algebra of any acyclic quiver with an
invertible exchange matrix coincides with its composition
subalgebra. Using this result, we show that, for a weighted
projective line $\X$ of domestic type, a derived equivalence
between $\operatorname{coh}\X$ and the category of
finite-dimensional representations of an acyclic quiver of tame type
induces an algebra isomorphism between their cluster-like Hall algebras.
\end{abstract}

\maketitle
\tableofcontents


\section{Introduction}
\subsection{Background}
In their seminal paper \cite{CC}, Caldero and Chapoton provided explicit formulas for cluster variables of a cluster algebra of finite type via the data of the corresponding quiver representation category, called cluster characters,
and they asked: Can one realize a cluster algebra of finite type as a certain Hall algebra of the corresponding category $\mathcal{C}$?
Here $\mathcal{C}$ is the cluster category (cf. \cite{BMRRT}) associated with a Dynkin quiver.
 The usual Hall algebra constructions do not apply directly to $\mathcal{C}$. Caldero and Keller  \cite{CK2005} approached the question by expressing the product of the cluster characters of two objects in terms of Euler characteristics of varieties of triangles with these two objects as end terms. This multiplication formula led to their realization of cluster algebras of types ADE as ``exceptional Hall algebras" of the corresponding cluster categories. As they observed, the manner in which triangles enter the formula bears a striking resemblance to the multiplication operation defined in a dual Hall algebra.

Hubery \cite{Hubery1} used Green's formula for Hall algebras to extend the Caldero--Keller multiplication theorem to affine type. His argument proceeds by counting over finite fields and relies on the existence of Hall polynomials, which is unavailable in general for wild quivers. Following Hubery's approach, Xiao and Xu \cite{XX} established a version of Green's formula incorporating a $\mathbb C^\ast$-action and used it to prove the cluster multiplication theorem for arbitrary acyclic quivers (cf. \cite{Xu}).

In the quantum setting, the connection with Hall algebras takes a more direct form.
Hall algebra, particularly Green's formula, played an important role in the development of quantum cluster characters for acyclic valued quivers (cf. \cite{DX,Rupel2}).
 Berenstein and Rupel \cite{BR} showed that the quantum cluster character defines an algebra homomorphism from the dual Hall algebra of hereditary algebras to the associated quantum torus. Building on the  multiplication formulas established in \cite{DX}, Chen, Ding, and Xu \cite{CDX} obtained  a simple proof of this homomorphism for acyclic quivers with arbitrary geometric coefficients.

To include the initial quantum cluster variables in the image of such a homomorphism, Ding, Xu and Zhang \cite{DXZ} passed to the Hall algebra associated with the category of two-term complexes of projective modules over hereditary algebras. Their construction realizes the acyclic quantum cluster algebra with principal coefficients as a subquotient of the resulting Hall algebra. Fu, Peng and Zhang \cite{FPZ} subsequently endowed the Hall algebra with a bialgebra structure and used its comultiplication and an integration map to obtain a natural factorization of the homomorphism in \cite{DXZ}. For the multiplication formulas of quantum cluster characters and further studies on the interplay between Hall algebras and quantum cluster algebras, we refer to \cite{CDZ,Con,DSC,Fei,FuZh,Qin,XY}.
These results suggest a quantum version of the above question: Can one realize a quantum cluster algebra as a certain  Hall algebra?

In \cite{FuZh2}, we answered this question for quantum cluster algebras of acyclic quivers. Starting from a subalgebra of the derived Hall algebra of a finite-dimensional hereditary algebra, we imposed the relations arising from the associated cluster category. The resulting quotient, which we call a cluster-like Hall algebra, reflects several features of the underlying $2$-Calabi--Yau category. We proved that the exceptional subalgebra generated by the elements corresponding to all exceptional objects is isomorphic to the associated specialized quantum cluster algebra.

\subsection{Main results}

The present paper extends the construction in \cite{FuZh2} to
the category $\operatorname{coh}\X$ of coherent sheaves on a
weighted projective line $\X$ in the sense of
Geigle--Lenzing \cite{GL87}. By Happel's classification
\cite{Happel}, every connected Ext-finite hereditary abelian
category with a tilting object over an algebraically closed
field is derived equivalent either to the module category of
a finite-dimensional hereditary algebra or to the category of
coherent sheaves on a weighted projective line.
In the latter setting, the absence of nonzero projective
objects simplifies the construction of the cluster-like Hall
algebra.

Let $\X$ be a weighted projective line over a finite field
$\mathbbl{k}$. We define the cluster-like Hall algebra
$\mathcal {D}\mathcal {H}_{\mathbbl{\Lambda}}^{{\rm cl}}(\X)$ directly as a quotient
of the twisted Hall algebra of $\operatorname{coh}\X$
(see Definition~\ref{Halldef}). We give an explicit spanning set
for this algebra (see Proposition~\ref{prop:span-set}) and prove
that the Auslander--Reiten translation induces an algebra
automorphism of $\mathcal {D}\mathcal {H}_{\mathbbl{\Lambda}}^{{\rm cl}}(\X)$ (see Theorem~\ref{zmainthm}).

Our motivation comes from quantum cluster algebras arising
from cluster categories of weighted projective lines.
Let $\mathcal{C}_{\X}$ denote the cluster category of $\X$.
It was shown in \cite{BKL} that $\mathcal{C}_{\X}$ admits
a cluster structure. Thus, given a compatible pair, one can
associate with $\X$ a quantum cluster algebra in the sense
of Berenstein--Zelevinsky \cite{BZ05}. We emphasize that the
associated (quantum) cluster algebras are not acyclic in general.

Based on the approach developed in \cite{CDZ,FPZ},
Xu and Yang \cite{XY} introduced an algebra $\A_{\mathbbl{\Lambda}}(\X)$ by using quantum cluster characters,
which they called the \emph{quantum cluster algebra
associated with a weighted projective line}. More precisely, $\A_{\mathbbl{\Lambda}}(\X)$ is defined
as the subalgebra of a certain completion of a quantum torus
generated by the quantum cluster characters of all rigid
sheaves on $\X$. When $\X$ is of domestic type, they observed
that $\A_{\mathbbl{\Lambda}}(\X)$ is indeed a quantum cluster algebra in the sense
of Berenstein--Zelevinsky. However, it remained unclear
whether this was the case in general. In fact, even the
quantum Laurent phenomenon for $\A_{\mathbbl{\Lambda}}(\X)$ was unclear
(see \cite[Remark~3.12]{XY}).

As a first application of our cluster-like Hall algebra, we
prove that $\A_{\mathbbl{\Lambda}}(\X)$ indeed admits a quantum cluster algebra
structure in the sense of Berenstein--Zelevinsky
(see Theorem~\ref{thm:quantum-cluster-algebra-wpl}).
The exchange matrices are determined by the Gabriel quivers
of the endomorphism algebras of basic cluster-tilting objects
in $\mathcal{C}_\X$.
This result naturally leads us to investigate the relationship
between $\mathcal {D}\mathcal {H}_{\mathbbl{\Lambda}}^{{\rm cl}}(\X)$ and $\A_{\mathbbl{\Lambda}}(\X)$.
Let $\mathcal{C}\mathcal{H}_{\mathbbl{\Lambda}}^{\rm cl}(\X)$ denote
the composition subalgebra of
$\mathcal {D}\mathcal {H}_{\mathbbl{\Lambda}}^{{\rm cl}}(\X)$ generated by the
elements $u_\M$ for all indecomposable rigid
sheaves $\M$ on $\X$. When $\X$ has three odd weights
$p_1,p_2,p_3\geq 3$, we prove that
\[
    \mathcal{C}\mathcal{H}_{\mathbbl{\Lambda}}^{\rm cl}(\X)
    =\mathcal {D}\mathcal {H}_{\mathbbl{\Lambda}}^{{\rm cl}}(\X)
    \cong \A_{\mathbbl{\Lambda}}(\X).
\]
Consequently, the subalgebra generated by the quantum
cluster characters $X_\M$ of all coherent sheaves $\M$ on
$\X$ coincides with the corresponding specialized quantum
cluster algebra. We emphasize that none of the quantum
cluster algebras arising in this case is acyclic.
That is, this provides a Hall algebra realization of a family of non-acyclic quantum cluster algebras without
frozen variables.

Over an algebraically closed field, the two cases in
Happel's classification overlap precisely for weighted
projective lines of domestic type. This motivates us to
compare the cluster-like Hall algebras arising from the two
constructions. More precisely, let $\X$ be a weighted
projective line of domestic type over $\mathbbl{k}$.
Then there exists an acyclic quiver $Q$ of tame type such that
\[
    \D^b(\operatorname{coh}\X)
    \simeq
    \D^b(\operatorname{mod}\mathbbl{k}Q).
\]
Assuming that the exchange matrix $B(Q)$ is invertible,
we also have the cluster-like Hall algebra
$\mathcal{DH}_{\Lambda}^{\rm cl}(Q)$. We prove that the
derived equivalence induces an algebra isomorphism
\[
    \mathcal {D}\mathcal {H}_{\mathbbl{\Lambda}}^{{\rm cl}}(\X)
    \cong \mathcal{D}\mathcal{H}_{\Lambda}^{\rm cl}(Q).
\]
As an application, we show that the subalgebra generated
by the quantum cluster characters $X_\M$ of all coherent
sheaves $\M$ on $\X$ coincides with the corresponding
specialized quantum cluster algebra.

As a result of independent interest, we also prove that,
for any acyclic quiver $Q$ with an invertible exchange matrix,
the composition subalgebra of $\mathcal{D}\mathcal{H}_{\Lambda}^{\rm cl}(Q)$
coincides with the entire Hall algebra. Consequently, the
subalgebra generated by the quantum cluster characters
$X_{M\oplus I[-1]}$, where $M$ ranges over all
finite-dimensional representations of $Q$ and $I$ over
all finite-dimensional injective representations of $Q$,
coincides with the corresponding specialized quantum
cluster algebra.

\subsection{Organization}
The paper is organized as follows: we recall some preliminaries on quantum cluster algebras, derived Hall
algebras, the categories of coherent sheaves over weighted projective lines $\X$, cluster categories and the quantum cluster characters associated with $\X$ in Section 2.
In Section 3, we give an alternative cluster multiplication formula associated to coherent sheave categories, which exhibits certain symmetries similar to 2-Calabi--Yau properties of cluster categories.
In Section 4, we introduce a Hall algebra $\mathcal {D}\mathcal {H}_{\mathbbl{\Lambda}}^{{\rm cl}}(\X)$ associated to weighted projective lines $\X$, give an explicit spanning set for $\mathcal {D}\mathcal {H}_{\mathbbl{\Lambda}}^{{\rm cl}}(\X)$ and show that
the Auslander--Reiten translation induces an algebra automorphism of $\mathcal {D}\mathcal {H}_{\mathbbl{\Lambda}}^{{\rm cl}}(\X)$.
In Section 5, we show that the algebra $\mathcal{A}_{\mathbbl{\Lambda}}(\X)$ introduced by Xu--Yang \cite{XY} admits a specialized quantum cluster algebra structure in the sense of
Berenstein--Zelevinsky, and prove that the Hall algebra $\mathcal {D}\mathcal {H}_{\mathbbl{\Lambda}}^{{\rm cl}}(\X)$ is generated by
the elements corresponding to indecomposable rigid sheaves
and is isomorphic to $\A_{\mathbbl{\Lambda}}(\X)$ for a weighted projective line with three weights. In Section 6, we recall the
Hall algebra $\mathcal{DH}_\Lambda^{\rm cl}(\A)$ associated to acyclic quivers from \cite{FuZh2} and show that it coincides with its composition algebra,
and thus is isomorphic to the corresponding specialized quantum cluster algebra. In Section 7, for a weighted projective line with two weights, we establish the algebra isomorphism
between the Hall algebras $\mathcal{DH}_\Lambda^{\rm cl}(\A)$ and $\mathcal {D}\mathcal {H}_{\mathbbl{\Lambda}}^{{\rm cl}}(\X)$ using the associated derived equivalence.
Finally, in Appendix A, we prove that the algebra generated by all quantum cluster characters equals to the specialized quantum cluster algebra for any acyclic quantum cluster algebra with (principal) coefficients,
in Appendices B and C, we give some preparations for reductions of the proof of the homomorphisms of Section 7.

\subsection{Convention and Notation}
Throughout this paper, modules are assumed to be right modules,
and paths in a quiver are composed from right to left.
For a finite set $S$, denote by $|S|$ its cardinality.
Let $\mathbb{F}_q$ be a finite field with $q$ elements, and set $v=\sqrt{q}$.
For an abelian or a triangulated category $\mathcal {E}$, the Grothendieck group of $\mathcal {E}$ is denoted by $K(\mathcal {E})$; for each object $M$ in $\mathcal {E}$, denote by $[M]$ the isomorphism
class of $M$, by $\hat{M}$ the image of $M$ in $K(\mathcal {E})$, by ${\rm Aut}_{\mathcal {E}} (M)$ the automorphism group of $M$,
and by $\operatorname{add}M$ the full subcategory of $\mathcal {E}$ consisting of direct summands of finite direct sums of $M$.
We always assume that the vectors are column vectors. Denote by $\mathbb{N}$ the set of non-negative integers, and $\mathbb{N}^+$ the set of positive integers.

\section{Preliminaries}

In this section, we recall some preliminaries on quantum cluster algebras, derived Hall
algebras, the categories of coherent sheaves over weighted projective lines $\X$, cluster categories and the quantum cluster characters associated with $\X$.
\subsection{Quantum cluster algebras}\label{ss:quantum-cluster-algebras}
In this subsection, let us recall some preliminaries on quantum cluster algebras from \cite{BZ05}. Fix two positive integers $n\leq m$.

Let $\Lambda$ be an $m\times m$ skew-symmetric integral matrix, and denote by $\{{\bf e}_1,\ldots,{\bf e}_m\}$ the standard basis of $\mathbb{Z}^{m}$. Let $\mathfrak{q}$ be an indeterminate and $\mathfrak{q}^{\frac{1}{2}}$ a formal square root.
Define the {\em quantum torus} to be the $\mathbb{Q}(\mathfrak{q}^{\frac{1}{2}})$-algebra $\mathcal{T}_{\mathfrak{q},\Lambda}$ with
a distinguished basis $\{X^{\alpha}: {\alpha}\in \mathbb{Z}^{m}\}$ and the
multiplication given by
\begin{equation}\label{ljhtorus}X^{\alpha} X^{\beta}=\mathfrak{q}^{\frac{1}{2}\Lambda(\alpha,\beta)}X^{\alpha+\beta},\end{equation}
where we still denote by $\Lambda$ the skew-symmetric bilinear form on $\mathbb{Z}^{m}$ associated with the skew-symmetric matrix $\Lambda$. It is well-known that $\mathcal{T}_{\mathfrak{q},\Lambda}$ is an Ore domain, and thus is contained in its
skew-field of fractions $\mathcal{F}_{\mathfrak{q}}$. In what follows, we denote by $\mathcal{T}_{\Lambda}$ the quantum torus specialized at $\mathfrak{q}=q$.

Let $\widetilde{B}=(b_{ij})$ be an $m\times n$ integral matrix. The uper $n\times n$ submatrice of $\widetilde{B}$ is called the {\em principal part} of $\widetilde{B}$.  The pair
$(\Lambda, \widetilde{B})$ is called a {\em compatible pair} if $\Lambda\widetilde{B}=-{D_n\choose 0}$ for some diagonal matrix
$D_n=\operatorname{diag}\{d_1,\ldots, d_n\}$, where each $d_i\in\mathbb{N^+}$. An {\em initial  quantum seed} for $\mathcal{F}_{\mathfrak{q}}$ is a triple
$(\Lambda, \widetilde{B}, X)$  consisting of a compatible pair $(\Lambda,\widetilde{B})$ and the set  $X=\{X_1,\ldots,X_m\}$, where each $X_i$ denotes $X^{{\bf e}_i}$. For any $1\leq k\leq n$, one defines the {\em mutation} of $\Sigma:=(\Lambda, \widetilde{B}, X)$ in direction $k$ to obtain the new quantum seed $\mu_k(\Sigma):=(\mu_k(\Lambda),\mu_k(\widetilde{B}),\mu_k(X))$ as follows:

(1)\ $\mu_k(\Lambda)=G^{tr}\Lambda G$, where the
$m\times m$ matrix $G=(g_{ij})$ is given by
\[g_{ij}=\begin{cases}
\delta_{ij} & \text{if $j\ne k$;}\\
-1 & \text{if $i=j=k$;}\\
[b_{ik}]_{+} & \text{if $i\ne j = k$.}
\end{cases}
\]

(2)\ $\mu_k(\widetilde{B})=(b'_{ij})$ is given by
\[b'_{ij}=\begin{cases}
-b_{ij} & \text{if $i=k$ or $j=k$;}\\
b_{ij}+\frac{|b_{ik}|b_{kj}+b_{ik}|b_{kj}|}{2} & \text{otherwise.}
\end{cases}
\]

(3)\  $\mu_k(X)=\{X'_1,\cdots,X'_m\}$ is given by
\begin{align}
X_k'&=X^{\sum_{1\leq i\leq m}[b_{ik}]_{+} {\bf e}_i -{\bf e}_k}+X^{\sum_{1\leq i\leq m}[-b_{ik}]_{+} {\bf e}_i -{\bf e}_k},\nonumber\\
X_i'&=X_i ,\quad 1\leq i\neq k\leq m,\nonumber
\end{align}
where $[a]_{+}:=\max\{0,a\}$ for any integer $a$.

For any two quantum seeds, they are called
{\em mutation-equivalent}, if they can be obtained from each other
by a sequence of mutations. Given an initial quantum seed $(\Lambda, \widetilde{B}, X)$, the variables from all quantum seeds which are mutation-equivalent to $(\Lambda, \widetilde{B}, X)$ are called the {\em quantum cluster
variables}, and the quantum cluster variables $X_{n+1},\ldots,X_m$ are also called {\em frozen variables}. The {\em quantum cluster algebra} $\mathcal{A}_{\mathfrak{q}}(\Lambda,\widetilde{B})$ is defined to be the
$\mathbb{Q}(\mathfrak{q}^{\frac{1}{2}})$-subalgebra of $\mathcal{F}_{\mathfrak{q}}$ generated by all
quantum cluster variables.
A quantum seed $(\Lambda,\widetilde{B},X)$ is called
{\em acyclic} if the principal part of $\widetilde{B}$
is acyclic. A quantum cluster algebra is called
{\em acyclic} if it admits an acyclic quantum seed.

\subsection{Derived Hall algebras}
Let $\mathscr{A}$ be an $\mathbb{F}_q$-linear, hereditary, $\Hom$-finite and $\Ext$-finite abelian category. Examples of such categories are provided by the category $\A$ of finite-dimensional $\mathbb{F}_q$-representations of a finite acyclic valued quiver, and the category ${\rm Coh} \mathbb{X}$ of coherent sheaves on a weighted projective line over $\mathbb{F}_q$.
Denote by $\mathcal{D}^b(\mathscr{A})$ the bounded derived category of $\mathscr{A}$ with the suspension functor $[1]$.

For any objects $M,N, X\in \mathcal{D}^b(\mathscr{A})$, set $$\{M,N\}:=\prod\limits_{i>0}|\Hom_{\mathcal{D}^b(\mathscr{A})}(M[i],N)|^{(-1)^i}$$ and denote by $\Hom_{\mathcal{D}^b(\mathscr{A})}(M,N)_X$ the subset of $\Hom_{\mathcal{D}^b(\mathscr{A})}(M,N)$ consisting of the morphisms $f: M\to N$ whose cone is isomorphic to $X$. According to \cite{Toen2006,XiaoXu}, for any objects $X,Y,L\in \mathcal{D}^b(\mathscr{A})$, we have
$$\frac{|\Hom_{\mathcal{D}^b(\mathscr{A})}(L,X)_{Y[1]}|}{|{\rm Aut}_{\mathcal{D}^b(\mathscr{A})}(X)|}\cdot\frac{\{L,X\}}{\{X,X\}}=
\frac{|\Hom_{\mathcal{D}^b(\mathscr{A})}(Y,L)_{X}|}{|{\rm Aut}_{\mathcal{D}^b(\mathscr{A})}(Y)|}\cdot\frac{\{Y,L\}}{\{Y,Y\}}=:F_{X,Y}^L.$$
The derived Riedtmann--Peng formula (cf. \cite{XiaoXu2,WWZ}) states
\begin{equation*}
F_{X,Y}^L=\frac{|\Ext^1_{\mathcal{D}^b(\mathscr{A})}(X,Y)_{L}|}{|\Hom_{\mathcal{D}^b(\mathscr{A})}(X,Y)|}\cdot\frac{1}{\{X,Y\}}\cdot\frac{|{\rm Aut}_{\mathcal{D}^b(\mathscr{A})}(L)|}{|{\rm Aut}_{\mathcal{D}^b(\mathscr{A})}(X)||{\rm Aut}_{\mathcal{D}^b(\mathscr{A})}(Y)|}\cdot\frac{\{L,L\}}{\{X,X\}\{Y,Y\}},
\end{equation*}
where $\Ext^1_{\mathcal{D}^b(\mathscr{A})}(X,Y)_{L}:=\Hom_{\mathcal{D}^b(\mathscr{A})}(X,Y[1])_{L[1]}$. In particular, if $X,Y,L\in\mathscr{A}$, we have
$$F_{XY}^{L}=\frac{|\Ext^1_{\mathscr{A}}(X,Y)_{L}|}{|\Hom_{\mathscr{A}}(X,Y)|}\cdot \frac{|{\rm Aut}_{\mathscr{A}}(L)|}{|{\rm Aut}_{\mathscr{A}}(X)||{\rm Aut}_{\mathscr{A}}(Y)|},$$
which is the Hall number used in defining Hall algebras of abelian categories (cf. \cite{R90,R90a}).

The (Drinfeld dual) {\em derived Hall algebra} $\mathcal {D}\mathcal {H}(\mathscr{A})$ of $\mathcal{D}^b(\mathscr{A})$ is the $\mathbb{Q}(v)$-linear space with the basis $\{u_{[X]}~|~X\in \mathcal{D}^b(\mathscr{A})\}$ and the multiplication defined by
$$u_{[X]}\diamond  u_{[Y]}=\sum\limits_{[L]}H_{X,Y}^Lu_{[L]},$$ where
$$H_{X,Y}^L=\frac{|\Ext^1_{\mathcal{D}^b(\mathscr{A})}(X,Y)_{L}|}{|\Hom_{\mathcal{D}^b(\mathscr{A})}(X,Y)|}\cdot\frac{1}{\{X,Y\}}.$$

Throughout the paper, for simplicity of notation, we may write $u_X$ as $u_{[X]}$ for any object $X\in \mathcal{D}^b(\mathscr{A})$.
For any objects $M,N \in \mathscr{A}$, set $$\lr{M,N}:=\dim_{\mathbb{F}_q}\Hom_{\mathscr{A}}(M,N)-\dim_{\mathbb{F}_q}\Ext^1_{\mathscr{A}}(M,N),$$
and it descends to give a bilinear form
$$\lr{\cdot ,\cdot }: K(\mathscr{A})\times K(\mathscr{A})\longrightarrow \mathbb{Z},$$ known as the \emph{Euler form}.
For any objects ${X},{Y}\in \mathcal{D}^b(\mathscr{A})$, define
\begin{equation*}
\lr{{X},{Y}}:=\sum\limits_{i\in\mathbb{Z}}(-1)^i\dim_{\mathbb{F}_q}\Hom_{\mathcal{D}^b(\mathscr{A})}({X},{Y}[i]),
\end{equation*}
and it descends to give a bilinear form on the Grothendieck group of $\mathcal{D}^b(\mathscr{A})$. Moreover, this bilinear form coincides with the Euler form of $K(\mathscr{A})$ over the objects in $\mathscr{A}$. In particular, for any $M,N\in\mathscr{A}$ and $i,j\in\mathbb{Z}$, we have that $\lr{M[i],N[j]}=(-1)^{i-j}\lr{M,N}$.

The \emph{twisted derived Hall algebra} $\mathcal {D}\mathcal {H}_{q}(\mathscr{A})$ is the same space as $\mathcal {D}\mathcal {H}(\mathscr{A})$, but with the twisted multiplication defined by
\begin{equation}u_{X}\ast u_{Y}=q^{\lr{{X},{Y}}} u_{X}\diamond u_{Y}\end{equation}
for any ${X},{Y}\in \mathcal{D}^b(\mathscr{A})$. It is easy to see that \begin{equation*}u_{M[i]}\ast u_{N[i+1]}=u_{M[i]\oplus N[i+1]}\end{equation*}
for any $M,N\in\mathscr{A}$ and $i\in\mathbb{Z}$.
Given objects $M,N,X,Y\in\mathscr{A}$, we set
$$_X\Hom_{\mathscr{A}}(M,N)_Y:=\{f: M\rightarrow N~|~\Ker f\cong X~\text{and}~\Coker f\cong Y\}.$$
\begin{proposition}{\rm(\cite{Toen2006})}\label{twistderived}
The twisted derived Hall algebra $\mathcal {D}\mathcal {H}_q(\mathscr{A})$ is an associative unital algebra generated by the elements in $\{u_{M[i]}~|~M\in\mathscr{A},~i\in \mathbb{Z}\}$ and the following relations for any $M, N\in\mathscr{A}:$
\begin{flalign}
&u_{M[i]}\ast u_{N[i]}=q^{\lr{M,N}}\sum\limits_{[L]}{\frac{{|\Ext_\mathscr{A}^1{{(M,N)}_L}|}}{{|\Hom_\mathscr{A}(M,N)|}}}u_{L[i]},~i\in\mathbb{Z};\\
&u_{M[i+1]}\ast u_{N[i]}=q^{-\lr{M,N}}\sum\limits_{[X],[Y]}|{}_X\Hom_{\mathscr{A}}(M,N)_Y| u_{Y[i]}\ast u_{X[i+1]},~i\in\mathbb{Z};\label{ydchgx}\\
&u_{M[i]}\ast u_{N[j]}=q^{(-1)^{i-j}\lr{M,N}} u_{N[j]}\ast u_{M[i]},~i-j>1.
\end{flalign}
\end{proposition}

\subsection{Weighted projective lines}
Let $\mathbbl{k}$ be a finite field. Fix a positive integer $s$ such that $2\leq s\leq |\mathbbl{k}|$ and let $\mathbf{p}=(p_1,\ldots, p_s)$ with each $p_i\in \mathbb{N}^+$. Let $\underline{\mathbf{\lambda}}=\{\mathbf{\lambda}_1,\ldots, \mathbf{\lambda}_s\}$ be a collection of distinguished closed points (of degree one) on
the projective line $\mathbb{P}_{\mathbbl{k}}^1$, normalized such that $\mathbf{\lambda}_1=\infty,\mathbf{\lambda}_2=0,\mathbf{\lambda}_3=1$.
 Set \[\mathbf{S}(\mathbf{p},\underline{\mathbf{\lambda}}):=\mathbbl{k}[X_1,\ldots, X_s]/I(\mathbf{p},\underline{\mathbf{\lambda}}),\] where $I(\mathbf{p},\underline{\mathbf{\lambda}})$ is the ideal generated by $X_i^{p_i}-(X_2^{p_2}
 -\mathbf{\lambda}_iX_1^{p_1})$ for all $3\leq i\leq s$.
 Denote by $L(\mathbf{p})$ the rank one abelian group generated by $\vec{x}_1,\ldots, \vec{x}_s$ with relations $p_1\vec{x}_1=\cdots=p_s\vec{x}_s=:\vec{c}$. The algebra $\mathbf{S}(\mathbf{p},\underline{\mathbf{\lambda}})$ is $L(\mathbf{p})$-graded by setting
  $\deg X_i=\vec{x}_i$ for each $1\leq i\leq s$.
 The {\it weighted projective line} $\mathbb{X}:=\mathbb{X}_{\mathbf{p},\underline{\mathbf{\lambda}}}$  is the set of all non-maximal prime homogeneous ideals of $\mathbf{S}(\mathbf{p},\underline{\mathbf{\lambda}})$.

 The category ${\rm Coh} \mathbb{X}$ of coherent sheaves over $\mathbb{X}$ is defined as the quotient category
 \[{\rm Coh} \mathbb{X}:=\mod^{L(\mathbf{p})} \mathbf{S}(\mathbf{p},\underline{\mathbf{\lambda}})/\mod_0^{L(\mathbf{p})}\mathbf{S}(\mathbf{p},\underline{\mathbf{\lambda}}),
 \]
 where $\mod^{L(\mathbf{p})} \mathbf{S}(\mathbf{p},\underline{\mathbf{\lambda}})$ is the category of finitely generated $L(\mathbf{p})$-graded $\mathbf{S}(\mathbf{p},\underline{\mathbf{\lambda}})$-modules and $\mod_0^{L(\mathbf{p})}\mathbf{S}(\mathbf{p},\underline{\mathbf{\lambda}})$ is the full subcategory of finite-length  modules. The category  ${\rm Coh} \mathbb{X}$ is a $\mathbbl{k}$-linear, hereditary, $\Hom$-finite and $\Ext$-finite abelian category (cf. \cite[Section 2.2]{GL87}).  We remark that ${\rm Coh}\mathbb{X}$ does not have nonzero projective objects.

 For each sheaf $\mathcal{E}$ and $\vec{x}\in L(\mathbf{p})$, denote by $\mathcal{E}(\vec{x})$ the grading shift of $\mathcal{E}$ with respective to $\vec{x}$. The free module $\mathbf{S}(\mathbf{p},\underline{\mathbf{\lambda}})$ gives the structure sheaf $\mathcal{O}$, and each line bundle is given by the grading shift $\mathcal{O}(\vec{x})$ for a unique $\vec{x}\in L(\mathbf{p})$.
The category ${\rm Coh}\mathbb{X}$ admits the Serre duality of the form
 \[{\rm D} \Ext^1
 (\mathcal{E},\mathcal{F}) = \Hom(\mathcal{F},\mathcal{E}(\vec{w})),
 \]
 where $\vec{w}:=(s-2)\vec{c}-\sum_{i=1}^{s}\vec{x}_i$ and ${\rm D}=\Hom_\mathbbl{k}(-,\mathbbl{k})$. Equivalently, ${\rm Coh} \mathbb{X}$ has almost split sequences, and the AR-translation (Auslander--Reiten translation) $\uptau$ is an automorphism  given by the grading shift with respective to $\vec{w}$.

 Denote by ${\rm Vect}\X$ the full subcategory of ${\rm Coh}\mathbb{X}$ consisting of vector bundles, i.e. torsion-free sheaves, and by ${\rm Coh}_0\mathbb{X}$  the full subcategory consisting of sheaves of finite length, i.e. torsion sheaves.
 Each coherent sheaf is the direct sum of a vector bundle and a finite-length sheaf. Each vector bundle has a finite filtration by line bundles and there is no nonzero morphism from ${\rm Coh}_0\mathbb{X}$ to ${\rm Vect}\X$.  Denote  the weight function associated with $\X$ by
 \[{\bf p}_{\underline{\lambda}}:\mathbb{P}_\mathbbl{k}^1\to \mathbb{N},~ {\bf p}_{\underline{\lambda}}(\mu)=\begin{cases}
 p_i& \text{if $\mu=\lambda_i$ for some $i$,}\\ 1 &\text{else.}
 \end{cases}
 \]
\begin{proposition}~\textup{(\cite[Proposition 2.5]{GL87})}~\label{p:structure-finite}
 The category ${\rm Coh}_0 \mathbb{X}$ is an exact abelian, uniserial subcategory of ${\rm Coh}\mathbb{X}$ which is stable under AR-translation. The components of the Auslander--Reiten quiver of ${\rm Coh}_0\mathbb{X}$ form a family of pairwise orthogonal standard tubes $(\mathcal{T}_{\mu})_{\mu\in\mathbb{P}_{\mathbbl{k}}^1}$, where each tube $\mathcal{T}_{\mu}$ has  rank ${\bf p}_{\underline{\lambda}}(\mu)$. Moreover, for each $\mu\in \mathbb{P}_{\mathbbl{k}}^1\backslash\{\mathbf{\lambda}_1,\ldots, \mathbf{\lambda}_{s}\}$, $\mathcal{T}_\mu$ is equivalent to the category ${\rm rep}_{\mathbbl{k}_\mu}^{\rm nil} \widetilde{A}_0^{(1)}$ of finite-dimensional nilpotent representations of the Jordan quiver over the residue field $\mathbbl{k}_{\mu}$, and $\mathcal{T}_{\lambda_i}$ is equivalent to the category ${\rm rep}_{\mathbbl{k}}^{\rm nil} \widetilde{A}_{p_i-1}^{(1)}$ of finite-dimensional nilpotent representations of the cyclic quiver $\widetilde{A}_{p_i-1}^{(1)}$ over $\mathbbl{k}$.
 	\end{proposition}

    For each $\mu\in \mathbb{P}_{\mathbbl{k}}^1\backslash\{\mathbf{\lambda}_1,\ldots, \mathbf{\lambda}_{s}\}$, denote by $\mathcal{S}_\mu$ the unique simple torsion sheaf (called ordinary simple sheaf) supported on $\mu$.
  For each $1\leq i\leq s$ and $1\leq j\leq p_i$, denote by $\mathcal{S}_{ij}$ the simple torsion sheaf (called exceptional simple sheaf) corresponding to the
  simple module on the $j$-th vertex of $\widetilde{A}_{p_i-1}^{(1)}$.
  \begin{lemma}\textup{(\cite{GL87})}\label{lem:rank-grothen-group-cohx}
      Fix a $\mu\in \mathbb{P}_{\mathbbl{k}}^1\backslash\{\mathbf{\lambda}_1,\ldots, \mathbf{\lambda}_{s}\}$, the Grothendieck group $K({\rm Coh}\mathbb{X})$ of ${\rm Coh}\mathbb{X}$ is a free abelian group with a basis $\{\hat{\mathcal{O}},\hat{\mathcal{S}}_\mu, \hat{\mathcal{S}}_{ij}\mid 1\leq i\leq s, 2\leq j\leq p_i\}$.
  \end{lemma}

The {\em rank function} ${\rm rk}:K({\rm Coh}\X)\to \mathbb{Z}$ is the $\mathbb{Z}$-linear function uniquely determined by ${\rm rk}\,\mathcal{\hat{O}}(\vec{x})=1$ for any $\vec{x}\in L(\mathbf{p})$. For each coherent sheaf $\mathcal{E}$, we write
${\rm rk}\, \mathcal{E}$ as ${\rm rk}\,\mathcal{\hat{E}}$. The following has been established in \cite[Corollary 1.8.2]{GL87}.
\begin{lemma}
    For each $\mathcal{E}\in {\rm Coh}\X$ and $\vec{x}\in L(\mathbf{p})$, we have ${\rm rk}\, \mathcal{E}={\rm rk}\, \mathcal{E}(\vec{x})$. Moreover, $\mathcal{E}\in {\rm Coh}_0\X$ if and only if ${\rm rk}\, \mathcal{E}=0$. In addition, if $\mathcal{E}$ is indecomposable, then $\mathcal{E}$ is a line bundle if and only if ${\rm rk}\, \mathcal{E}=1$.
\end{lemma}

Let $p = \text{lcm}(p_1,\ldots,p_s)$ be  the least common multiple of
$p_1, \ldots, p_s$. The {\em genus} $g_{\mathbb{X}}$ of $\mathbb{X}$ is defined as
\[
g_{\mathbb{X}}=1+\frac{1}{2}((s-2)p-\sum_{i=1}^{s}\frac{p}{p_i}.
\]
A weighted projective line $\mathbb{X}$ of genus $g_\mathbb{X} < 1$ ($g_\mathbb{X} = 1$, resp. $g_\mathbb{X} > 1$) is said to be of {\em domestic} ({\em tubular}, resp. {\em wild}) type. The domestic types are, up to permutation, $(p, q)$ with $p,q \geq  1$, $(2,2,n)$ with $n \geq 2$, $(2,3,3)$, $(2,3,4)$ and $(2,3,5)$, whereas the
tubular types are, up to permutation, $(2,2,2,2)$, $(3,3,3)$, $(2,4,4)$ and $(2,3,6)$.

 Recall that an object $\mathcal {T}\in {\rm Coh}\mathbb{X}$ is a {\em tilting object} if $\Ext^1({\mathcal {T}},{\mathcal {T}})=0$ and for $\mathcal {X}\in {\rm Coh}\mathbb{X}$ satisfying $\Hom({\mathcal {T}},\mathcal{X})=0=\Ext^1({\mathcal {T}},\mathcal{X})$, we have that $\mathcal{X}\cong 0$.
 The category ${\rm Coh}\mathbb{X}$ admits a basic tilting object
 \[
 {\mathcal {T}}_{\text{can}}:=\mathcal{O}\oplus \mathcal{O}(\vec{c})\bigoplus (\bigoplus_{i=1}^{s}\bigoplus_{k_i=1}^{p_i-1}\mathcal{O}(k_i\vec{x}_i))
 \]
 and every basic tilting object has the same number of indecomposable direct summands.
 It is worth mentioning that a weighted projective line of domestic type is derived equivalent to a finite-dimensional hereditary algebra of tame type, whereas weighted projective
lines of tubular type or wild type are never derived equivalent to finite-dimensional
hereditary algebras. Moreover, if $\mathbb{X}$ is a weighted projective line of type $(p,q)$, then the endomorphism algebra $\End({\mathcal {T}}_{\text{can}})$ is hereditary and its Gabriel quiver is an acyclic quiver of the type $\widetilde{A}_{p,q}$.

\subsection{Cluster categories and cluster-tilting objects}
The AR-translation $\uptau:\operatorname{Coh}\mathbb{X}\to \operatorname{Coh}\mathbb{X}$ extends to the AR-translation of $\mathcal{D}^b(\operatorname{Coh}\mathbb{X})$, which we still denote by $\uptau$.
The cluster category $\mathcal{C}_{\mathbb{X}}$ is defined as the orbit category
\[
\mathcal{C}_{\mathbb{X}}:=\mathcal{D}^b(\operatorname{Coh}\mathbb{X})/\uptau^{-1}\circ [1],
\]
which is a $2$-Calabi--Yau triangulated category (cf. \cite{Keller}). Note that $\operatorname{Coh}\X$ contains no nonzero projective objects. It follows that
there is a bijection between the isoclasses of indecomposable objects of $\operatorname{Coh}\mathbb{X}$ and the isoclasses of indecomposable objects
of $\mathcal{C}_{\mathbb{X}}$, which induces a bijection between the isoclasses of basic tilting sheaves of $\operatorname{Coh}\mathbb{X}$
and the isoclasses of basic cluster-tilting objects of $\mathcal{C}_{\mathbb{X}}$, (cf. \cite[Prop. 3.4]{BMRRT}, \cite[Prop. 2.3]{BKL}).
Recall that an object $\mathcal{M}$ is a {\em cluster-tilting } object of $\mathcal{C}_{\mathbb{X}}$ provided that
$\Ext^1_{\mathcal{C}_{\mathbb{X}}}(\M,\M)=0$ and if $\mathcal{X} \in \mathcal{C}_{\mathbb{X}}$ satisfies that
$\Ext^1_{\mathcal{C}_{\mathbb{X}}}(\M,\mathcal{X})=0$, then $\mathcal{X}\in \operatorname{add} \M$. Set $m:=2+\sum_{i=1}^s(p_i-1)$. Then every basic cluster-tilting object of $\mathcal{C}_\X$ has exactly $m$ indecomposable direct summands.

Let $\mathcal{T}=\bigoplus_{i=1}^m\mathcal{T}_i$ be a basic
cluster-tilting object in $\mathcal{C}_{\mathbb{X}}$.
For each $1\leq k\leq m$, there exists a unique (up to isomorphism)
indecomposable sheaf $\mathcal{T}_k^\ast\not\cong\mathcal{T}_k$
such that
\[
\mu_k(\mathcal{T}):=
(\bigoplus_{i\neq k}\mathcal{T}_i)
\oplus\mathcal{T}_k^\ast
\]
is again a basic cluster-tilting object, called the {\em mutation
of $\mathcal{T}$ at $\mathcal{T}_k$}. We refer to $\mathcal{T}_k$ and $\mathcal{T}_k^\ast$
as the two complements of $\bigoplus_{i\neq k}\mathcal{T}_i$. The pair $(\mathcal{T}_k,\mathcal{T}_k^\ast)$ is determined by the following exchange triangles
\begin{align*}
\mathcal{T}^\ast_k\xrightarrow{f}\L\xrightarrow{g}\mathcal{T}_k\to \Sigma\mathcal{T}_k~~\text{and}~~
\mathcal{T}_k\xrightarrow{f'}\L'\xrightarrow{g'}\mathcal{T}_k^\ast\to \Sigma\mathcal{T}_k^\ast,
\end{align*}
where $\L,\L'\in \operatorname{add} \bigoplus_{i\neq k}\mathcal{T}_i$, $f,f'$ are left $\operatorname{add} \bigoplus_{i\neq k}\mathcal{T}_i$-approximations  and $g,g'$ are right $\operatorname{add} \bigoplus_{i\neq k}\mathcal{T}_i$-approximations.

The {\em cluster-tilting graph} of $\mathcal{C}_\X$ has as vertices the isoclasses of basic
cluster-tilting objects of $\mathcal{C}_\X$ , while two vertices $\mathcal{T}$ and $\mathcal{T}'$ are connected by an edge if and only if $\mathcal{T}'$ is a mutation of $\mathcal{T}$ at some indecomposable direct summand. The following connectedness result for cluster categories of weighted projective lines was established in \cite{FG} over algebraically closed fields and subsequently extended to finite fields in \cite{XY}.
\begin{theorem}\label{thm:cluster-tilting-graph}
    The cluster-tilting graph of $\mathcal{C}_\X$ is connected.
\end{theorem}

For a basic cluster-tilting object
$\mathcal{T}=\bigoplus_{i=1}^m\mathcal{T}_i$, let
$Q_\mathcal{T}$ denote the Gabriel quiver of the endomorphism
algebra ${\rm End}_{\mathcal{C}_\X}(\mathcal{T})$.
We identify the vertex set of $Q_\mathcal{T}$ with
$\{\mathcal{T}_1,\ldots,\mathcal{T}_m\}$, and the number
of arrows from $\mathcal{T}_i$ to $\mathcal{T}_j$ equals the dimension of the space of irreducible morphisms
\[
\operatorname{Irr}
(\mathcal{T}_i,\mathcal{T}_j):=\operatorname{rad}(\mathcal{T}_i,\mathcal{T}_j)/\operatorname{rad}^2(\mathcal{T}_i,\mathcal{T}_j),
\]
where $\operatorname{rad}$ denotes the radical of $\operatorname{add}\mathcal{T}$.
It is known that $Q_{\mathcal{T}}$ has neither loops nor
$2$-cycles (cf. \cite{BKL}). Let $\mathbb{B}_{\mathcal{T}}=(b_{ij})\in M_m(\mathbb{Z})$ be the skew-symmetric matrix associated with $Q_{\mathcal{T}}$,
which is defined by
$b_{ij}=c_{ji}-c_{ij}$ for any $1\leq i,j\leq m$,
where $c_{ij}$ denotes the number of arrows from
$\mathcal{T}_i$ to $\mathcal{T}_j$ in $Q_{\mathcal{T}}$.
\begin{proposition}\textup{(\cite{BKL})}\label{prop:mutation-quiver-wpl}
    Let $\mathcal{T}=\bigoplus_{i=1}^m\mathcal{T}_i$ be a basic cluster-tilting object of $\mathcal{C}_\X$ and $\mu_k(\mathcal{T})$ the mutation of $\mathcal{T}$ at $\mathcal{T}_k$. Then $\mathbb{B}_{\mu_k(\mathcal{T})}=\mu_k(\mathbb{B}_{\mathcal{T}})$.
\end{proposition}

\subsection{$\mathbbl{\Lambda}$-twisted Hall algebras of weighted projective lines}\label{ss:twisted-hall-algebra}
Let $\mathbb{X}$ be a weighted projective line over $\mathbbl{k}$ associated with $(\mathbf{p},\underline{\mathbf{\lambda}})$. Recall that the Grothendieck group $K({\rm Coh}\mathbb{X})$ of ${\rm Coh}\mathbb{X}$ is a free abelian group of rank $m=2+\sum_{i=1}^{s}(p_i-1)$, and by Lemma \ref{lem:rank-grothen-group-cohx}, it has a basis $\{\hat{\mathcal{O}},{\hat{\mathcal{S}}_\mu}, \hat{\mathcal{S}}_{ij}\mid 1\leq i\leq s, 2\leq j\leq p_i\}$, where $\mu\in \mathbb{P}_{\mathbbl{k}}^1\backslash\{\lambda_1,\ldots, \lambda_{s}\}$,  and for any $\mathcal {X}\in{\rm Coh}\mathbb{X}$, the decomposition vector of $\widehat{\mathcal {X}}\in K({\rm Coh}\mathbb{X})$ under this basis is called the {\em dimension vector} of $\mathcal {X}$. Thus, we may identify $K({\rm Coh}\mathbb{X})$ with $\mathbb{Z}^m$. For any $\mathcal {X}\in{\rm Coh}\mathbb{X}$, we use the corresponding lowercase boldface letter ${\bf x}$ to denote its dimension vector. Denote by $\lr{-,-}$ the Euler form on the Grothendieck group $K({\rm Coh}\mathbb{X})$ defined by
\[
\lr{\mathcal{M,\mathcal{N}}}=\dim_\mathbbl{k}\Hom(\mathcal{M},\mathcal{N})-\dim_\mathbbl{k}\Ext^1(\mathcal{M},\mathcal{N})
\]
for any $\mathcal{M},\mathcal{N}\in {\rm Coh}\mathbb{X}$.

Let $\mathbb{X}$ be a weighted projective line over $\mathbb{F}_{q}$ associated with $(\mathbf{p},\underline{\mathbf{\lambda}})$, and
$\mathbb{E}:=\mathbb{E}(\mathbf{p},\underline{\lambda})$ be the matrix of its Euler form $\lr{-,-}$ with respect to the basis $\{\hat{\mathcal{O}},\hat{\mathcal{S}}_\mu, \hat{\mathcal{S}}_{ij}\mid 1\leq i\leq s, 2\leq j\leq p_i\}$.
Set $\mathbb{B}:=\mathbb{B}(\mathbf{p},\underline{\lambda})=\mathbb{E}^{\rm tr}-\mathbb{E}$. It is known that $\mathbb{B}$ is invertible if and only if all $p_i$, $1\leq i\leq s$, are odd.
Thus, if $\mathbb{B}$ is not invertible, i.e. there is an integer $i$ such that $p_i$ is even, then by changing all even integers $p_i$ to $p_i+1$ we obtain $(\mathbf{p}',\underline{\lambda})$ such that $\mathbb{B}(\mathbf{p}',\underline{\lambda})$ is invertible (cf. \cite[Section 3.1]{XY}).
Thus, there is a positive integer $d$ such that $\mathbbl{\Lambda}:=-d\mathbb{B}^{-1}$ is a skew-symmetric integral matrix.

In what follows, fix a positive integer $d$ and let $\mathbb{X}$ be a weighted projective line over $\mathbb{F}_{q^d}$ associated with $(\mathbf{p},\underline{\mathbf{\lambda}})$ such that $\mathbb{B}:=\mathbb{B}(\mathbf{p},\underline{\lambda})=\mathbb{E}^{\rm tr}-\mathbb{E}$ is invertible and $\mathbbl{\Lambda}:=-d\mathbb{B}^{-1}$ is a skew-symmetric integral matrix, where $\mathbb{E}$ is the matrix of the
Euler form defined by
\[\lr{\mathcal{M},\mathcal{N}}=\dim_{\mathbb{F}_{q^d}}\Hom(\mathcal{M},\mathcal{N})-\dim_{\mathbb{F}_{q^d}}\Ext^1(\mathcal{M},\mathcal{N}),~~\forall~\mathcal{M},\mathcal{N}\in{\rm Coh}\mathbb{X}.\]

For the sake of simplicity of notation, we introduce the following
\begin{enumerate}
    \item[$\bullet$] $\mathcal{C}_d:=\mathcal{C}_{\mathbb{F}_{q^d}}$ for the category of coherent sheaves of $\mathbb{X}$ over $\mathbb{F}_{q^d}$;
    \item[$\bullet$] $\lr{-,-}_d$ for the Euler form over $\mathbb{F}_q$, i.e.,
    \[\lr{\mathcal{M},\mathcal{N}}_d=\dim_{\mathbb{F}_q}\Hom(\mathcal{M},\mathcal{N})-\dim_{\mathbb{F}_q}\Ext^1(\mathcal{M},\mathcal{N}),~~\forall~\mathcal{M},\mathcal{N}\in\mathcal{C}_d.\]
    \item[$\bullet$] $[\mathcal{M},\mathcal{N}]^0=\dim_{\mathbb{F}_q}\Hom(\mathcal{M},\mathcal{N})$ and $[\mathcal{M},\mathcal{N}]^1=\dim_{\mathbb{F}_q}\Ext^1(\mathcal{M},\mathcal{N})$, $\forall~\mathcal{M},\mathcal{N}\in\mathcal{C}_d$.
    \item[$\bullet$] $\mathbf{x}^\ast:=\mathbb{E}^{\rm tr}\mathbf{x}$ and $^\ast\mathbf{x}:=\mathbb{E}\mathbf{x}$ for any $\mathcal{X}\in\mathcal{C}_d$.
\end{enumerate}
Note that if $\mathbb{E}_d$ is the matrix of the Euler form $\lr{-,-}_d$ with respect to $\{\hat{\mathcal{O}},\hat{\mathcal{S}}_\mu, \hat{\mathcal{S}}_{ij}\mid 1\leq i\leq s, 2\leq j\leq p_i\}$, then $\mathbb{E}_d=d\mathbb{E}$.

\begin{lemma}\label{tauyl}
For any $\M,\N\in{\rm Coh}\mathbb{X}$, we have that $\lr{{\bf m},\uptau{\bf n}}=-\lr{{\bf n},{\bf m}}$, ${^*\uptau{\bf n}}=-{\bf n}^*$ and $(\uptau^{-1}{\bf n})^*=-{^*{\bf n}}$.
\end{lemma}
\begin{proof}
Using the Auslander--Reiten formulas
\begin{flalign*}
{\rm D}\Hom(\M,\uptau\N)\cong\Ext^1(\N,\M)~\text{and}~{\rm D}\Ext^1(\M,\uptau\N)\cong\Hom(\N,\M),
\end{flalign*}
we get the first equality.  Then the
second, third equalities follow from the first one.
\end{proof}

\begin{lemma}{\rm(\cite{FPZ,XY})}\label{sjishu} For any $\alpha,\beta\in\mathbb{Z}^m$, the following equations hold:
\begin{itemize}
\item[$(1)$]$\mathbbl{\Lambda}(\mathbb{B}\alpha,\mathbb{E}\beta)=\lr{\alpha,\beta}_d$;~~$(2)$~~$\mathbbl{\Lambda}(\mathbb{B}\alpha,\mathbb{E}^{\rm tr}\beta)=\lr{\beta,\alpha}_d$;
\item[$(3)$]$\mathbbl{\Lambda}(\mathbb{B}\alpha,\mathbb{B}\beta)=\lr{\beta,\alpha}_d-\lr{\alpha,\beta}_d$;~~$(4)$~~$\mathbbl{\Lambda}(\alpha^\ast,\beta^\ast)=\mathbbl{\Lambda}({^\ast\alpha},{^\ast}\beta)$.
\end{itemize}\end{lemma}

The {\em $\mathbbl{\Lambda}$-twisted Hall algebra} $\mathcal{H}_{\mathbbl{\Lambda}}(\mathcal{C}_{d})$ of $\X$ is the $\mathbb{Q}(v)$-space with a basis $\{u_{\mathcal{M}}\mid \mathcal{M}\in\mathcal{C}_{d}\}$ and the multiplication defined by
\begin{equation}\label{eq:hall-multiplication}
u_{\mathcal{M}}\star u_{\mathcal{N}}=v^{{\mathbbl{\Lambda}}(\mathbf{m}^\ast,\mathbf{n}^\ast)+2\lr{\mathbf{m},\mathbf{n}}_d}\sum_{[\mathcal{L}]}\frac{|\Ext^1(\mathcal{M},\mathcal{N})_{\mathcal{L}}|}{|\Hom(\mathcal{M},\mathcal{N})|}u_{\mathcal{L}}.
\end{equation}
By Lemma \ref{tauyl} and \ref{sjishu}, we have
\begin{equation}\lr{\uptau{\bf m},\uptau{\bf n}}_d=\lr{{\bf m},{\bf n}}_d~\text{and}~\mathbbl{\Lambda}(({\uptau}{\bf m})^\ast,({\uptau}{\bf n})^\ast)=\mathbbl{\Lambda}({\bf m}^\ast,{\bf n}^\ast)\end{equation}
for any $\mathcal{M},\mathcal{N}\in \mathcal{C}_{d}$. Thus, it is easy to see that the AR-translation ${\uptau}$ of $\mathcal{C}_{d}$ gives an algebra automorphism of $\mathcal{H}_{\mathbbl{\Lambda}}(\mathcal{C}_{d})$.

\subsection{Quantum cluster characters for ${\rm Coh}\mathbb{X}$}

Let $\mathfrak{q}$ be an indeterminate.
Recall that the quantum torus $\mathcal{T}_{\mathfrak{q},\mathbbl{\Lambda}}$ is the $\mathbb{Q}(\mathfrak{q}^{\frac{1}{2}})$-algebra  with
a distinguished basis $\{X^{\alpha}\mid {\alpha}\in \mathbb{Z}^{m}\}$ and the
multiplication defined by
\begin{equation*}X^{\alpha} X^{\beta}=\mathfrak{q}^{\frac{1}{2}\mathbbl{\Lambda}(\alpha,\beta)}X^{\alpha+\beta}.\end{equation*}
In what follows, we denote by $\mathcal{T}_{\mathbbl{\Lambda}}$ the quantum torus specialised at $\mathfrak{q}=q$. Denote by $\hat{\mathcal{T}}_{\mathbbl{\Lambda}}$ the following completion of ${\mathcal{T}}_{\mathbbl{\Lambda}}$:
\[
\mathbb{Q}(v)[X^{\mathbf{b}_1},X^{-\mathbf{b}_2}, X^{\mathbf{b}_3},\cdots, X^{\mathbf{b}_m}][[X^{-\mathbf{b}_1},X^{\mathbf{b}_2},X^{-\mathbf{b}_3},\cdots, X^{-\mathbf{b}_m}]],
\]
where $\mathbf{b}_i$ is the $i$-th column vector of $\mathbb{B}$.

For any $\mathcal{M}\in \mathcal{C}_{d}$, the {\em quantum cluster character} of $\mathcal{M}$ is defined by
\[
X_{\mathcal{M}}=\sum_{\mathbf{e}}v^{-\lr{\mathbf{e},\mathbf{m}-\mathbf{e}}_d}|{\rm Gr}_{\mathbf{e}}(\mathcal{M})|X^{-\mathbf{e}^\ast-{^\ast(\mathbf{m}-\mathbf{e})}}\in \hat{\mathcal{T}}_{\mathbbl{\Lambda}},
\]
where ${\rm Gr}_{\mathbf{e}}(\mathcal{M})$ is the set of subobjects of $\mathcal{M}$ with the dimension vector $\mathbf{e}$.
The following algebra homomorphism was established in \cite[Section 3.3]{XY}.
\begin{lemma}\label{lem:homorphism-hall-torus}
The map $$\Xi:\mathcal{H}_{\mathbbl{\Lambda}}(\mathcal{C}_{d})\longrightarrow{\hat{\mathcal{T}}}_{\mathbbl{\Lambda}},~u_{\M}\longmapsto X_{\M}$$
is an algebra homomorphism. That is, we have the Hall multiplication formulas of quantum cluster characters
\begin{equation}\label{chcfgs}
X_{\M} X_{\N}=q^{\frac{1}{2}\mathbbl{\Lambda}({\bf m}^\ast,{\bf n}^\ast)+\lr{{\bf m},{\bf n}}_d}\sum_{[\L]}\frac{|\mathrm{Ext}^{1}(\M,\N)_{\L}|}{|\mathrm{Hom}(\M,\N)|}X_{\L}
\end{equation}
for any $\M,\N\in\mathcal{C}_{d}.$
\end{lemma}

According to \cite[Theorem 4.2]{XY}, we have the following cluster multiplication formulas.
\begin{theorem}\label{thm:xu-yang-mulit-formula}
    For any $\mathcal{M}, \mathcal{N}\in \mathcal{C}_{d}$, the following equation holds in $\hat{\mathcal{T}}_{\mathbbl{\Lambda}}$:
    \begin{equation}\label{diyibu}
\begin{split}
&(q^{[\M,\N]^1}-1)X_{\M} X_{\N}=v^{\mathbbl{\Lambda}({\bf m}^*,{\bf n}^*)}\sum\limits_{[\L]\neq [\M\oplus \N]}
|\Ext^1(\M,\N)_{\L}|X_{\L}+\\&\sum\limits_{\begin{smallmatrix}[\F],[\G]\\ [\F]\neq [\N]\end{smallmatrix}}v^{\mathbbl{\Lambda}(({\bf m}-{{\bf g}})^*,{({\bf n}+{\bf g})}^*)+\lr{{{\bf m}}-{{\bf g}},{\bf n}}_d}|_{\F}\Hom(\N,\uptau \M)_{\uptau \G}|X_{\G} X_{\F}.
\end{split}\end{equation}
\end{theorem}

\section{Cluster multiplication formulas exhibiting 2-Calabi--Yau properties}
In this section, we provide an alternative cluster multiplication formula, which exhibits certain symmetries similar to 2-Calabi--Yau properties of cluster categories.

\begin{theorem}\label{zhihe}
For any $\mathcal {M},\mathcal {N}\in\mathcal{C}_{d}$, we have the following equation in $\hat{\mathcal{T}}_{\mathbbl{\Lambda}}:$
\begin{equation}\label{zhihegs}
\begin{split}
X_{\M\oplus \N}=\sum\limits_{\begin{smallmatrix}[\F],[\G]\end{smallmatrix}}v^{\mathbbl{\Lambda}(({\bf m}+{\bf n})^*,{\bf g}^*)+\lr{{\bf m}-{\bf g},{\bf n}}_d}|_{\F}\Hom(\N,\uptau \M)_{\tau \G}|X_{\G} X_{\F}.
\end{split}\end{equation}

\end{theorem}
\begin{proof}
For the zero morphism in $\Hom(\N,\uptau \M)$ in \eqref{diyibu}, we have $\F=\N$ and $\G=\M$.
Thus, we get $v^{\mathbbl{\Lambda}(({\bf m}-{{\bf g}})^*,{({\bf n}+{\bf g})}^*)+\lr{{{\bf m}}-{{\bf g}},{\bf n}}_d}X_{\G} X_{\F}=X_{\M}X_{\N}$.
Hence, the equation \eqref{diyibu} can be rewritten as
\begin{equation*}
\begin{split}
&q^{[\M,\N]^1}X_{\M} X_{\N}=v^{\mathbbl{\Lambda}({\bf m}^*,{\bf n}^*)}\sum\limits_{[\L]\neq [\M\oplus \N]}
|\Ext^1(\M,\N)_{\L}|X_{\L}+\\&\sum\limits_{\begin{smallmatrix}[\F],[\G]\end{smallmatrix}}v^{\mathbbl{\Lambda}(({\bf m}-{{\bf g}})^*,{({\bf n}+{\bf g})}^*)+\lr{{{\bf m}}-{{\bf g}},{\bf n}}_d}|_{\F}\Hom(\N,\uptau \M)_{\uptau \G}|X_{\G} X_{\F}.
\end{split}\end{equation*}
By the Hall multiplication formula \eqref{chcfgs}, we have
\begin{equation*}
\begin{split}
X_{\M} X_{\N}&=q^{\frac{1}{2}\mathbbl{\Lambda}({\bf m}^\ast,{\bf n}^\ast)+\lr{{\bf m},{\bf n}}_d}\sum_{[\L]}\frac{|\mathrm{Ext}^{1}(\M,\N)_{\L}|}{|\mathrm{Hom}(\M,\N)|}X_{\L}\\
&=v^{\mathbbl{\Lambda}({\bf m}^\ast,{\bf n}^\ast)}\sum_{[\L]}\frac{|\mathrm{Ext}^{1}(\M,\N)_{\L}|}{|\mathrm{Ext}^1(\M,\N)|}X_{\L}.
\end{split}
\end{equation*}
That is, \begin{equation*}
q^{[\M,\N]^1}X_{\M} X_{\N}=v^{\mathbbl{\Lambda}({\bf m}^*,{\bf n}^*)}\sum\limits_{[\L]}
|\Ext^1(\M,\N)_{\L}|X_{\L}.\end{equation*}
Thus, we obtain
\begin{equation*}\begin{split}
v^{\mathbbl{\Lambda}({\bf m}^*,{\bf n}^*)}X_{\M\oplus \N}=\sum\limits_{\begin{smallmatrix}[\F],[\G]\end{smallmatrix}}v^{\mathbbl{\Lambda}(({\bf m}-{{\bf g}})^*,{({\bf n}+{\bf g})}^*)+\lr{{{\bf m}}-{{\bf g}},{\bf n}}_d}|_{\F}\Hom(\N,\uptau \M)_{\uptau \G}|X_{\G} X_{\F}.\end{split}\end{equation*}
Therefore, we complete the proof.
\end{proof}

\begin{corollary}\label{2CY}
For any $\M,\N\in\mathcal{C}_{d}$, we have the following equation in $\hat{\mathcal{T}}_{\mathbbl{\Lambda}}:$
\begin{equation}\label{mfcgs}
\begin{split}
&\sum\limits_{\begin{smallmatrix}[\F],[\G]\end{smallmatrix}}v^{\mathbbl{\Lambda}(({\bf m}+{\bf n})^*,{\bf g}^*)+\lr{{\bf m}-{\bf g},{\bf n}}_d}|_{\F}\Hom(\N,\uptau \M)_{\uptau \G}|X_{\G} X_{\F}\\&=
\sum\limits_{\begin{smallmatrix}[\mathcal {U}],[\mathcal {W}]\end{smallmatrix}}v^{\mathbbl{\Lambda}(({\bf m}+{\bf n})^*,{\bf w}^*)+\lr{{\bf n}-{\bf w},{\bf m}}_d}|_{\mathcal {U}}\Hom(\M,\uptau \N)_{\uptau \mathcal {W}}|X_{\mathcal {W}} X_{\mathcal {U}}.
\end{split}\end{equation}
\end{corollary}
\begin{proof}
Using $X_{\M\oplus \N}=X_{\N\oplus \M}$ and Theorem \ref{zhihe}, we finish the proof.
\end{proof}
\begin{remark}\label{zhuji}
$(1)$~The equation \eqref{mfcgs} is similar to the 2-Calabi--Yau property of the cluster category $\mathcal{C}_{\mathbb{X}}$, which states that there exists a bifunctorial isomorphism
$$\Hom_{\mathcal{C}_{\mathbb{X}}}(\M,\widetilde{\uptau} \N)\cong {\rm D}\Hom_{\mathcal{C}_{\mathbb{X}}}(\N,\widetilde{\uptau} \M)$$ for any $\M,\N\in\mathcal{C}_{\mathbb{X}}$, where $\widetilde{\uptau}$ is the AR-translation of $\mathcal{C}_{\mathbb{X}}$.

$(2)$~If the set $_{\F}\Hom(\N,\uptau \M)_{\uptau \G}$ in Corollary \ref{2CY} is nonempty, then $\G$ must be a quotient of $\M$. Moreover, we have
\begin{equation}\label{sxhomjs}
|_{\F}\Hom(\N,\uptau \M)_{\uptau \G}|=\sum\limits_{[\L]}|{\rm Aut}_{\mathcal{C}_{d}}(\L)|F_{\G \L}^{\M}F_{\uptau \L,\F}^{\N}.\end{equation}
\end{remark}

\section{Hall algebras associated to cluster categories of weighted projective lines}
In this section, we introduce a Hall algebra associated to cluster categories of weighted projective lines
by using a certain quotient of the Hall algebra $\mathcal{H}_{\mathbbl{\Lambda}}(\mathcal{C}_{d})$, and provide some properties of the resulting Hall algebra.
\subsection{The Hall algebra $\mathcal{DH}_{\mathbbl{\Lambda}}^{\rm cl}(\mathcal{C}_{d})$}
Let $\mathfrak{I}$ be the two-sided ideal of the Hall algebra $\mathcal{H}_{\mathbbl{\Lambda}}(\mathcal{C}_{d})$ generated by the elements
\begin{equation}\label{rel:cluster-relation}
\{u_{\M\oplus \N}-\sum\limits_{\begin{smallmatrix}[\F],[\G]\end{smallmatrix}}v^{\mathbbl{\Lambda}(({\bf m}+{\bf n})^*,{\bf g}^*)+\lr{{\bf m}-{\bf g},{\bf n}}_d}|_{\F}\Hom(\N,\uptau \M)_{\uptau \G}|u_{\G}\star u_{\F}~|~\M,\N\in{{\mathcal {C}_d}}\}.
\end{equation}

\begin{definition}\label{Halldef}
The Hall algebra associated to the cluster category of $\mathcal{C}_{d}$ is defined to be the algebra \begin{equation*}\mathcal {D}\mathcal {H}_{\mathbbl{\Lambda}}^{{\rm cl}}(\mathcal{C}_{d}):=\mathcal {H}_{\mathbbl{\Lambda}}(\mathcal{C}_{d})/\mathfrak{I}.\end{equation*}
\end{definition}
\begin{proposition}\label{prop:homorphism-hall-torus}
The map $$\xi:\mathcal {D}\mathcal {H}_{\mathbbl{\Lambda}}^{{\rm cl}}(\mathcal{C}_{d})\longrightarrow{\hat{\mathcal{T}}}_{\mathbbl{\Lambda}},~u_{\M}\longmapsto X_{\M}$$
is an algebra homomorphism.
\end{proposition}
\begin{proof}
It is proved by Lemma \ref{prop:homorphism-hall-torus} and Theorem \ref{zhihe}.
\end{proof}

\subsection{A spanning set of the Hall algebra $\mathcal {D}\mathcal {H}_{\mathbbl{\Lambda}}^{{\rm cl}}(\mathcal{C}_{d})$}
In this subsection, let us give the following spanning set of the Hall algebra $\mathcal {D}\mathcal {H}_{\mathbbl{\Lambda}}^{{\rm cl}}(\mathcal{C}_{d})$.
\begin{proposition}\label{prop:span-set}
The algebra $\mathcal {D}\mathcal {H}_{\mathbbl{\Lambda}}^{{\rm cl}}(\mathcal{C}_{d})$ is spanned by the elements in
\begin{flalign*}\mathfrak{{B}}:=&\{u_{\M}~|~\M=\M_1\oplus \cdots \oplus \M_t\in\mathcal{C}_{d},~\M_1,\ldots,\M_t~\text{are~indecomposable}\\
&\text{such that}~\Ext^1(\M_i,\M_j)=0~\text{for~any}~ i\neq j, t\in\mathbb{N}\}.\end{flalign*}
\end{proposition}
\begin{proof}
For any $\W\in\mathcal{C}_{d}$,
denote by $\W_{\rm tor}$ the maximal torsion subsheaf of $\W$. Set \[\Delta(\W)=({\rm rk}\,\W, \ell(\W_{\rm tor}), l_{\W}),\] where $\ell(\W_{\rm tor})$ is the length of $\W_{\rm tor}$ and  $l_{\W}={\rm dim}_{\mathbb{F}_q}\,\Ext^1(\W,\W)$.
We prove that $u_{\W}$ is a $\mathbb{Q}(v)$-linear combination of the elements $u_{\M}$ in $\mathfrak{{B}}$ with $\Delta(\M)\leq \Delta(\W)$ for any nonzero $\W\in\mathcal{C}_{d}$, where $\leq $ is the lexicographical order.
Let $\W=\M_1\oplus \cdots \oplus \M_t\in\mathcal{C}_{d}$ such that $\M_1,\ldots,\M_t$~{are~indecomposable}.

Suppose that $t=1$, i.e., $\W$ is indecomposable, then $u_{\W}\in\mathfrak{{B}}$.

Suppose that $t>1$ and $\Ext^1(\M_i,\M_j)\neq0$ for some $1\leq i\neq j\leq t$. Let us set $\M=\bigoplus\limits_{1\leq k\neq j\leq t}\M_k~\text{and}~\N=\M_j.$
Then in $\mathcal {D}\mathcal {H}_{\mathbbl{\Lambda}}^{{\rm cl}}(\mathcal{C}_{d})$ we have
\begin{flalign*}
u_{\W}=u_{\M\oplus \N}&=\sum\limits_{\begin{smallmatrix}[\F],[\G]\end{smallmatrix}}v^{\mathbbl{\Lambda}(({\bf m}+{\bf n})^*,{\bf g}^*)+\lr{{\bf m}-{\bf g},{\bf n}}_d}|_{\F}\Hom(\N,\uptau \M)_{\uptau \G}|u_{\G}\star u_{\F}\\
&=q^{-[\M,\N]^1}u_{\M\oplus \N}+q^{-[\M,\N]^1}\sum\limits_{[\L]:~l_\L<l_{\W}}|\Ext^1(\M,\N)_\L|u_\L+\\
&\sum\limits_{\begin{smallmatrix}[\F],[\G],[\L]\\ \F\not\cong\N,\G\not\cong\M\end{smallmatrix}}v^{x_0}|_{\F}\Hom(\N,\uptau \M)_{\uptau \G}|H_{\G,\F }^{\L}u_{\L}
\end{flalign*}
where $x_0=\mathbbl{\Lambda}(({\bf m}+{\bf n})^*,{\bf g}^*)+\mathbbl{\Lambda}({\bf g}^\ast,{\bf f}^\ast)+\lr{{\bf m}-{\bf g},{\bf n}}_d+2\lr{{\bf g},{\bf f}}_d.$
Thus, we get \begin{flalign}
u_{\W}&=
\frac{q^{-[\M,\N]^1}}{1-q^{-[\M,\N]^1}}\sum\limits_{[\L]:~l_\L<l_{\W}}|\Ext^1(\M,\N)_\L|u_\L+\label{4.1}\\
&\frac{1}{1-q^{-[\M,\N]^1}}
\sum\limits_{\begin{smallmatrix}[\F],[\G],[\L]\\ \F\not\cong\N,\G\not\cong\M\end{smallmatrix}}v^{x_0}|_{\F}\Hom(\N,\uptau \M)_{\uptau \G}|H_{\G,\F}^{\L}u_{\L}\label{4.2}.
\end{flalign}
For each $\L$ in \eqref{4.1}, we have \[{\rm rk}\, \L={\rm rk}\, \M+{\rm rk}\, \N={\rm rk}\,\W\] and \[\ell(\L_{\rm tor})\leq \ell(\M_{\rm tor})+\ell(\N_{\rm tor})=\ell(\W_{\rm tor}).\] It follows that $\Delta(\L)<\Delta(\W)$, since $l_{\L}<l_{\W}$.
While for each $\L$ in \eqref{4.2}, we have the following short eaxact sequences
\[
\F\rightarrowtail \N\twoheadrightarrow \I,\quad  \I \rightarrowtail \uptau \M\twoheadrightarrow \uptau \G\quad \text{and}\quad \F\rightarrowtail\L\twoheadrightarrow \G.
\]
Thus, ${\rm rk}\, \N={\rm rk}\, \F+{\rm rk}\,\I$, ${\rm rk}\,\uptau\M={\rm rk}\, \uptau\G+{\rm rk}\,\I$, ${\rm rk}\, \L={\rm rk}\, \F+{\rm rk}\,\G$ and $\ell(\L_{\rm tor})\leq \ell(\F_{\rm tor})+\ell(\G_{\rm tor})$.
Recall that for any coherent sheaf $\mathcal{V}$, we have ${\rm rk}\, \mathcal{V}={\rm rk}\,\uptau \mathcal{V}$ and $\ell(\mathcal{V}_{\rm tor})=\ell((\uptau\mathcal{V})_{\rm tor})$.
Hence, \[{\rm rk}\,\L={\rm rk}\,\N+{\rm rk}\,\M-2{\rm rk}\,\I={\rm rk}\,\W-2{\rm rk}\,\I.\]
If ${\rm rk}\, \I>0$, then $\Delta(\L)<\Delta(\W)$.
If ${\rm rk}\,\I=0$, then $\I$ is a torsion sheaf.
Note that $\F\not\cong \N$ implies that $\I\neq 0$.
So, we conclude that $\ell(\G_{\rm tor})<\ell(\M_{\rm tor})$ by
the short exact sequence  $\I \rightarrowtail \uptau \M\twoheadrightarrow \uptau \G$. On the other hand, we clearly have $\ell(\F_{\rm tor})\leq \ell(\N_{\rm tor})$. In fact, since $\N$ is indecomposable, if $\N$ is a vector bundle, then $\ell(\F_{\rm tor})\leq \ell(\N_{\rm tor})=0$; otherwise, $\ell(\F_{\rm tor})< \ell(\N_{\rm tor})$.
Consequently,  $\ell(\L_{\rm tor})\leq \ell(\F_{\rm tor})+\ell(\G_{\rm tor})<\ell(\M_{\rm tor})+\ell(\N_{\rm tor})=\ell(\W_{\rm tor})$.
Therefore, by induction, we finish the proof.
\end{proof}

\subsection{Algebra automorphisms of $\mathcal {D}\mathcal {H}_{\mathbbl{\Lambda}}^{{\rm cl}}(\mathcal{C}_{d})$ induced by AR-translations}
In this subsection, we give an algebra automorphism of $\mathcal {D}\mathcal {H}_{\mathbbl{\Lambda}}^{{\rm cl}}(\mathcal{C}_{d})$, which is induced by the AR-translations.
\begin{theorem}\label{zmainthm}
The map $\varepsilon:\mathcal {D}\mathcal {H}_{\mathbbl{\Lambda}}^{{\rm cl}}(\mathcal{C}_{d})\longrightarrow\mathcal {D}\mathcal {H}_{\mathbbl{\Lambda}}^{{\rm cl}}(\mathcal{C}_{d})$ defined by
$\varepsilon(u_\M)=u_{\uptau \M}$ for any $\M\in\mathcal{C}_{d}$, is an automorphism of algebras. Moreover, the inverse map of $\varepsilon$ is given by the map $\varepsilon':\mathcal {D}\mathcal {H}_{\mathbbl{\Lambda}}^{{\rm cl}}(\mathcal{C}_{d})\longrightarrow\mathcal {D}\mathcal {H}_{\mathbbl{\Lambda}}^{{\rm cl}}(\mathcal{C}_{d})$ defined by
$\varepsilon'(u_\M)=u_{\uptau^{-1} \M}$ for any $\M\in\mathcal{C}_{d}$.
\end{theorem}
\begin{proof}
Since the AR-translation $\uptau$ induces an algebra automorphism
$$\varrho:\mathcal {H}_{\mathbbl{\Lambda}}(\mathcal{C}_{d})\longrightarrow\mathcal {H}_{\mathbbl{\Lambda}}(\mathcal{C}_{d})$$ defined by $\varrho(u_{\M})= u_{\uptau \M}$ for any $\M\in\mathcal{C}_{d}$. Thus, we get an algebra epimorphism $\rho:\mathcal {H}_{\mathbbl{\Lambda}}(\mathcal{C}_{d})\rightarrow\mathcal {D}\mathcal {H}_{\mathbbl{\Lambda}}^{{\rm cl}}(\mathcal{C}_{d})$ by considering the composition of the map $\varrho$ and the natural epimorphism $\pi: \mathcal {H}_{\mathbbl{\Lambda}}(\mathcal{C}_{d})\rightarrow\mathcal {D}\mathcal {H}_{\mathbbl{\Lambda}}^{{\rm cl}}(\mathcal{C}_{d})$.
In order to show that $\rho$ induces the algebra epimorphism $\varepsilon:\mathcal {D}\mathcal {H}_{\mathbbl{\Lambda}}^{{\rm cl}}(\mathcal{C}_{d})\rightarrow\mathcal {D}\mathcal {H}_{\mathbbl{\Lambda}}^{{\rm cl}}(\mathcal{C}_{d})$, it suffices to prove that \begin{equation*}
\rho(u_{\M\oplus \N})=\sum\limits_{\begin{smallmatrix}[\F],[\G]\end{smallmatrix}}v^{\mathbbl{\Lambda}(({\bf m}+{\bf n})^*,{\bf g}^*)+\lr{{\bf m}-{\bf g},{\bf n}}_d}|_{\F}\Hom(\N,\uptau \M)_{\tau \G}|\rho(u_{\G})\star \rho(u_{\F})\end{equation*} for any $\M,\N\in\mathcal{C}_{d}$. In fact, using the ideal relation of $\mathcal {D}\mathcal {H}_{\mathbbl{\Lambda}}^{{\rm cl}}(\mathcal{C}_{d})$, we have
\begin{equation}\label{kxjih}
\begin{split}
&\rho(u_{\M\oplus \N})=u_{\uptau \M\oplus \uptau \N}
\\&=\sum\limits_{\begin{smallmatrix}[\mathcal {K}],[\mathcal {X}]\end{smallmatrix}}v^{\Lambda((\uptau{\bf m}+\uptau{\bf n})^*,{\bf x}^*)+\lr{\uptau{\bf m}-{\bf x},\uptau{\bf n}}_d}|_{\mathcal {K}}\Hom(\uptau \N,\uptau(\uptau \M))_{\uptau \mathcal {X}}|u_{\mathcal {X}}\star u_{\mathcal {K}}.
\end{split}\end{equation}
For each $\mathcal {K}$ and $\mathcal {X}$ in \eqref{kxjih}, write $\mathcal {K}=\uptau \F$ and $\mathcal {X}=\uptau \G$ for some
$\mathcal {K}, \G\in{\C}_d$. Thus,
\begin{equation*}
\begin{split}
\rho(u_{\M\oplus \N})&=\sum\limits_{\begin{smallmatrix}[\mathcal {F}],[\mathcal {G}]\end{smallmatrix}}v^{\mathbbl{\Lambda}((\uptau{\bf m}+\uptau{\bf n})^*,(\uptau{\bf g})^*)+\lr{\uptau{\bf m}-\uptau{\bf g},\uptau{\bf n}}_d}|_{\uptau \F}\Hom(\uptau \N,\uptau(\uptau \M))_{\uptau (\uptau \G)}|u_{\uptau \G}\star u_{\uptau \F}\\
&=\sum\limits_{\begin{smallmatrix}[\mathcal {F}],[\mathcal {G}]\end{smallmatrix}}v^{\mathbbl{\Lambda}(({\bf m}+{\bf n})^*,{\bf g}^*)+\lr{{\bf m}-{\bf g},{\bf n}}_d}|_{ \F}\Hom( \N,\uptau \M)_{ \uptau \G}|u_{\uptau \G}\star u_{\uptau \F}\\
&=\sum\limits_{\begin{smallmatrix}[\F],[\G]\end{smallmatrix}}v^{\mathbbl{\Lambda}(({\bf m}+{\bf n})^*,{\bf g}^*)+\lr{{\bf m}-{\bf g},{\bf n}}_d}|_{\F}\Hom(\N,\uptau \M)_{\tau \G}|\rho(u_{\G})\star \rho(u_{\F}).
\end{split}
\end{equation*}
Hence, we conclude that $\varepsilon$ is an algebra epimorphism.
By similar arguments, we can prove $\varepsilon'$ is an algebra homomorphism. Then it is easy to see that $\varepsilon\varepsilon'={\rm Id}$ and $\varepsilon'\varepsilon={\rm Id}$. Therefore, $\varepsilon$ and $\varepsilon'$ are automorphisms of algebras.
\end{proof}

\section{Quantum cluster algebras associated with weighted projective lines}
In this section, we first show that the algebra
$\mathcal{A}_{\mathbbl{\Lambda}}(\X)$ introduced by Xu and Yang \cite{XY}
admits a specialized quantum cluster algebra structure in the sense of
Berenstein--Zelevinsky, with the exchange matrix determined by the
Gabriel quiver of the endomorphism algebra of an arbitrary basic
cluster-tilting sheaf in the cluster category $\mathcal{C}_{\X}$.
The key ingredient is an explicit computation of the exponents
in the multiplication formulas for exchange pairs with respect
to the basis of the Grothendieck group given by the classes of
the indecomposable summands of an arbitrary basic tilting sheaf.
Then we compare our Hall algebra
$\mathcal {D}\mathcal {H}_\mathbbl{\Lambda}^{{\rm cl}}({\C_{d}})$
with the quantum cluster algebra $\mathcal{A}_{\mathbbl{\Lambda}}(\X)$.
When $\mathbb{X}$ has exactly three weighted points with odd
weights $p_1,p_2,p_3\geq 3$, we prove that
$\mathcal {D}\mathcal {H}_\mathbbl{\Lambda}^{{\rm cl}}({\C_{d}})$
is generated by the elements corresponding to all exceptional (i.e., indecomposable rigid) sheaves,
and the quantum cluster character induces an algebra
isomorphism
$\mathcal {D}\mathcal {H}_\mathbbl{\Lambda}^{{\rm cl}}({\C_{d}})
    \cong \mathcal{A}_{\mathbbl{\Lambda}}(\X)$.
The assumption that $\X$ has exactly three weighted points enters our proof through the vanishing of $\Ext^1(\uptau\mathcal{L},\mathcal{L})$ for every line bundle $\mathcal{L}$.

\subsection{Change of bases}
Let $\mathbb{X}$ be a weighted projective line  over $\mathbbl{k}$ with the weight sequence $\mathbf{p}=(p_1,\ldots,p_s)$. Set $m:=2+\sum_{i=1}^s(p_i-1)$. As in Section \ref{ss:twisted-hall-algebra}, we have the matrices $\mathbb{E}$, $\mathbb{B}$  and $\mathbbl{\Lambda}$ whenever $\mathbb{B}$ is invertible over $\mathbb{Q}$.

Let $\mathcal{T}=\bigoplus_{i=1}^m\mathcal{T}_i$ be a tilting sheaf of $\operatorname{Coh}\mathbb{X}$. Then $\hat{\mathcal{T}}_1,\ldots, \hat{\mathcal{T}}_m$ is also a $\mathbb{Z}$-basis of $K(\operatorname{Coh}\mathbb{X})$.  Denote by $\mathbb{P}$ the transition matrix from $\{\mathcal{\hat{O}},\mathcal{\hat{S}_\mu}, \hat{S}_{ij}\mid 1\leq i\leq \mathbf{s}, 2\leq j\leq p_i\}$ to $\hat{\mathcal{T}}_1,\ldots, \hat{\mathcal{T}}_m$. It follows that $\mathbb{P}$ is invertible over $\mathbb{Z}$. For a coherent sheaf $\mathcal{M}$, the decomposition vector of $\hat{\mathcal{M}}$ with respect to the basis $\hat{\mathcal{T}}_1,\ldots, \hat{\mathcal{T}}_m$ is $\mathbb{P}^{-1}\mathbf{m}=:\mathbf{m}_\mathcal {T}$.

Set $\mathbb{H}=(h_{ij})\in M_m(\mathbb{Z})$, where $h_{ij}=\dim_{\mathbbl{k}}\Hom(\mathcal{T}_i,\mathcal{T}_j)$. Since $\Ext^1(\mathcal{T},\mathcal{T})=0$, we have $\mathbb{H}=\mathbb{P}^{\rm tr}\mathbb{E}\mathbb{P}$. Set $\mathbb{U}=\mathbb{E}^{{\rm tr}}\mathbb{P}$. It is easy to see that $\mathbb{H},\mathbb{E},\mathbb{U}$ are all invertible over $\mathbb{Z}$.
Furthermore, a direct computation shows that
\begin{equation}\label{juzgx}
\mathbb{P}^{{\rm tr}}\mathbb{B}\mathbb{P}=\mathbb{H}^{{\rm tr}}-\mathbb{H}\quad \text{and}\quad \mathbf{m}^*=\mathbb{U}\mathbf{m}_\mathcal {T}\end{equation} for any $\M\in\operatorname{Coh}\mathbb{X}.$

Recall that $\mathbb{B}_{\mathcal{T}}=(b_{ij})$ is the skew-symmetric matrix associated with the
Gabriel quiver of ${\rm End}_{\mathcal{C}_{\mathbb{X}}}(\mathcal{T})$. Namely, for each $1\leq i,j\leq m$, $b_{ij}=c_{ji}-c_{ij}$, where $c_{ij}$ denotes the number of arrows $\mathcal{T}_i\to \mathcal{T}_j$.
In the following, for any invertible matrix $\mathbb{M}$ we write $\mathbb{M}^{-\rm tr}$ as the transpose matrix of $\mathbb{M}^{-1}$.
 \begin{proposition}\label{lmdgx}
 It holds that
     \[
     \mathbb{B}_{\mathcal{T}}=\mathbb{H}^{-1}-\mathbb{H}^{-{\rm tr}}=\mathbb{U}^{-1}\mathbb{B}\mathbb{U}^{-{\rm tr}}.
     \]
     As a consequence, $\mathbb{B}_{\mathcal{T}}$ is invertible over $\mathbb{Q}$ if and only if all the weights $p_1,\ldots, p_s$ are odd.
 \end{proposition}
 \begin{proof}
     Let $A=\End_{\operatorname{Coh}\X}(\mathcal{T})$ be the endomorphism algebra of $\mathcal{T}$ over $\operatorname{Coh}\mathbb{X}$. It is a quasi-tilted algebra with global dimension at most $2$. The functor $\Hom(\mathcal{T},-)$ sends $\mathcal{T}_i$ to $e_iA$, where $e_i$ is the primitive idempotent of $A$ corresponding to $\mathcal{T}_i$.
     Let $S_i$ be the simple top of $e_iA$. Note that $A$ is derived equivalent to $\operatorname{Coh}\mathbb{X}$. Thus we may view $\hat{S}_i$ as an element in $K(\operatorname{Coh}\X)$.
     Since $\lr{\mathcal{T}_i,S_j}=\delta_{ij}$, we obtain the transition matrix from $\hat{S}_1,\ldots, \hat{S}_m$ to $\hat{\mathcal{T}}_1,\ldots, \hat{\mathcal{T}}_m$ is the matrix $\mathbb{H}$.
     It follows that the matrix $\mathbb{G}=(g_{ij})$ of the Euler form with respect to the basis $\hat{S}_1,\ldots, \hat{S}_m$ is
     $\mathbb{G}={\mathbb{H}^{-{\rm tr}}}\mathbb{H}\mathbb{H}^{-1}=\mathbb{H}^{-{\rm tr}}.$

     Fix a bound quiver presentation $A\cong \mathbbl{k}Q/I$, where $Q$ is
the Gabriel quiver of $A$ and $I$ is an admissible ideal of $\mathbbl{k}Q$.
Let $a_{ij}$ denote the number of arrows from $i$ to $j$ in $Q$
and let $r_{ij}$ denote the number of independent minimal relations
from $i$ to $j$ in $I$. Then we have $g_{ij}=\delta_{ij}-a_{ji}+r_{ji}$. Note that the Gabriel quiver of ${\rm End}_{\mathcal{C}_{\mathbb{X}}}(\mathcal{T})$ adds one arrow $j\to i$ for each minimal relation from $i$ to $j$ of $A$ (cf. \cite[Section 6.9]{KeV}). Thus, $c_{ij}=a_{ij}+r_{ji}$ and $c_{ji}-c_{ij}=g_{ji}-g_{ij}$. Hence, $\mathbb{B}_{\mathcal{T}}=\mathbb{G}^{\rm tr}-\mathbb{G}=\mathbb{H}^{-1}-\mathbb{H}^{-{\rm tr}}$. It follows that \begin{flalign*}\mathbb{B}_{\mathcal{T}}=\mathbb{P}^{-1}\mathbb{E}^{-1}\mathbb{P}^{-{\rm tr}}-\mathbb{P}^{-1}\mathbb{E}^{-{\rm tr}}\mathbb{P}^{-{\rm tr}}
     =\mathbb{P}^{-1}\mathbb{E}^{-{\rm tr}}(\mathbb{E}^{{\rm tr}}-\mathbb{E})\mathbb{E}^{-1}\mathbb{P}^{-{\rm tr}}=\mathbb{U}^{-1}\mathbb{B}\mathbb{U}^{-{\rm tr}}.\end{flalign*}
Since $\mathbb{B}$ is invertible if and only if all the weights $p_1,\ldots, p_s$ are odd, we get so is  $\mathbb{B}_{\mathcal{T}}$.
 \end{proof}
 From now on, we assume that $\mathbb{B}_{\mathcal{T}}$ is invertible over $\mathbb{Q}$, take
$\mathbbl{\Lambda}_{\mathcal{T}}:=-d\mathbb{B}_{\mathcal{T}}^{-1}$, and consider the coherent sheaves of $\X$ over the field $\mathbb{F}_{q^d}$.
\begin{corollary}\label{cor:exponent-change-basis}
   It holds that $\mathbbl{\Lambda}_\mathcal {T}=\mathbb{U}^{{\rm tr}}\mathbbl{\Lambda}\mathbb{U}=-d\mathbb{H}(\mathbb{H}^{\rm tr}-\mathbb{H})^{-1}\mathbb{H}^{{\rm tr}}$. Consequently, \[\mathbbl{\Lambda}_\mathcal {T}(\mathbf{m}_\mathcal {T},\mathbf{n}_\mathcal {T})=\mathbbl{\Lambda}(\mathbf{m}^\ast,\mathbf{n}^\ast)\] for any $\mathcal{M},\mathcal{N}\in \operatorname{Coh}\mathbb{X}$.
\end{corollary}
\begin{proof}
It is proved by Proposition \ref{lmdgx}, $\mathbb{H}=\mathbb{U}^{\rm tr}\mathbb{P}$ and \eqref{juzgx}.
\end{proof}

Since $\mathbbl{\Lambda}_{\mathcal{T}}$ is uniquely determined by the matrix $\mathbb{B}_{\mathcal{T}}$, the following is a direct consequence of  Proposition \ref{prop:mutation-quiver-wpl}.
\begin{corollary}\label{cor:mutation-lambda-wpl}
    Let $\mu_k(\mathcal{T})$ be the mutation of $\mathcal{T}$ at the indecomposable direct summand $\mathcal{T}_k$. Then $\mu_k(\mathbbl{\Lambda}_{\mathcal{T}})=\mathbbl{\Lambda}_{\mu_k(\mathcal{T})}$.
\end{corollary}

\subsection{Exchange relations in the Hall algebra $\mathcal {D}\mathcal {H}_\mathbbl{\Lambda}^{{\rm cl}}({\C_{d}})$}\label{ss:exchange-rel-hall-alg}
In this subsection,
let $\M,\N$ be exceptional sheaves over $\X$. Assume that $${\rm dim}_{\mathbb{F}_{q^d}}\Ext^1_{\mathcal{C}_d}(\M,\N)=1~\text{and}~\Ext^1_{\mathcal{C}_d}(\N,\M)=0.$$
Let \begin{equation}\label{nonsplit}
0\rightarrow\N\rightarrow \mathcal{L}\rightarrow \M\rightarrow0\end{equation} be the unique non-split exact sequence (up to isomorphism). For any nonzero morphism $f:\N\to \uptau \M$, set $\mathcal{S}=\im f$, $\F=\Ker f$, $\G=\uptau^{-1}\Coker f$ and $\L'=\F\oplus \G$.
Note that the condition  ${\rm dim}_{\mathbb{F}_{q^d}}\Ext^1_{\mathcal{C}_d}(\M,\N)=1$ and $\Ext^1_{\mathcal{C}_d}(\N,\M)=0$ implies that ${\rm dim}_{\mathbb{F}_{q^d}}\Ext^1_{\mathcal{C}_{\X}}(\M,\N)=1$.
The following result can be proved by using \cite[Theorem 5.8]{FGy}, where the statement is proved for algebraically closed fields, but the proof can be adapted to our situation.
\begin{lemma}
    It holds that $\Ext^1_{\mathcal{C}_{\X}}(\L,\L)=0$ and $\Ext^1_{\mathcal{C}_{\X}}(\L',\L')=0$. In particular, we have $\Ext^1_{\mathcal{C}_d}(\L,\L)=0$ and $\Ext^1_{\mathcal{C}_d}(\L',\L')=0$.
\end{lemma}
\begin{proof}
Applying $\Hom_{\mathcal{C}_d}(-,\M)$ to \eqref{nonsplit}, we obtain a long exact sequence
\[
\Ext^1(\M,\M)\to \Ext^1(\mathcal{L},\M)\to \Ext^1(\mathcal{N},\M)\to 0.
\]
Since $\M$ is rigid and $\Ext^1(\mathcal{N},\M)=0$, we get $\Ext^1(\mathcal{L},\M)=0$.
Applying $\Hom_{\mathcal{C}_d}(-,\N)$ to \eqref{nonsplit} yields a long exact sequence
\[
\Hom(\N,\N)\xrightarrow{\delta}\Ext^{1}(\M,\N)\to \Ext^1(\L,\N)\to \Ext^1(\N,\N)=0.
\]
Since ${\rm dim}_{\mathbb{F}_{q^d}}\Ext^1_{\mathcal{C}_d}(\M,\N)=1$ and $\delta\neq 0$, we conclude that $\delta$ is surjective, and thus $\Ext^1(\L,\N)=0$.
Finally, applying $\Hom_{\mathcal{C}_d}(\L,-)$ to \eqref{nonsplit}, we obtain
\[
\Ext^1(\L,\N)\to \Ext^1(\L,\L)\to \Ext^1(\L,\M)\to 0.
\]
Hence, we have $\Ext^1_{\mathcal{C}_d}(\L,\L)=0$.
By definition and the Serre duality,
\begin{align*}
\Ext_{\mathcal{C}_\X}^1(\mathcal{L},\mathcal{L})&=\Hom_{\mathcal{C}_\X}(\mathcal{L},\Sigma\mathcal{L})\\
&=\Hom_{\D^b(\operatorname{Coh}\X)}(\mathcal{L},\Sigma\mathcal{L})\oplus \Hom_{\D^b(\operatorname{Coh}\X)}(\mathcal{L},\uptau\mathcal{L}) \\
&=\Ext_{\mathcal{C}_d}^1(\mathcal{L},\mathcal{L})\oplus {\rm D}\Ext_{\mathcal{C}_d}^1(\mathcal{L},\mathcal{L})\\
&=0.
\end{align*}
   For $\L'$, note that there is a triangle in $\mathcal{C}_\X$:
    \begin{equation}\label{nonsplittri}
    \M\to \L'\to \N\xrightarrow{f}\uptau \M.\end{equation}
    Applying $\Hom_{\mathcal{C}_\X}(\Sigma^{-1}\M,-)$ to \eqref{nonsplittri}, we get a long exact sequence
    \[\Hom_{\mathcal{C}_\X}(\Sigma^{-1}\M,\M)\to \Hom_{\mathcal{C}_\X}(\Sigma^{-1}\M,\L')\to \Hom_{\mathcal{C}_\X}(\Sigma^{-1}\M,\N)\xrightarrow{f_\ast}\Hom_{\mathcal{C}_\X}(\Sigma^{-1}\M,\uptau \M).
    \]
    By the Serre duality, one can show that $f_\ast\neq 0$.
    Since $\dim_{\mathbb{F}_{q^d}}\Hom_{\mathcal{C}_\X}(\Sigma^{-1}\M,\N)=1$, $f_\ast$ is injective.
    Since $\Hom_{\mathcal{C}_\X}(\Sigma^{-1}\M,\M)=0$, we get $\Hom_{\mathcal{C}_\X}(\Sigma^{-1}\M,\L')=\Ext^1_{\mathcal{C}_\X}(\M,\L')=0$.
    By the $2$-Calabi-Yau property, $\Ext^1_{\mathcal{C}_\X}(\L',\M)=0$. Dually, applying $\Hom_{\mathcal{C}_\X}(-,\Sigma \N)$ to \eqref{nonsplittri}, one can show that $\Ext^{1}_{\mathcal{C}_\X}(\L',\N)=0$.
    Finally, applying $\Hom_{\mathcal{C}_\X}(\L',-)$ to \eqref{nonsplittri}, we get that $\Ext^{1}_{\mathcal{C}_\X}(\L',\L')=0$. Therefore, we finish the proof.
\end{proof}

\begin{lemma}\label{lem:exchange-relation-hall-algebra}
    In the Hall algebra $\mathcal {D}\mathcal {H}_\mathbbl{\Lambda}^{{\rm cl}}({\C_{d}})$, we have
    \[
    {u}_{\M}\star{u}_{\N}=v^{\mathbbl{\Lambda}(\mathbf{m}^\ast,\mathbf{n}^\ast)}{u}_{\L}+v^{\mathbbl{\Lambda}(\mathbf{m}^\ast,\mathbf{n}^\ast)-d}{u}_{\L'},
    \]
    \[
    {u}_{\N}\star{u}_{\M}=v^{-\mathbbl{\Lambda}(\mathbf{m}^\ast,\mathbf{n}^\ast)}{u}_{\L}+v^{-\mathbbl{\Lambda}(\mathbf{m}^\ast,\mathbf{n}^\ast)+d}{u}_{\L'}.
    \]
\end{lemma}
\begin{proof}
Note that, up to isomorphisms,
   all nonzero extensions \eqref{nonsplit} have the same middle term and all nonzero morphisms $f:\N\to \uptau \M$ have the same kernel and cokernel. Using \eqref{eq:hall-multiplication} and the ideal relation \eqref{rel:cluster-relation}, we have the following equations
\begin{align}
 &q^{d}v^{-\mathbbl{\Lambda}(\mathbf{m}^\ast,\mathbf{n}^\ast)}{u}_\M\star{u}_\N={u}_{\M\oplus \N}+(q^{d}-1){u}_{\L},\label{mutasgx1}\\
& {u}_\N\star{u}_\M=v^{-\mathbbl{\Lambda}(\mathbf{m}^\ast,\mathbf{n}^\ast)}{u}_{\M\oplus \N},\\
& {u}_{\M\oplus \N}=v^{-\mathbbl{\Lambda}(\mathbf{m}^\ast,\mathbf{n}^\ast)}{u}_\M\star {u}_\N+
         (q^{d}-1)v^{\mathbbl{\Lambda}(({\bf m}+{\bf n})^*,{\bf g}^*)+\lr{{\bf m}-{\bf g},{\bf n}}_d+\mathbbl{\Lambda}(\mathbf{g}^\ast,\mathbf{f}^\ast)} {u}_{\L'}\label{mutasgx3}.
\end{align}
Note that $\mathbf{n}-\mathbf{f}=\mathbf{s}$, $\mathbf{m}-\mathbf{g}=\uptau^{-1}\mathbf{s}$ and  $(\uptau^{-1}\mathbf{s})^\ast=-^\ast \mathbf{s}$. Thus $(\mathbf{s}+\tau^{-1}\mathbf{s})^\ast=\mathbb{B}\mathbf{s}$. It follows that
\[
   \mathbbl{\Lambda}(({\bf m}+{\bf n})^*,{\bf g}^*)+\lr{{\bf m}-{\bf g},{\bf n}}_d+\mathbbl{\Lambda}(\mathbf{g}^\ast,\mathbf{f}^\ast)=\lr{\mathbf{m},\mathbf{n}}_d-\lr{\mathbf{g},\mathbf{f}}_d.
\]
Since $\mathcal{S}$ is a subsheaf of $\uptau\M$ and $\M$ is rigid, we have $\Hom_{\mathcal{C}_d}(\M,\mathcal{S})=0$.
It follows that $\Hom_{\mathcal{C}_d}(\M,\F)\cong\Hom_{\mathcal{C}_d}(\M,\N)$.
Since $\mathcal{C}_d$ is hereditary and $\N$ is rigid, we get that $\Ext^1_{\mathcal{C}_d}(\F,\N)=0$ and then $\Ext^1_{\mathcal{C}_d}(\F,\mathcal{S})=0$. Thus,
 $\Hom_{\mathcal{C}_d}(\uptau^{-1}\mathcal{S},\F)=0$. Consequently, $\Hom_{\mathcal{C}_d}(\G,\F)\cong\Hom_{\mathcal{C}_d}(\M,\F)$. It follows that $\lr{\mathbf{m},\mathbf{n}}_d-\lr{\mathbf{g},\mathbf{f}}_d=-d$. Using the equations \eqref{mutasgx1}-\eqref{mutasgx3}, we finish the proof.
\end{proof}
For any vector ${\bf a}=(a_i)\in\mathbb{Z}^m$, we write $[{\bf a}]_+=([a_i]_+)\in\mathbb{Z}^m$. For a matrix $C$, denote by $C^{\bullet k}$ the $k$-th column vector of $C$.
\begin{corollary}\label{cor:exchange-formula}
   Let $\mathcal{T}=\bigoplus_{i=1}^m\mathcal{T}_i$ be a basic tilting sheaf. Write ${\mathcal{T}}({\bf a}):=\oplus_{i=1}^m{\mathcal{T}}_i^{a_i}$ for any ${\bf a}=(a_i)\in\mathbb{N}^m$. Set ${\bf a}_{\pm}=[\pm\mathbb{B}_{\mathcal{T}}^{\bullet k}]_+$
    and let $\mathcal{T}_k^\ast\not\cong \mathcal{T}_k$ be the other complement of $\mathcal{T}_1\oplus\cdots\oplus \mathcal{T}_{k-1}\oplus \mathcal{T}_{k+1}\oplus\cdots\oplus \mathcal{T}_m$. Then in $\mathcal {D}\mathcal {H}_\mathbbl{\Lambda}^{{\rm cl}}({\C_{d}})$, we have
    \begin{align*}
{u}_{\mathcal{T}_k}\star{u}_{\mathcal{T}_k^\ast}&=v^{-\mathbbl{\Lambda}_{\mathcal{T}}({\bf a}_+,{\bf e}_k)}u_{\mathcal{T}({\bf a}_+)}+v^{-\mathbbl{\Lambda}_{\mathcal{T}}({\bf a}_-,{\bf e}_k)}u_{\mathcal{T}({\bf a}_-)},\\
{u}_{\mathcal{T}_k^\ast}\star{u}_{\mathcal{T}_k}&=v^{\mathbbl{\Lambda}_{\mathcal{T}}({\bf a}_+,{\bf e}_k)}u_{\mathcal{T}({\bf a}_+)}+v^{\mathbbl{\Lambda}_{\mathcal{T}}({\bf a}_-,{\bf e}_k)}u_{\mathcal{T}({\bf a}_-)}.
    \end{align*}

\end{corollary}
\begin{proof}
Note the $\mu_k(\mathcal{T})=(\bigoplus_{i\neq k}\mathcal{T}_i)\oplus \mathcal{T}_k^\ast$ implies that $\dim_{\mathbb{F}_{q^d}}\Ext^1_{\mathcal{C}_\X}(\mathcal{T}_k,\mathcal{T}_k^\ast)=1$ (cf. \cite[Theorem 5.8]{FGy}). It follows that either
$\dim_{\mathbb{F}_{q^d}}\Ext^1_{\mathcal{C}_d}(\mathcal{T}_k,\mathcal{T}_k^\ast)=1, \Ext^1_{\mathcal{C}_d}(\mathcal{T}_k^\ast,\mathcal{T}_k)=0$ or $\dim_{\mathbb{F}_{q^d}}\Ext^1_{\mathcal{C}_d}(\mathcal{T}_k^\ast,\mathcal{T}_k)=1, \Ext^1_{\mathcal{C}_d}(\mathcal{T}_k,\mathcal{T}_k^\ast)=0$.
Without loss of generality, let us assume the first case, and write $\M:=\mathcal{T}_k$ and $\N:=\mathcal{T}_k^\ast$.
Then we have $\mathcal{L}, \mathcal{L}'\in \mathcal{C}_d$ as the beginning of the subsection \ref{ss:exchange-rel-hall-alg}.
In particular, we have the following exchange triangles in $\mathcal{C}_\X$:
\begin{align*}
    \N\to \L\to \M\to \Sigma \N~\text{and}~
    \M\to \L'\to \N\to \Sigma \M.
\end{align*}
By the definition of $\mathbb{B}_{\mathcal{T}}$, we have $\L\cong\mathcal{T}(\mathbf{a}_-)$ and $\L'\cong\mathcal{T}(\mathbf{a}_+)$. Thus, by Lemma \ref{lem:exchange-relation-hall-algebra}
and Corollary \ref{cor:exponent-change-basis},
we get
\begin{flalign*}
{u}_{\mathcal{T}_k}\star{u}_{\mathcal{T}_k^\ast}={u}_{\M}\star{u}_{\N}
&=v^{\mathbbl{\Lambda}(\mathbf{m}^\ast,\mathbf{n}^\ast)}{u}_{\L}+v^{\mathbbl{\Lambda}(\mathbf{m}^\ast,\mathbf{n}^\ast)-d}{u}_{\L'}\\
&=v^{\mathbbl{\Lambda}_{\mathcal{T}}({\bf e}_k,{\bf a}_--{\bf e}_k)}u_{\mathcal{T}(\mathbf{a}_-)}+v^{\mathbbl{\Lambda}_{\mathcal{T}}({\bf e}_k,{\bf a}_--{\bf e}_k)-d}u_{\mathcal{T}(\mathbf{a}_+)}.
\end{flalign*}
Noting that $\mathbbl{\Lambda}_{\mathcal{T}}({\bf a}_+-{\bf a}_-,{\bf e}_k)
=\mathbbl{\Lambda}_{\mathcal{T}}(\mathbb{B}_{\mathcal{T}}^{\bullet k},{\bf e}_k)=\mathbbl{\Lambda}_{\mathcal{T}}(\mathbb{B}_{\mathcal{T}}{\bf e}_k,{\bf e}_k)=d$, we obtain
\begin{flalign}\label{wwvzs}
{u}_{\mathcal{T}_k}\star{u}_{\mathcal{T}_k^\ast}
=v^{-\mathbbl{\Lambda}_{\mathcal{T}}({\bf a}_-,{\bf e}_k)}u_{\mathcal{T}(\mathbf{a}_-)}+v^{-\mathbbl{\Lambda}_{\mathcal{T}}({\bf a}_+,{\bf e}_k)}u_{\mathcal{T}(\mathbf{a}_+)},
\end{flalign}
and then get the second equation by changing the exponents of $v$ on the right hand side of Equation \eqref{wwvzs} to their negatives.
Therefore, we complete the proof.
\end{proof}

Let $\mathcal{A}_{\mathbbl{\Lambda}}(\mathbb{X})$ be the subalgebra of $\hat{\mathcal{T}}_{\mathbbl{\Lambda}}$ generated by the quantum cluster characters $X_{\M}$ for all exceptional objects $\M\in \mathcal{C}_d$.
\begin{theorem}\label{thm:quantum-cluster-algebra-wpl}
    Let $\mathcal{T}=\bigoplus_{i=1}^m\mathcal{T}_i$ be a basic tilting sheaf of $\mathbb{X}$ and $\mathcal{A}_q(\mathbbl{\Lambda}_{\mathcal{T}}, \mathbb{B}_{\mathcal{T}})$ the specialized quantum cluster algebra associated to $(\mathbbl{\Lambda}_{\mathcal{T}}, \mathbb{B}_{\mathcal{T}})$ with initial cluster variables $X_1,\ldots, X_m$. Then the map defined by $X_i\mapsto X_{\mathcal{T}_i}$ for all $1\leq i\leq m$ gives an isomorphism of algebras \[\A_q(\mathbbl{\Lambda}_{\mathcal{T}}, \mathbb{B}_{\mathcal{T}})\cong \A_{\mathbbl{\Lambda}}(\mathbb{X}).\]
\end{theorem}
\begin{proof}

By the Hall multiplication \eqref{eq:hall-multiplication} and Corollary \ref{cor:exponent-change-basis}, we have
\[
u_{\mathcal{T}_i}\star u_{\mathcal{T}_j}=q^{\mathbbl{\Lambda}(\mathbf{t}_i^\ast,\mathbf{t}_j^\ast)}u_{\mathcal{T}_j}\star u_{\mathcal{T}_i}=q^{\mathbbl{\Lambda}_{\mathcal{T}}({\bf e}_i,{\bf e}_j)}u_{\mathcal{T}_j}\star u_{\mathcal{T}_i}.
\]
Let $\mu_k(\mathcal{T})$ be the mutation of $\mathcal{T}$ at its indecomposable direct summand $\mathcal{T}_k$. Then we have
 $\mathbbl{\Lambda}_{\mu_k(\mathcal{T})}=\mu_k(\mathbbl{\Lambda}_{\mathcal{T}})$ and $\mathbb{B}_{\mu_k(\mathcal{T})}=\mu_k(\mathbb{B}_{\mathcal{T}})$ by Proposition \ref{prop:mutation-quiver-wpl} and Corollary \ref{cor:mutation-lambda-wpl}.
  Thus, we finish the proof by using Corollary \ref{cor:exchange-formula}, Theorem \ref{thm:cluster-tilting-graph} and Proposition \ref{prop:homorphism-hall-torus}.
\end{proof}

\begin{corollary}\label{cor:injective-polynomial-subalg}
    Let $\mathcal{T}=\bigoplus_{i=1}^m\mathcal{T}_i$ be a basic tilting sheaf of $\mathbb{X}$, and $\mathcal{P}(\mathcal{T})$ the $\mathbb{Q}(v)$-subalgebra of $\mathcal {D}\mathcal {H}_\mathbbl{\Lambda}^{{\rm cl}}({\C_{d}})$ generated by $u_{\mathcal{T}_1},\ldots, u_{\mathcal{T}_m}$.
    Then the set $\{u_{\M}\mid \M\in \operatorname{add}\mathcal{T}\}$ is a $\mathbb{Q}(v)$-basis of $\mathcal{P}(\mathcal{T})$,
    and the restriction map $\xi|_{\mathcal{P}(\mathcal{T})}:\mathcal{P}(\mathcal{T})\to \A_{\mathbbl{\Lambda}}(\X)$ is injective, where $\xi$ is given in Proposition \ref{prop:homorphism-hall-torus}.
\end{corollary}
\begin{proof}
Clearly, we have $u_{\mathcal{T}_i}\star u_{\mathcal{T}_j}=v^{\mathbbl{\Lambda}_{\mathcal{T}}({\bf e}_i,{\bf e}_j)}u_{\mathcal{T}_i\oplus\mathcal{T}_j}$ for any $1\leq i,j\leq m$. It follows that $\mathcal{P}(\mathcal{T})$ is spanned by $\{u_{\M}\mid \M\in \operatorname{add}\mathcal{T}\}$.
 On the other hand,  by Theorem \ref{thm:quantum-cluster-algebra-wpl},
$X_{\mathcal{T}_1}=\xi(u_{\mathcal{T}_1}),\ldots, X_{\mathcal{T}_m}=\xi(u_{\mathcal{T}_m})$ are quantum cluster variables of a quantum seed of $\mathcal{A}_{\mathbbl{\Lambda}}(\X)$.
It follows that the images of nonisomorphic objects $\M\in \operatorname{add} \mathcal{T}$ under $\xi$ are $\mathbb{Q}(v)$-linearly independent. Hence, $\{u_{\M}\mid \M\in \operatorname{add}\mathcal{T}\}$ is a $\mathbb{Q}(v)$-basis of $\mathcal{P}(\mathcal{T})$, and $\xi|_{\mathcal{P}(\mathcal{T})}$ is injective.
\end{proof}

\subsection{Exceptional Hall subalgebras of weighted projective lines with three weights}\label{ss:exceptional-hall-subalgebra}
Let $\mathcal{C}\mathcal{H}_{\mathbbl{\Lambda}}^{\rm cl}(\mathcal{C}_d)$ be the subalgebra of $\mathcal{D}\mathcal{H}_{\mathbbl{\Lambda}}^{\rm cl}(\mathcal{C}_d)$ generated by all the exceptional objects. We first show that for weighted projective lines with three weights, we have $\mathcal{C}\mathcal{H}_{\mathbbl{\Lambda}}^{\rm cl}(\mathcal{C}_d)=\mathcal{D}\mathcal{H}_{\mathbbl{\Lambda}}^{\rm cl}(\mathcal{C}_d)$. In this section, we always assume that $s=3$ and $p_1,p_2,p_3\geq 3$. In this case, $\vec{\omega}=\vec{c}-\sum_{i=1}^3\vec{x}_i$.
\begin{lemma}\label{lem:choice}
For every nonzero $\mathcal{M}\in\mathcal{C}_d$ there is a line bundle $\mathcal{L}$ such that
\[
 \Hom(\mathcal{L},\mathcal{M})\ne0~\text{and}~
 \Hom(\mathcal{M},\tau \mathcal{L})=\Hom(\mathcal{M},\uptau^2\mathcal{L})=0 .
\]
Consequently, $\Ext^1(\mathcal{L},\mathcal{M})=\Ext^1(\uptau \mathcal{L},\mathcal{M})=0$.
\end{lemma}
\begin{proof}
Take an epimorphism $\bigoplus_{j=1}^s\mathcal{O}(\vec a_j)\twoheadrightarrow \mathcal{M}$,
obtained from homogeneous generators of a graded module representing $\mathcal{M}$, (cf.
\cite{GL87}). If $\mathcal{M}$ is torsion, some summand $\mathcal{L}$ maps nontrivially to $\mathcal{M}$,
and every morphism from $\M$ to a line bundle vanishes.

Suppose ${\rm rk}\ \mathcal{M}>0$. The composite of the above epimorphism with
$\mathcal{M}\twoheadrightarrow \mathcal{M}/\mathcal{M}_{\mathrm{tor}}$ is nonzero. Hence, for some
summand $\mathcal{L}_0=\mathcal{O}(\vec a)$ the induced map $f:\mathcal{L}_0\to \mathcal{M}$ has an image of
positive rank. Since ${\rm rk}\ \mathcal{L}_0=1$, the image of $f$ has rank one, and hence its kernel has rank zero.
Since $\mathcal{L}_0$ is torsion-free, $f$ is a monomorphism.
 Set $\mathcal{L}=\mathcal{L}_0(-n\vec c)=\mathcal{O}(-n\vec{c}+\vec{a})$ for any $n\ge0$. A nonzero section of
$\mathcal{O}(n\vec c)$ gives a nonzero morphism $g:\mathcal{L}\to \mathcal{L}_0$.
Its composite with $f$ is again a nonzero morphism, so $\Hom(\mathcal{L},\mathcal{M})\neq 0$.
For $i=1,2$, applying $\Hom(-,\uptau^i \mathcal{L})$ to $\bigoplus_{j=1}^s\mathcal{O}(\vec a_j)\twoheadrightarrow \mathcal{M}$, we get an injection
\[
 \Hom(\mathcal{M},\uptau^i \mathcal{L})\ \hookrightarrow\
 \Hom(\bigoplus_{j=1}^s\mathcal{O}(\vec a_j),\uptau^i\mathcal{L})\cong\bigoplus_{j=1}^s\mathbf{S}(\mathbf{p},\underline{\mathbf{\lambda}})_{-n\vec{c}+i\vec{w}}.
\]
For a sufficiently large $n$, we have $\mathbf{S}(\mathbf{p},\underline{\mathbf{\lambda}})_{-n\vec{c}+i\vec{w}}=0$. It follows that \[\Hom(\mathcal{M},\uptau \mathcal{L})=\Hom(\M,\uptau^2\mathcal{L})=0.\]
Using Auslander--Reiten formulas, we obtain that
$\Ext^1(\mathcal{L},\mathcal{M})=\Ext^1(\uptau \mathcal{L},\mathcal{M})=0$, and finish the proof.
\end{proof}

\begin{lemma}\label{lem:line-bundle-equality}
For any line bundle $\mathcal{L}$, in $\mathcal{D}\mathcal{H}_{\Lambda}^{\rm cl}(\mathcal{C}_d)$ we have
\begin{equation}\label{eq:weyl}
                         u_{\mathcal{L}}\star u_{\uptau \mathcal{L}}-q^{d}u_{\uptau \mathcal{L}}\star u_{\mathcal{L}}=1-q^{d}.
\end{equation}
\end{lemma}
\begin{proof}
    Recall that $p_i\vec{x}_i=\vec{c}$, write $2\vec{\omega}$ in the normal form, we have \[
    2\vec{\omega}=-\vec{c}+\sum_{i=1}^3(p_i-2)\vec{x}_i.
    \]
    Thus, we have  ${\rm D}\Ext^1(\uptau \mathcal{L},\mathcal{L})\cong\Hom(\mathcal{L},\uptau^2 \mathcal{L})=0$. Since line bundles are exceptional, we get that $\Hom(\mathcal{L},\uptau \mathcal{L})=0$ and
$\dim_{\mathbb{F}_{q^d}}\Ext^1(\mathcal{L},\uptau \mathcal{L})=1$.
Noting that $^\ast\uptau \mathbf{l}=-\mathbf{l}^\ast$, we have \[\mathbbl{\Lambda}(\mathbf{l}^\ast,(\uptau\mathbf{l})^\ast)=-\mathbbl{\Lambda}(^\ast\mathbf{l},\mathbf{l}^\ast)=\mathbbl{\Lambda}(\mathbb{B}\mathbf{l},\mathbf{l}^\ast)=d.\]
Applying the ideal relation $\mathfrak{I}$ to $\mathcal{L}$ and $\uptau\mathcal{L}$, we obtain
\begin{equation}\label{eq:ideal-rel-weight-3}
    u_{\mathcal{L}\oplus\uptau \mathcal{L}}=v^{-d}u_{\mathcal{L}}\star u_{\uptau\mathcal{L}}+(v^{2d}-1)v^{-d}.
\end{equation}
On the other hand, by the Hall multiplication, we have
\begin{equation}\label{eq:hall-product-weight-3}
u_{\uptau\mathcal{L}}\star u_{\mathcal{L}}=v^{-d}u_{\mathcal{L}\oplus \uptau \mathcal{L}}.
\end{equation}
Hence, by \eqref{eq:ideal-rel-weight-3} and \eqref{eq:hall-product-weight-3}, we finish the proof.
\end{proof}
\begin{theorem}\label{cohzizhxd}
    Let $\mathbb{X}$ be a weighted projective line with weight sequence $\mathbf{p}=(p_1,p_2,p_3)$ such that $p_i\geq 3$ for $i=1,2,3$. Then $\mathcal{C}\mathcal{H}_{\mathbbl{\Lambda}}^{\rm cl}(\mathcal{C}_d)=\mathcal{D}\mathcal{H}_{\mathbbl{\Lambda}}^{\rm cl}(\mathcal{C}_d)$.
\end{theorem}
\begin{proof}
    Let us show that $u_{\M}\in \mathcal{C}\mathcal{H}_{\mathbbl{\Lambda}}^{\rm cl}(\mathcal{C}_d)$ for any $\M\in\C_d$ by proceeding induction on $({\rm rk}\ \M,\ell(\M_{\rm tor}))$ lexicographically. First of all, if $({\rm rk}\ \M,\ell(\M_{\rm tor}))=(0,0)$, i.e. $\M$ is the zero object, clearly, we have $u_{\M}\in \mathcal{C}\mathcal{H}_{\mathbbl{\Lambda}}^{\rm cl}(\mathcal{C}_d)$.

Let us fix a nonzero object $\M\in\C_d$. By Lemma \ref{lem:choice}, there exists a line bundle $\mathcal{N}$ such that $\Ext^1(\mathcal{N},\M)=0$. Then
    \begin{equation}\label{umn58}
        u_{\mathcal{N}}\star u_{\M}=v^{\mathbbl{\Lambda}(\mathbf{n}^\ast,\mathbf{m}^\ast)}u_{\mathcal{N}\oplus \mathcal{M}}.
    \end{equation}
Using the ideal relation, we get
    \begin{equation}\label{unm59}
        u_{\mathcal{M}\oplus \mathcal{N}}=v^{-\mathbbl{\Lambda}(\mathbf{m}^\ast,\mathbf{n}^\ast)}u_{\M}\star u_{\mathcal{N}}+\sum_{[\mathcal{F}]\neq [\mathcal{N}],[\mathcal{G}]}v^{\mathbbl{\Lambda}((\mathbf{m}+\mathbf{n})^\ast,\mathbf{g}^\ast)+\lr{\mathbf{m}-\mathbf{g},\mathbf{n}}_d}|_\mathcal{F}\Hom(\mathcal{N},\uptau \mathcal{M})_{\uptau \G}|u_{\mathcal{G}}\star u_{\mathcal{F}}.
    \end{equation}
    Set $\lambda_{\mathcal{X}}:=\mathbbl{\Lambda}(\mathbf{m}^\ast,\mathbf{x}^\ast)$ for any $\mathcal{X}\in\mathcal{C}_d$ and $a:={\mathbbl{\Lambda}((\mathbf{m}+\mathbf{n})^\ast,\mathbf{g}^\ast)+\lr{\mathbf{m}-\mathbf{g},\mathbf{n}}_d}$. Using \eqref{umn58} and \eqref{unm59}, we obtain
    \begin{equation}\label{eq:induction-exceptional-subalg}
        v^{2\lambda_{\mathcal{N}}}u_{\mathcal{N}}\star u_{\M}-u_{\M}\star u_{\mathcal{N}}=\sum_{[\mathcal{F}]\neq [\mathcal{N}],[\mathcal{G}]}v^{a+\lambda_{\mathcal{N}}}|_\mathcal{F}\Hom(\mathcal{N},\uptau \mathcal{M})_{\uptau \G}|u_{\mathcal{G}}\star u_{\mathcal{F}}.
    \end{equation}
    Note that for each $\mathcal{F}$ and $\mathcal{G}$ in \eqref{eq:induction-exceptional-subalg}, we have an exact sequence \[\mathcal{F}\rightarrowtail \mathcal{N}\xrightarrow{f} \uptau \M\twoheadrightarrow \uptau\mathcal{G}.
    \]
    Since ${\rm rk}\ \mathcal{N}=1$, we conclude that ${\rm rk}\ \mathcal{F}=0$ or  $1$. If ${\rm rk}\ \mathcal{F}=0$, then ${\rm rk}\ \im f=1$. Thus, \[{\rm rk}\ \mathcal{G}={\rm rk}\ \uptau \mathcal{G}={\rm rk}\ \uptau\M-1={\rm rk}\ \M-1<{\rm rk}\ \M.\]
    In this case, we also have ${\rm rk}\ \mathcal{F}<{\rm rk}\ \M$.

    If ${\rm rk}\ \mathcal{F}=1$, i.e., $\mathcal{F}$ is a line bundle, then $u_{\F}\in\mathcal{C}\mathcal{H}_{\mathbbl{\Lambda}}^{\rm cl}(\mathcal{C}_d)$ and ${\rm rk}\ \im f=0$. That is, $\im f$ is a torsion sheaf. It follows that ${\rm rk}\ \mathcal{G}={\rm rk}\ \M$. Moreover, we have the following commutative diagram of exact sequences:
    \[
    \xymatrix{\im f\ar@{=}[d]\ar@{>->}[r]& (\uptau \M)_{\rm tor}\ar@{>->}[d]\ar@{->>}[r] &(\uptau \M)_{\rm tor}/\im f\ar@{>->}[d]\\
    \im f\ar@{>->}[r]& \uptau \M\ar@{->>}[d]\ar@{->>}[r]&\uptau \mathcal{G}\ar@{->>}[d]\\
    &\uptau \M/(\uptau \M)_{\rm tor}\ar[r]^-{\cong}&\uptau \mathcal{G}/((\uptau \M)_{\rm tor}/\im f).
    }
    \]
    Since $\uptau \M/(\uptau \M)_{\rm tor}$ is torsion-free,
    we conclude that $(\uptau \M)_{\rm tor}/\im f\cong (\uptau \mathcal{G})_{\rm tor}$. Noting that $\mathcal{F}\ncong \mathcal{N}$, we have $\im f\neq 0$, and then $\ell(\im f)>0$. Consequently, \[\ell(\mathcal{G}_{\rm tor})=\ell(\uptau \mathcal{G})_{\rm tor})<\ell((\uptau \mathcal{M})_{\rm tor})=\ell(\M_{{\rm tor}}).\]
   In both cases, the summands on the right hand side of \eqref{eq:induction-exceptional-subalg} belong to $\mathcal{C}\mathcal{H}_{\mathbbl{\Lambda}}^{\rm cl}(\mathcal{C}_d)$ by induction. In what follows, for the sake of simplicity in writing, we write $x\equiv y\pmod{\mathcal{C}\mathcal{H}_{\mathbbl{\Lambda}}^{\rm cl}(\mathcal{C}_d)}$ to mean that $x-y\in\mathcal{C}\mathcal{H}_{\mathbbl{\Lambda}}^{\rm cl}(\mathcal{C}_d)$.
   Thus, we have
    \begin{equation}\label{eq:simplify-reduction-formula}
        v^{2\lambda_{\N}}u_\N\star u_\M\equiv u_\M\star u_\N \pmod{\mathcal{C}\mathcal{H}_{\mathbbl{\Lambda}}^{\rm cl}(\mathcal{C}_d)}.
    \end{equation}
    By Lemma \ref{lem:choice}, there exists a line bundle $\mathcal{L}$ such that $\Ext^1(\mathcal{L},\mathcal{M})=\Ext^1(\uptau \mathcal{L},\M)=0$ and $\Hom(\mathcal{L},\mathcal{M})\ne0$.
    Applying \eqref{eq:simplify-reduction-formula} to $\mathcal{L}$ and $\uptau \mathcal{L}$, we obtain
    \begin{align*}
        u_\M\star u_\L&\equiv v^{2\lambda_\L}u_\L\star u_\M \pmod{\mathcal{C}\mathcal{H}_{\mathbbl{\Lambda}}^{\rm cl}(\mathcal{C}_d)},\\
        u_\M\star u_{\uptau \L}&\equiv v^{2\lambda_{\uptau \L}} u_{\uptau \L}\star u_{\M} \pmod{\mathcal{C}\mathcal{H}_{\mathbbl{\Lambda}}^{\rm cl}(\mathcal{C}_d)}.
    \end{align*}
    Noting that $u_{\L}, u_{\uptau\L}\in\mathcal{C}\mathcal{H}_{\mathbbl{\Lambda}}^{\rm cl}(\mathcal{C}_d)$, we get
    \[
    u_{\M}\star u_{\L}\star u_{\uptau\L}\equiv v^{2\lambda_{\L}}u_{\L}\star u_{\M}\star u_{\uptau \L}\equiv v^{2\lambda_{\L}+2\lambda_{\uptau\L}}u_{\L}\star u_{\uptau\L}\star u_{\M} \pmod{\mathcal{C}\mathcal{H}_{\mathbbl{\Lambda}}^{\rm cl}(\mathcal{C}_d)},
    \]
    \[
    u_{\M}\star u_{\uptau\L}\star u_{\L}\equiv v^{2\lambda_{\uptau\L}}u_{\uptau \L}\star u_{\M}\star u_{\L}\equiv v^{2\lambda_{\L}+2\lambda_{\uptau\L}}u_{\uptau\L}\star u_{\L}\star u_{\M} \pmod{\mathcal{C}\mathcal{H}_{\mathbbl{\Lambda}}^{\rm cl}(\mathcal{C}_d)}.
    \]
    It follows that
    \[
    u_{\M}\star(u_{\L}\star u_{\uptau\L}-v^{2d}u_{\uptau \L}\star u_{\L})\equiv v^{2\lambda_{\L}+2\lambda_{\uptau\L}}(u_{\L}\star u_{\uptau\L}-v^{2d}u_{\uptau\L}\star u_{\L})\star u_{\M} \pmod{\mathcal{C}\mathcal{H}_{\mathbbl{\Lambda}}^{\rm cl}(\mathcal{C}_d)}.
    \]
    Using Lemma \ref{lem:line-bundle-equality}, we obtain
    \[
    (1-q^{d})(1-q^{\lambda_{\L}+\lambda_{\uptau\L}})u_M\in \mathcal{C}\mathcal{H}_{\mathbbl{\Lambda}}^{\rm cl}(\mathcal{C}_d).
    \]
    Noting that $1-q^{d}\neq 0$ and
    \[
\lambda_{\L}+\lambda_{\uptau\L}=\mathbbl{\Lambda}(\mathbf{m}^\ast,\mathbf{l}^\ast)+\mathbbl{\Lambda}(\mathbf{m}^\ast,(\uptau\mathbf{l})^\ast)=\lr{\mathbf{l},\mathbf{m}}_d\neq 0,
    \]
    we obtain that  $u_\M\in \mathcal{C}\mathcal{H}_{\mathbbl{\Lambda}}^{\rm cl}(\mathcal{C}_d)$. Therefore, we complete the proof.
\end{proof}
Let $\mathcal{AH}_{\mathbbl{\Lambda}}(\mathbb{X})$ be the $\mathbb{Q}(v)$-subalgebra of $\hat{\mathcal{T}}_{\mathbbl{\Lambda}}$ generated by the quantum cluster characters $X_\M$ for all $\M\in \mathcal{C}_d$.
\begin{corollary}\label{tuilun512}
It holds that $\mathcal{AH}_{\mathbbl{\Lambda}}(\mathbb{X})=\A_{\mathbbl{\Lambda}}(\X)$.
\end{corollary}
\begin{proof}
It is proved by Theorem \ref{cohzizhxd} and Proposition \ref{prop:homorphism-hall-torus}.
\end{proof}

\subsection{Quantum cluster algebras of weighted projective lines with three weights}\label{ss:realization-quantum-cluster-algebra}
In this subsection, we still assume that $\X$ is a weighted projective line with weight sequence $\mathbf{p}=(p_1,p_2,p_3)$ such that $p_1,p_2,p_3\geq 3$.
By our assumption that $p_1,p_2,p_3$ are odd, the quantum cluster algebra $\A_q(\mathbbl{\Lambda}_\mathcal {T},\mathbb{B}_\mathcal{T})$ is never acyclic for any basic tilting sheaf $\mathcal{T}$.
The aim of this subsection is to prove the following.
\begin{theorem}\label{theorem5.3}
     Let $\mathcal{T}=\bigoplus_{i=1}^m\mathcal{T}_i$ be a basic tilting sheaf of $\mathbb{X}$. Then the homomorphism $\xi$ in Proposition \ref{prop:homorphism-hall-torus} induces an isomorphism of algebras
     \[
     \mathcal{D}\mathcal{H}_{\mathbbl{\Lambda}}^{\rm cl}(\mathcal{C}_d)\cong \A_q(\mathbbl{\Lambda}_{\mathcal{T}},\mathbb{B}_{\mathcal{T}}).
     \]
\end{theorem}
\begin{proof}
It is proved by Proposition \ref{prop:homorphism-hall-torus2}, Corollary \ref{tuilun512} and Theorem \ref{thm:quantum-cluster-algebra-wpl}.
\end{proof}

In what follows, let us establish Proposition \ref{prop:homorphism-hall-torus2}. For this end, we give some lemmas in the following.

\begin{lemma}\label{lem:expansion-zero}
    Let $\mathcal{Y}$ be an exceptional sheaf of $\X$. For any $r\in \mathcal{D}\mathcal{H}_{\mathbbl{\Lambda}}^{\rm cl}(\mathcal{C}_d)$,
    there are $b_0,\ldots, b_N\in\mathbb{Q}(v)$ with $b_N=1$ and $N\geq 1$ such that
    \begin{align}\label{eq:expansion-zero}
\sum_{i=0}^Nb_iu_{\mathcal{Y}}^i\star r\star u_{\mathcal{Y}}^{N-i}=0
    \end{align}
    holds in $\mathcal{D}\mathcal{H}_{\mathbbl{\Lambda}}^{\rm cl}(\mathcal{C}_d)$.
\end{lemma}
\begin{proof}
    By linearity, it suffices to prove \eqref{eq:expansion-zero} for $r=u_{\mathcal{Z}}$, where $\mathcal{Z}$ is an arbitrary sheaf.
    Write $L_{\mathcal{Y}}$ and $R_{\mathcal{Y}}$ as the linear operators of left and right multiplication by $u_{\mathcal{Y}}$, respectively.
     For proving \eqref{eq:expansion-zero} for $u_{\mathcal{Z}}$, it suffices to show that there exist nonzero scalars $c_1,\ldots,c_t\in\mathbb{Q}(v)$ such that
    \begin{align}\label{eq:equiv-operator}
    (L_{\mathcal{Y}}-c_tR_{\mathcal{Y}})\cdots (L_{\mathcal{Y}}-c_1R_{\mathcal{Y}})u_{\mathcal{Z}}=0.
    \end{align}

    Let us prove \eqref{eq:equiv-operator} by induction on the nonnegative integer
    \[
    t(\mathcal{Z}):=\dim_{\mathbb{F}_{q^d}}\Ext^1(\mathcal{Y},\mathcal{Z})+\dim_{\mathbb{F}_{q^d}}\Ext^1(\mathcal{Z},\mathcal{Y}).
    \]
    If $t(\mathcal{Z})=0$, then
    \[
u_{\mathcal{Y}}\star u_{\mathcal{Z}}=v^{\mathbbl{\Lambda}(\mathbf{y}^\ast,\mathbf{z}^\ast)}u_{\mathcal{Y}\oplus \mathcal{Z}}\quad \text{and}\quad u_{\mathcal{Z}}\star u_{\mathcal{Y}}=v^{\mathbbl{\Lambda}(\mathbf{z}^\ast,\mathbf{y}^\ast)}u_{\mathcal{Y}\oplus \mathcal{Z}}.
    \]
    It follows that $(L_{\mathcal{Y}}-q^{\mathbbl{\Lambda}(\mathbf{y}^\ast,\mathbf{z}^\ast)}R_{\mathcal{Y}})u_{\mathcal{Z}}=0$,
    and \eqref{eq:equiv-operator} holds.

    Now assume that $t(\mathcal{Z})>0$ and \eqref{eq:equiv-operator} holds for any sheaf $\mathcal{W}$ with $t(\mathcal{W})<t(\mathcal{Z})$.
    By the Hall multiplication, we have
    \begin{align}\label{awfj}
        (L_{\mathcal{Y}}-q^{\mathbbl{\Lambda}(\mathbf{y}^\ast,\mathbf{z}^\ast)-s(\mathcal{Z})}R_{\mathcal{Y}})u_{\mathcal{Z}}=\sum_{[\mathcal{W}]}a_{\mathcal{W}}u_{\mathcal{W}},
    \end{align}
    where $s(\mathcal{Z}):=\dim_{\mathbb{F}_{q}}\Ext^1(\mathcal{Y},\mathcal{Z})-\dim_{\mathbb{F}_{q}}\Ext^1(\mathcal{Z},\mathcal{Y})$, and $a_{\mathcal{W}}\in\mathbb{Q}(v)$ is nonzero provided that there is a non-split exact sequence
    \[\mathcal{Z}\rightarrowtail\mathcal{W}\twoheadrightarrow \mathcal{Y}\quad\text{or}\quad \mathcal{Y}\rightarrowtail\mathcal{W}\twoheadrightarrow \mathcal{Z}.
    \]
    Let us first consider the first exact sequence $\mathcal{Z}\rightarrowtail\mathcal{W}\twoheadrightarrow \mathcal{Y}$.
    Since it is non-split, the connecting morphism $\Hom(\mathcal{Y},\mathcal{Y})\to \Ext^{1}(\mathcal{Y},\mathcal{Z})$ is non-zero.
    Since $\Ext^1(\mathcal{Y},\mathcal{Y})=0$, we get $\dim_{\mathbb{F}_{q^d}}\Ext^1(\mathcal{Y},\mathcal{W})<\dim_{\mathbb{F}_{q^d}}\Ext^1(\mathcal{Y},\mathcal{Z})$.
    Applying $\Hom(-,\mathcal{Y})$ yields that $\Ext^1(\mathcal{Z},\mathcal{Y})\cong \Ext^1(\mathcal{W},\mathcal{Y})$.
    Thus, we obtain $t(\mathcal{W})<t(\mathcal{Z})$. Dually, one can show that $t(\mathcal{W})<t(\mathcal{Z})$ for the second short exact sequence.

    By induction, for each $\mathcal{W}$ in \eqref{awfj} with $a_{\mathcal{W}}\neq0$, there are nonzero
    $c_{1,\mathcal{W}},\ldots, c_{l_{\mathcal{W}},\mathcal{W}}\in\mathbb{Q}(v)$ such that
    \[(L_{\mathcal{Y}}-c_{1,\mathcal{W}}R_{\mathcal{Y}})\cdots (L_{\mathcal{Y}}-c_{l_{\mathcal{W}},\mathcal{W}}R_{\mathcal{Y}})u_{\mathcal{W}}=0.
    \]
    Clearly, $L_{\mathcal{Y}}R_{\mathcal{Y}}=R_{\mathcal{Y}}L_{\mathcal{Y}}$. Thus, we have $(L_{\mathcal{Y}}-aR_{\mathcal{Y}})(L_{\mathcal{Y}}-bR_{\mathcal{Y}})=(L_{\mathcal{Y}}-bR_{\mathcal{Y}})(L_{\mathcal{Y}}-aR_{\mathcal{Y}})$
    for any $a,b\in \mathbb{Q}(v)$.
    It follows that
    \[
   (L_{\mathcal{Y}}-q^{\mathbbl{\Lambda}(\mathbf{y}^\ast,\mathbf{z}^\ast)-s(\mathcal{Z})}R_{\mathcal{Y}}) \prod_{[\mathcal{W}],a_{\mathcal{W}}\neq 0}(\prod_{i=1}^{l_{\mathcal{W}}}(L_{\mathcal{Y}}-c_{i,\mathcal{W}}R_{\mathcal{W}}))u_{\mathcal{Z}}=0.
    \]
    Therefore, we complete the proof.
\end{proof}

Let $x\in \mathcal{D}\mathcal{H}_{\mathbbl{\Lambda}}^{\rm cl}(\mathcal{C}_d)$. We say $x$ is {\em left regular} in
$\mathcal{D}\mathcal{H}_{\mathbbl{\Lambda}}^{\rm cl}(\mathcal{C}_d)$ if for any $r\in \mathcal{D}\mathcal{H}_{\mathbbl{\Lambda}}^{\rm cl}(\mathcal{C}_d)$
such that $x\star r=0$, we have $r=0$. Dually, we can define the notion of {\em right regular} elements.
\begin{lemma}\label{lem:regular-left-right}
    For any line bundle $\mathcal{L}$, $u_{\mathcal{L}}$ is left and right regular in $\mathcal{D}\mathcal{H}_{\mathbbl{\Lambda}}^{\rm cl}(\mathcal{C}_d)$.
\end{lemma}
\begin{proof}
    Let $x:=u_{\mathcal{L}}$ and $y:=u_{\uptau \mathcal{L}}$. We first show that $x$ is left regular.
    By \eqref{eq:weyl}, we have
    \begin{align}\label{eq:simplify-xy}
        x\star y-q^{d}y\star x=1-q^{d}.
    \end{align}
    Suppose $x\star r=0$ for some $r\in \mathcal{D}\mathcal{H}_{\mathbbl{\Lambda}}^{\rm cl}(\mathcal{C}_d)$. By using \eqref{eq:simplify-xy} and induction,
    we get \begin{equation}\label{yzjiaohuan}
    x\star y^j\star r=(1-q^{dj})y^{j-1}\star r\end{equation} for any $j\geq1$.
    Applying Lemma \ref{lem:expansion-zero} to $\uptau \mathcal{L}$ and $r$, we conclude that there are scalars $b_0,\ldots, b_N\in \mathbb{Q}(v)$ with $b_N=1$ and $N\geq 1$ such that
    \[
    \sum_{i=0}^Nb_iy^i\star r\star y^{N-i}=0.
    \]
    If $i<N$, by using \eqref{yzjiaohuan}, we get $$x^N\star y^i\star r\star y^{N-i}=\prod\limits_{j=1}^i(1-q^{dj})x^{N-i}\star r\star y^{N-r}=0.$$
    Thus, we obtain
    \[
    0=x^N\star\sum_{i=1}^Nb_iy^i\star r\star y^{N-i}=x^N\star y^N\star r=\prod_{j=1}^N(1-q^{dj})r
    \]
    and then $r=0$. Hence, $x$ is left regular.

    Now assume that $r\star x=0$ for some $r\in \mathcal{D}\mathcal{H}_{\mathbbl{\Lambda}}^{\rm cl}(\mathcal{C}_d)$. Applying Lemma \ref{lem:expansion-zero} to $\mathcal{L}$ and $r$, we get that there are scalars $c_0,\ldots, c_{N'}\in \mathbb{Q}(v)$ with $c_{N'}=1$ and $N'\geq 1$ such that
    \begin{equation}\label{rxrgl}
    \sum_{i=0}^{N'}c_i\star x^i\star r\star x^{N'-i}=0.\end{equation}
     Since $r\star x=0$, by \eqref{rxrgl}, we have $x^{N'}\star r=0$. Since we have proved that $x$ is left regular, we get that $r=0$.
     Hence, $x$ is right regular. Therefore, we finish the proof.
\end{proof}
\begin{lemma}\label{lem:regular-exceptional-sheaf}
    For any exceptional sheaf $\mathcal{F}$, $u_{\mathcal{F}}$ is left and right regular in $\mathcal{D}\mathcal{H}_{\mathbbl{\Lambda}}^{\rm cl}(\mathcal{C}_d)$.
\end{lemma}
\begin{proof}
    According to the arguments in the last paragraph of the proof of Lemma \ref{lem:regular-left-right}, it suffices to show that $u_{\mathcal{F}}$ is left regular. Note that  every exceptional sheaf is a direct summand of a basic cluster-tilting object and $\mathcal{T}_{\rm can}$ is a baisc cluster-tilting object consisting of line bundles. By Theorem \ref{thm:cluster-tilting-graph} and Lemma \ref{lem:regular-left-right}, it suffices to show that if $\M=\bigoplus_{i=1}^m\M_i$ is a basic cluster-tilting object such that $u_{\M_1},\ldots,u_{\M_m}$ are left regular, then $u_{\M_k^\ast}$ is also left regular, where $\M_k^\ast$ is the other complement of $\bigoplus_{i\neq k}\M_i$.

Let  ${\bf a}_{\pm}=[\pm\mathbb{B}_{\mathcal{M}}^{\bullet k}]_+$. By Corollary \ref{cor:exchange-formula}, we have
 \[
    {u}_{\mathcal{M}_k}\star{u}_{\mathcal{M}_k^\ast}=v^{-\mathbbl{\Lambda}_{\mathcal{M}}({\bf a}_+,{\bf e}_k)}u_{\mathcal{M}({\bf a}_+)}+v^{-\mathbbl{\Lambda}_{\mathcal{M}}({\bf a}_-,{\bf e}_k)}u_{\mathcal{M}({\bf a}_-)}.
    \]
    Write $x:=u_{\M_k}$, $z:=u_{\M_k^\ast}$, $A:=v^{-\mathbbl{\Lambda}_{\mathcal{M}}({\bf a}_+,{\bf e}_k)}u_{\mathcal{M}({\bf a}_+)}$ and $B=v^{-\mathbbl{\Lambda}_{\mathcal{M}}({\bf a}_-,{\bf e}_k)}u_{\mathcal{M}({\bf a}_-)}$. A direct computation in $\mathcal{D}\mathcal{H}_{\mathbbl{\Lambda}}^{\rm cl}(\mathcal{C}_d)$ yields
    \[
    x\star A=q^{\mathbbl{\Lambda}_{\M}(e_k,\mathbf{a}_+)}A\star x,~~x\star B=q^{\mathbbl{\Lambda}_{\M}(e_k,\mathbf{a}_-)}B\star x,~~A\star B=q^{\mathbbl{\Lambda}_{\M}(\mathbf{a}_+,\mathbf{a}_-)}B\star A.
    \]

    Take any $r\in \mathcal{D}\mathcal{H}_{\mathbbl{\Lambda}}^{\rm cl}(\mathcal{C}_d)$ such that $z\star r=0$. Then $0=x\star z\star r=A\star r+B\star r$, i.e., $A\star r=-B\star r$. Applying Lemma \ref{lem:expansion-zero} to $\M_k$ and $r$, there are $b_0,\ldots, b_N\in \mathbb{Q}(v)$ with $b_N=1$ and $N\geq 1$ such that
    \[
    \sum_{i=1}^Nb_iu_{\M_k}^i\star r\star u_{\M_k}^{N-i}=0.
    \]
    Denote by $w_i:=b_iu_{\M_k}^i\star r\star u_{\M_k}^{N-i}$. By a direct calculation, we obtain
    \[
    A\star w_i=-q^{id}B\star w_i.
    \]
    Inductively, we have
    \[
    A^j\star w_i=(-1)^jq^{\frac{j(j-1)}{2}\mathbbl{\Lambda}_{\M}(\mathbf{a}_+,\mathbf{a}_-)+ijd}B^j\star w_i.
    \]
    For each $0\leq j\leq N$, by applying $A^j$ to $\sum_{i=0}^Nw_i=0$, we obtain
    $$w_0+q^{jd}w_1+q^{2jd}w_2\cdots+q^{Njd}w_N=0,$$ since $B^j$ is left regular. That is, we have a linear system of equations
    whose coefficient determinant is a Vandermonde determinant with distinct nodes $q^{id}$ for $0\leq i\leq N$.
     It follows that $w_i=0$ for all $0\leq i\leq N$. In particular, $w_N=x^N\star r=0$. We conclude that $r=0$, since $x$ is left regular.
     Therefore, $z$ is left regular, and we complete the proof.
\end{proof}
Let $\mathcal{T}$ be a basic tilting sheaf. Recall that $\mathcal{P}(\mathcal{T})$ is the subalgebra of $\mathcal{D}\mathcal{H}_{\mathbbl{\Lambda}}^{\rm cl}(\mathcal{C}_d)$ generated by $u_\M$ for all $\M\in \operatorname{add}\mathcal{T}$.
Define
\[
\mathscr{L}(\mathcal{T}):=\{r\in \mathcal{D}\mathcal{H}_{\mathbbl{\Lambda}}^{\rm cl}(\mathcal{C}_d)\mid \exists\ \M\in \operatorname{add} \mathcal{T}~\text{s.t.}~u_\M \star r\in \mathcal{P}(\mathcal{T})\}.
\]
By definition, clearly, we have $\mathcal{P}(\mathcal{T})\subseteq \mathscr{L}(\mathcal{T})$.
\begin{lemma}\label{lem:injective-auxi-subalge}
It holds that $\mathscr{L}(\mathcal{T})$ is a subalgebra of $\mathcal{D}\mathcal{H}_{\mathbbl{\Lambda}}^{\rm cl}(\mathcal{C}_d)$ and
         the restriction map $\xi|_{\mathscr{L}(\mathcal{T})}:\mathscr{L}(\mathcal{T})\to \hat{\mathcal{T}}_{\mathbbl{\Lambda}}$ is injective.
\end{lemma}
\begin{proof}
Note that for any $\M,\M'\in \operatorname{add} \mathcal{T}$, we have \begin{equation}\label{ptnjh}
u_{\M}\star u_{\M'}=v^{\mathbbl{\Lambda}({\mathbf{m}}^\ast,{\mathbf{m}'}^\ast)}u_{\M\oplus\M'}
=q^{\mathbbl{\Lambda}({\mathbf{m}}^\ast,{\mathbf{m}'}^\ast)}u_{\M'}\star u_{\M}.\end{equation}
Clearly, $\mathscr{L}(\mathcal{T})$ is closed under scalar multiplications.
For any $r,r'\in \mathscr{L}(\mathcal{T})$, we have $u_{\M}\star r, u_{\M'}\star r'\in\mathcal{P}(\mathcal{T})$
for some $\M,\M'\in \operatorname{add} \mathcal{T}$.
It follows that $u_{\M\oplus \M'}\star(r+r')\in \mathcal{P}(\mathcal{T})$. Thus, $\mathscr{L}(\mathcal{T})$ is a subspace of $\mathcal{D}\mathcal{H}_{\mathbbl{\Lambda}}^{\rm cl}(\mathcal{C}_d)$.
Set $p:=u_\M\star r$ and $p':=u_{\M'}\star r'$. Since $p\in \mathcal{P}(\mathcal{T})$, using \eqref{ptnjh}, we conclude that there is an $h\in \mathcal{P}(\mathcal{T})$ such that $u_{\M'}\star p=h\star u_{\M'}$. It follows that
  \[
  u_{\M'}\star u_{\M}\star r\star r'=u_{\M'}\star p\star r'=h\star u_{\M'}\star r'=h\star p'\in \mathcal{P}(\mathcal{T}).
  \]
  Thus, $r\star r'\in \mathscr{L}(\mathcal{T})$. That is, $\mathscr{L}(\mathcal{T})$ is a subalgebra.

  Take any $r\in \mathscr{L}(\mathcal{T})$ such that $\xi(r)=0$. Then $u_{\M}\star r\in \mathcal{P}(\mathcal{T})$ for some $\M\in \operatorname{add}\mathcal{T}$. It follows that $\xi(u_{\M}\star r)=\xi(u_\M)\xi(r)=0$.
  By Corollary \ref{cor:injective-polynomial-subalg}, we obtain $u_{\M}\star r=0$. By Lemma \ref{lem:regular-exceptional-sheaf} and \eqref{ptnjh}, $u_{\M}$ is a product of some left regular elements. Thus, we get that $r=0$.
   That is, $\xi|_{\mathscr{L}(\mathcal{T})}$ is injective.
\end{proof}

\begin{lemma}\label{lem:identity-hall-auxi}
It holds that $\mathscr{L}(\mathcal{T})=\mathcal{D}\mathcal{H}_{\mathbbl{\Lambda}}^{\rm cl}(\mathcal{C}_d)$.
\end{lemma}
\begin{proof}
    According to Theorem \ref{cohzizhxd}, it suffices to show that $u_{\mathcal{V}}\in \mathscr{L}(\mathcal{T})$ for any exceptional sheaf $\mathcal{V}$.
By Theorem \ref{thm:cluster-tilting-graph}, every exceptional sheaf is a direct summand of a basic cluster-tilting sheaf which can be obtained from $\mathcal{T}$ by finite steps of mutations.
Thus, we can proceed induction on the length of mutation sequence.
    By definition, $u_{\mathcal{T}_i}\in \mathscr{L}(\mathcal{T})$ for any $1\leq i\leq m$.
     Let $\mathcal{F}=\bigoplus_{i=1}^m\mathcal{F}_i$ be a basic cluster-tilting sheaf and assume that $u_{\mathcal{F}_i}\in \mathscr{L}(\mathcal{T})$ for any $1\leq i\leq m$.
     Let $\mathcal{F}_k^\ast\not\cong \mathcal{F}_k$ be the other complement of $\mathcal{F}_1\oplus\cdots\oplus \mathcal{F}_{k-1}\oplus \mathcal{F}_{k+1}\oplus\cdots\oplus \mathcal{F}_m$.
    By Corollary \ref{cor:exchange-formula} and the induction hypothesis, we have $E:=u_{\mathcal{F}_k^\ast}\star u_{\mathcal{F}_k}\in \mathscr{L}(\mathcal{T})$.
    Applying the algebra homomorphism $\xi$ and Theorem \ref{thm:quantum-cluster-algebra-wpl}, we have
    $\xi(u_{\mathcal{F}_k^\ast})=X_{\mathcal{F}_k^\ast}$ is a quantum cluster variable of $\A(\mathbbl{\Lambda}_{\mathcal{T}},\mathbb{B}_{\mathcal{T}})$
    with the initial cluster variables $X_{\mathcal{T}_1},\ldots, X_{\mathcal{T}_m}$. By the quantum Laurent phenomenon,
    $X_{\mathcal{F}_k^\ast}$ is a Laurent polynomial in $X_{\mathcal{T}_1},\ldots, X_{\mathcal{T}_m}$. Thus, there is an $\M\in \operatorname{add}\mathcal{T}$ and $P\in \mathcal{P}(\mathcal{T})$ such that
    $\xi(u_{\M}\star u_{\mathcal{F}_k^\ast})=X_{\M}X_{\mathcal{F}_k^\ast}=\xi(P)$ is  a polynomial in $X_{\mathcal{T}_1},\ldots, X_{\mathcal{T}_m}$. Then we have $\xi(u_{\M}\star u_{\mathcal{F}_k^\ast}-P)=0$.
Note that $(u_{\M}\star u_{\mathcal{F}_k^\ast}-P)\star u_{\mathcal{F}_k}=u_{\M}\star E-P\star u_{\mathcal{F}_k}\in \mathscr{L}(\mathcal{T})$ and
    \[
   \xi((u_{\M}\star u_{\mathcal{F}_k^\ast}-P)\star u_{\mathcal{F}_k})=\xi(u_{\M}\star u_{\mathcal{F}_k^\ast}-P)\xi( u_{\mathcal{F}_k})=0.
    \]
    According to Lemma \ref{lem:injective-auxi-subalge}, $\xi$ is injective on $\mathscr{L}(\mathcal{T})$. So, $(u_{\M}\star u_{\mathcal{F}_k^\ast}-P)\star u_{\mathcal{F}_k}=0$.
    By Lemma \ref{lem:regular-exceptional-sheaf}, $u_{\mathcal{F}_k}$ is right regular. Thus, $u_{\M}\star u_{\mathcal{F}_k^\ast}-P=0$. Then by definition, $u_{\mathcal{F}_k^\ast}\in \mathscr{L}(\mathcal{T})$.
Therefore, by induction, we complete the proof.
\end{proof}

\begin{proposition}\label{prop:homorphism-hall-torus2}
The homomorphism $\xi$ in Proposition \ref{prop:homorphism-hall-torus}
is injective.
\end{proposition}
\begin{proof}
It is proved by Lemmas \ref{lem:injective-auxi-subalge} and \ref{lem:identity-hall-auxi}.
\end{proof}

\section{Hall algebras associated to cluster categories of hereditary algebras}\label{ss:hall-algebra-acyclic-quiver}
In this section, we recall the Hall algebra $\mathcal{DH}_\Lambda^{\rm cl}(\A)$ associated to cluster categories of hereditary algebras from \cite{FuZh2}  and show that it is isomorphic to the corresponding specialized quantum cluster
algebra.

Let $Q$ be an acyclic valued quiver (cf. \cite{Rupel1,Rupel2}) with vertex set $\{1,\ldots, m\}$. For each vertex $i$ of $Q$, let $d_i\in \mathbb{N}^+$ be the corresponding valuation. Denote by $\A$ the category of finite-dimensional representations of $Q$ over $\mathbb{F}_q$, and $S_i$ the simple representation of $Q$ associated with the vertex $i$. Set $\mathcal{D}_i=\End(S_i)$ as the endomorphism algebra of $S_i$. Let $\mathcal{P}_\A$ and $\mathcal{I}_\A$ denote the full
subcategories of $\A$ consisting of projective and injective
representations, respectively. Denote by $\tau$ and $\nu$ the AR-translation and Nakayama functor of $\A$, respectively.

Let $R(Q)$ and $R'(Q)$ be the $m\times m$ matrices with the $i$-th row and $j$-th column elements given respectively by
\begin{equation}\label{rijdy}
r_{ij}=\dim_{\mathcal {D}_i}\Ext_{\mathcal{A}}^1(S_j,S_i)\end{equation}
and
\begin{equation}\label{drijdy}
r'_{ij}=\dim_{{\mathcal {D}_i}^{op}}\Ext_{\mathcal{A}}^1(S_i,S_j).\end{equation}
Define $B({Q})=R'({Q})-R({Q})$,
$E({Q})=I_{m}-R'({Q})$ and $E'({Q})=I_{m}-R({Q})$, where $I_{m}$ is the $m\times m$ identity matrix.
For any representation $X\in\A$, we use the corresponding lowercase boldface letter ${\bf x}$ to denote its dimension vector, and write $^\ast\x=E({Q})\x$ and $\x^\ast=E'({Q})\x$.
By enlarging $Q$ if necessary, we may assume that there exists
a skew-symmetric $m\times m$ integral matrix $\Lambda:=\Lambda(Q)=(\lambda_{ij})$ such that
\[
    \Lambda B(Q)=-\operatorname{diag}(d_1,\ldots,d_m).
\]
Thus, we can associate with the compatible pair
$(\Lambda,B(Q))$ the quantum cluster algebra
$\A_{\mathfrak{q}}(\Lambda,B(Q))$ and its specialization $\A_q(\Lambda,B(Q))$.

Recall that $\mathcal{T}_\Lambda$ is the specialized quantum torus.
For any $M\in{\A}$, $I\in\I_{\A}$ and $P\in\P_{\A}$, define the specialized {\em quantum cluster character} $X_{I[-1]\oplus M\oplus P[1]}$ in the quantum torus $\mathcal{T}_\Lambda$ by
\begin{equation}\label{qcltz}
X_{I[-1]\oplus M\oplus P[1]}=\sum\limits_{\mathbf{e}}v^{\lr{{\bf p}-\mathbf{e},\mathbf{m}-\mathbf{e}-\mathbf{i}}}|\mathrm{Gr}_{\mathbf{e}}M|
X^{({\bf p}-\mathbf{e})^\ast-^\ast(\mathbf{m}-\mathbf{e}-\mathbf{i})},\end{equation}
where $\mathrm{Gr}_{\bf{e}}M$ denotes the set of all subrepresentations $V$
of $M$ with $\Dim V= \bf{e}$.

Let $\mathcal{A}\mathcal{H}_\Lambda^{\circ}({Q})$ be the subalgebra of $\mathcal{T}_\Lambda$ generated by all the quantum cluster characters $X_M, X_{I[-1]}$ with $M\in{\A}, I\in\I_{\A}$. By \cite{Rupel2}, the specialized quantum cluster algebra $\A_q(\Lambda, B(Q))$ is generated by the quantum cluster characters $X_{M}, X_{I[-1]}$, where $M\in{\A}$ and $I\in \mathcal{I}_{\A}$ are indecomposable, and $M$ is rigid. Clearly, $\A_q(\Lambda, B(Q))\subseteq \mathcal{A}\mathcal{H}_\Lambda^{\circ}(Q)$.

Let $\mathcal{DH}_q(\A)$ denote the derived Hall algebra of the
bounded derived category $\D^b(\A)$.
The {\em $\Lambda$-twisted derived Hall algebra}
$\mathcal{DH}_{\Lambda}(\A)$ has the same underlying vector space
as $\mathcal{DH}_q(\A)$, with multiplication defined on basis
elements by
\[
    u_X\star u_Y :=
    v^{\Lambda(\mathbf{x}^\ast,\mathbf{y}^\ast)}
    u_X\ast u_Y
\]
for all $X,Y\in\D^b(\A)$.
Let $\mathcal {D}\mathcal {H}_\Lambda^{ec}(\A)$ be the subalgebra of $\mathcal {D}\mathcal {H}_\Lambda(\A)$ spanned by the elements
\[
\{u_{I[-1]\oplus M\oplus P[1]}\mid M\in \A, I\in \mathcal{I}_{\A}, P\in \mathcal{P}_\A
\}.
\]
The following is a direct consequence of Proposition \ref{twistderived}.
\begin{proposition}\label{elsubalgebra}
The algebra $\mathcal {D}\mathcal {H}_\Lambda^{ec}(\A)$ is generated by the elements $$\{u_{P[1]},u_{M},u_{I[-1]}~|~P\in\P_{\A},M\in\A,I\in\I_\A\}$$ and the following relations
\begin{flalign}\label{lgx2}
u_{P[1]}\star u_{Q[1]}=q^{\frac{1}{2}\Lambda({\bf p}^\ast,{\bf q}^\ast)}
u_{(P\oplus Q)[1]}
=q^{\Lambda({\bf p}^\ast,{\bf q}^\ast)}u_{Q[1]}\star u_{P[1]};\end{flalign}
\begin{flalign}\label{lgx7}u_{P[1]}\star u_{M}=q^{-\frac{1}{2}\Lambda({\bf p}^\ast,{\bf m}^\ast)-\lr{{\bf p},{\bf m}}}
\sum\limits_{[F],[P']}v^{\Lambda({\bf f}^\ast,{{\bf p}'}^\ast)}|{}_{P'}\Hom_{\A}(P,M)_F|u_{F}\star u_{P'[1]};
\end{flalign}
\begin{flalign}\label{lgx3}
u_{M}\star u_{N}=q^{\frac{1}{2}\Lambda({\bf m}^\ast,{\bf n}^\ast)+\lr{{\bf m},{\bf n}}}\sum_{[L]}\frac{|\mathrm{Ext}_{\A}^{1}(M,N)_{L}|}{|\mathrm{Hom}_{\A}(M,N)|}u_L;\end{flalign}
\begin{flalign}\label{lgx1}u_{I[-1]}\star u_{J[-1]}=
q^{\frac{1}{2}\Lambda({\bf i}^\ast,{\bf j}^\ast)}u_{(I\oplus J)[-1]}
=q^{\Lambda({\bf i}^\ast,{\bf j}^\ast)}u_{J[-1]}\star u_{I[-1]};\end{flalign}
\begin{flalign}\label{lgx6}u_{M}\star u_{I[-1]}=q^{-\frac{1}{2}\Lambda({\bf m}^\ast,{\bf i}^\ast)-\lr{{\bf m},{\bf i}}}
\sum\limits_{[G],[I']}v^{\Lambda({{\bf i}'}^\ast,{\bf g}^\ast)}|{}_{G}\Hom_{\A}(M,I)_{I'}|u_{I'[-1]}\star u_{G};\end{flalign}
\begin{flalign}\label{lgx8}u_{I[-1]}\star u_{P[1]}=q^{\Lambda({\bf i}^\ast,{\bf p}^\ast)-\lr{{\bf p},{\bf i}}}u_{P[1]}\star u_{I[-1]};\end{flalign}
for any $P,Q\in\P_{\A}$, $M,N\in\widetilde{\A}$ and $I,J\in\I_{\A}$.
\end{proposition}
In fact, we also have the following equations in $\mathcal {D}\mathcal {H}_\Lambda^{ec}(\A)$
\begin{flalign}\label{lgx5}
u_{M}\star u_{P[1]}=q^{-\frac{1}{2}\Lambda({\bf m}^\ast,{\bf p}^\ast)}u_{M\oplus
P[1]},\end{flalign}
\begin{flalign}\label{lgx4}u_{I[-1]}\star u_{M}=q^{-\frac{1}{2}\Lambda({\bf i}^\ast,{\bf m}^\ast)}u_{M\oplus
I[-1]}\end{flalign}
for any $P\in\P_{\A}$, $M\in\A$ and $I\in\I_{\A}$.

Let $\mathfrak{J}_1$ be the two-sided ideal of the derived Hall subalgebra $\mathcal {D}\mathcal {H}_\Lambda^{ec}({\A})$ generated by the elements $$\{u_{P[1]}-u_{\nu (P)[-1]}~|~P\in \mathcal{P}_\A\}.$$
Define \begin{equation}
\mathcal {D}\mathcal {H}_\Lambda^{{\rm cl}_1}({\A}):=\mathcal {D}\mathcal {H}_\Lambda^{ec}({\A})/\mathfrak{J}_1.\end{equation}

For any $M,N\in \A$, set
\[
r(M,N):=u_{M\oplus N}-\sum\limits_{\begin{smallmatrix}[D],[A],[I]\end{smallmatrix}}v^{\Lambda(({\bf m}+{\bf n})^*,{\bf a}^*)+\lr{{\bf m}-{\bf a},{\bf n}}}|_D\Hom_{\A}(N,\tau M)_{\tau A\oplus I}|u_{A}\star u_{D\oplus I[-1]},
\]
where each $A$ has the same maximal projective direct summand as $M$, and each $I\in\I_{\A}$.
Let $\mathfrak{J}$ be the two-sided ideal of the Hall algebra $\mathcal {D}\mathcal {H}_\Lambda^{{\rm cl}_1}({\A})$ generated by the elements
\[\{ r(M,N)\mid M, N\in \A\}.
\]

\begin{definition}\textup{(\cite[Definition 4.1]{FuZh2})}
The {\em Hall algebra $\mathcal {D}\mathcal {H}_\Lambda^{{\rm cl}}(\A)$ associated to the cluster category of $\A$} is defined to be the algebra \begin{equation*}\mathcal {D}\mathcal {H}_\Lambda^{{\rm cl}}(\A):=\mathcal {D}\mathcal {H}_\Lambda^{{\rm cl}_1}({\A})/\mathfrak{J}.\end{equation*}
\end{definition}

\begin{theorem}\textup{(\cite[Theorem 6.3]{FuZh2})}\label{thmm6.3}
The map $\sigma:\mathcal {D}\mathcal {H}_{\Lambda}^{{\rm cl}}({\A})\longrightarrow\mathcal {D}\mathcal {H}_{\Lambda}^{{\rm cl}}({\A})$ defined by
$$\sigma(u_{I[-1]\oplus M\oplus P[1]})=v^{\Lambda({\bf i}^\ast,({\bf m}-{\bf p})^\ast)+\Lambda({\bf m}^\ast,{\bf p}^\ast)}u_I\star u_{\tau M'\oplus \nu(P')[-1]}\star u_{\nu(P)}$$ for any $M=M'\oplus P'\in{\A}$, $I\in\I_{\A}$ and $P\in\P_{\A}$, where $P'$ is the maximal projective direct summand of $M$, is an automorphism of algebras. Moreover, the inverse map of $\sigma$ is given by the map $\sigma':\mathcal {D}\mathcal {H}_{\Lambda}^{{\rm cl}}({\A})\longrightarrow\mathcal {D}\mathcal {H}_{\Lambda}^{{\rm cl}}({\A})$ defined by
$$\sigma'(u_{I[-1]\oplus M\oplus P[1]})=v^{\Lambda({\bf i}^\ast,({\bf m}-{\bf p})^\ast)+\Lambda({\bf m}^\ast,{\bf p}^\ast)}u_{\nu^{-1}I}\star u_{\tau^{-1} M'\oplus \nu^{-1}(I')[1]}\star u_{P}$$ for any $M=M'\oplus I'\in{\A}$, $I\in\I_{{\A}}$ and $P\in\P_{{\A}}$, where $I'$ is the maximal injective direct summand of $M$.
\end{theorem}

Let $\mathcal {C}\mathcal {H}_\Lambda^{{\rm cl}}({\A})$ be the subalgebra of $\mathcal {D}\mathcal {H}_\Lambda^{\rm cl}({\A})$ generated by the elements $u_{I_i[-1]}$ and $u_{S_i}$ for all $1\leq i\leq m$, called the {\em composition subalgebra} of $\mathcal {D}\mathcal {H}_\Lambda^{{\rm cl}}({\A})$.
It is well-known that $u_M\in\mathcal {C}\mathcal {H}_\Lambda^{{\rm cl}}({\A})$ for any rigid $M\in\A$ (cf. \cite[Theorem 2]{ZhangP}). That is, the composition subalgebra $\mathcal {C}\mathcal {H}_\Lambda^{{\rm cl}}({\A})$ is generated by the elements $u_M$ and $u_{I[-1]}$, where $M\in \A$ is indecomposable and rigid, and $I\in \mathcal{I}_{\A}$ is indecomposable.

Let $\mathfrak{A}$ be a $\mathbb{Q}(v)$-algebra associated with $(\Lambda,Q)$. Assume that there exist elements $x_1,\ldots, x_m, y_1,\ldots, y_m$ in $\mathfrak{A}$ such that the following conditions hold:
\begin{flalign}
&x_kx_l=q^{\lambda_{kl}}x_lx_k,~1\leq k,l\leq m;\label{diyigx}\\
&y_kx_k=v^{c_k}\prod\limits_{\ell=1}^mx_\ell^{r_{\ell k}}+v^{c'_k}\prod\limits_{\ell=1}^mx_\ell^{r'_{\ell k}},~1\leq k\leq m~\text{and}~c_k,c'_k\in\mathbb{Z}\label{diergx},
\end{flalign}
where $r_{\ell k}$ and $r'_{\ell k}$ are given in \eqref{rijdy} and \eqref{drijdy}, respectively.
\begin{lemma}\label{lemmaxy}
Let $W$ be a left $\mathfrak{A}$-module and $w\in W$. If there exist adjacent vertices $i,j$ of ${Q}$ such that
$x_i. w=x_j. w=0$, then $w = 0$.
\end{lemma}
\begin{proof}
For any nonzero element $\alpha\in W$, define
$$S_\alpha=\{q^c(x_1^{a_1} \cdots x_m^{a_m} ).\alpha~|~c\in \mathbb{Z},a_1,\ldots,a_m\in\mathbb{N}\}~~\text{and}~~
N(\alpha) = \{ i ~|~1\leq i\leq m~\text{and}~ x_i .\alpha = 0\}.$$
Given a nonzero element $\gamma\in W$, by \eqref{diyigx}, it is easy to see that $N(\gamma)\subseteq N(\alpha)$ for any nonzero $\alpha\in S_\gamma$.

Suppose $w \neq 0$.
Choose a nonzero $w_0\in S_w$ such that $|N(w_0)|$ is maximal among the numbers $|N(s)|$ for all nonzero $s\in S_w$.
We claim that there is not a nonzero monomial $f$ of the variables $x_i$ with $i \notin N(w_0)$ such that $f$ annihilates $w_0$. Otherwise, take
such a monomial $x_{i_t} \cdots x_{i_1}$ with $i_1,\ldots, i_t \notin N(w_0)$ and degree $t$ minimal. It follows that $w':=x_{i_{t-1}}\cdots x_{i_1}.w_0\neq 0$ and $x_{i_t}.w'=0$.
By \eqref{diyigx}, $w'\in S_{w_0}\subseteq S_w$ and $N(w_0)\subseteq N(w')$.
Noting that $i_t\in N(w')$ and $i_t\notin N(w_0)$, we get $N(w_0)\varsubsetneq  N(w')$, which contradicts the
maximality of $w_0$.

Denote by $Q[N(w_0)]$ the full sub-quiver of $Q$ corresponding to the vertices in $N(w_0)$.
By the condition $x_i. w=0=x_j. w$, we deduce that  $i,j\in N(w)\subseteq N(w_0)$.
Let $Q'$ be a connected component of the quiver $Q[N(w_0)]$ containing the edge $\xymatrix{i\ar@{-}[r]&j}$. Since $Q'$ has at least two vertices and is acyclic, it has a sink vertex $k$. Connectedness implies that there exists an arrow ending at the vertex $k$
in this component. Since $Q'$ is a connected component of the quiver $Q[N(w_0)]$, there is no vertex $i\in N(w_0)$ such that there exists an arrow $k\longrightarrow i$.

Applying the element defined by the equation \eqref{diergx} to $w_0$, we obtain
$$v^{c_k}\prod\limits_{\ell=1}^mx_\ell^{r_{\ell k}}.w_0+v^{c'_k}\prod\limits_{\ell=1}^mx_\ell^{r'_{\ell k}}.w_0=(y_kx_k). w_0=y_k.(x_k. w_0)= 0.$$
Since there exists an arrow ending at the vertex $k$ in $Q[N(w_0)]$, $r'_{\ell k}\neq0$ for some $l\in N(w_0)$. It follows that $\prod\limits_{i=\ell}^mx_\ell^{r'_{\ell k}}.w_0=0$ by \eqref{diyigx}. Thus, we have
$\prod\limits_{\ell =1}^mx_\ell^{r_{\ell k}}.w_0 = 0.$
Note that $r_{\ell k}\neq0$ if and only if there exists an arrow $k\longrightarrow \ell$, but there is no vertex $l\in N(w_0)$ such that there exists an arrow $k\longrightarrow l$.
Thus, we conclude that if $\prod\limits_{\ell=1}^mx_\ell^{r_{\ell k}}$ is a non-constant monomial, then its all nontrivial univariate factors can only be $x_l$ with $l\notin N(w_0)$, this contradicts the claim above; if there is no
arrow starting at $k$ in $Q$, then $w_0=\prod\limits_{\ell=1}^mx_\ell^{r_{\ell k}}.w_0=0$, this is also a contradiction.
Therefore, we conclude  $w=0$.
\end{proof}

\begin{theorem}\label{xdzhuyao}
It holds that
$\mathcal {C}\mathcal {H}_\Lambda^{\rm cl}({\A})=\mathcal {D}\mathcal {H}_\Lambda^{\rm cl}({\A}).$
\end{theorem}
\begin{proof}
Since \begin{flalign*}u_{I[-1]\oplus M\oplus P[1]}=v^{\Lambda({\bf i}^\ast,({\bf m}-{\bf p})^\ast)+\Lambda({\bf m}^\ast,{\bf p}^\ast)}u_{I[-1]}\star u_{M}\star u_{P[1]}\end{flalign*}
for any $M\in\A$, $P\in\mathcal{P}_{\A}$ and $I\in\I_{\A}$,
it suffices to
show that $u_M\in\mathcal{C}\mathcal{H}_\Lambda^{\rm cl}(\A)$
for any $M\in\A$. For each $G\in\A$, set
$d_G:=\dim_{\mathbb{F}_q}G$. We proceed by induction on $d_M$.

The case $M = 0$ is trivial.
Suppose $M \neq 0$.
For any $i \in \operatorname{supp} M$, we have $s_i := \dim_{\mathbb{F}_q} \operatorname{Hom}(M, I_i)> 0.$
By  \cite[(4.6)]{FuZh2}, we have
\begin{equation}\label{eq:M-I-decreasing}
\begin{split}
   & u_{M\oplus I_i[-1]}=\\&\frac{1}{1-q^{-s_i}}\sum_{\substack{[F],[G],[P'],[I'']\\ d_G<d_M}}v^{-\langle \mathbf{p}_i,\mathbf{m}\rangle-\langle \mathbf{f},\mathbf{i}'\rangle}
    |_{P'}\Hom_{{\A}}(P_i,M)_F|\cdot|_G\Hom_{{\A}}(F,I')_{I''}|u_{G\oplus I''[-1]},
    \end{split}
\end{equation}
where $P_i=\nu^{-1}I_i$ and $I'=\nu P'$.
Since $d_G<d_M$ for each $G$ in \eqref{eq:M-I-decreasing}, by induction, $u_G \in \mathcal {C}\mathcal {H}_\Lambda^{\rm cl}({\A})$. Clearly, $u_{I''[-1]} \in \mathcal {C}\mathcal {H}_\Lambda^{\rm cl}({\A})$ for each $I''\in\I_{\A}$. By \eqref{lgx4}, each $u_{G\oplus I''[-1]}$ in \eqref{eq:M-I-decreasing} belongs to $\mathcal {C}\mathcal {H}_\Lambda^{{cl}}({\A})$. Thus, $u_{M\oplus I_i[-1]}\in\mathcal {C}\mathcal {H}_\Lambda^{\rm cl}({\A})$. Again by \eqref{lgx4}, we get
\begin{equation}\label{mozuoy}
u_{I_i[-1]}\star u_M \in \mathcal {C}\mathcal {H}_\Lambda^{\rm cl}({\A}).
\end{equation}

Write $\mathcal {H}$ and $\mathcal {C}$ as $\mathcal {D}\mathcal {H}_\Lambda^{\rm cl}({\A})$ and $\mathcal {C}\mathcal {H}_\Lambda^{\rm cl}({\A})$, respectively. Let $V=\mathcal {H}/\mathcal {C}$ be the quotient of $\mathbb{Q}(v)$-linear spaces.
Then $V$ is a left $\mathcal{C}$-module under left multiplication. For each $1\leq j\leq m$, set $x_j := u_{I_j[-1]}$ and $y_j := u_{S_j}$. By \eqref{lgx1}, we get
\[x_i\star x_j=q^{\lambda_{ij}}x_j\star x_i\quad \text{for all $1\leq i,j\leq m$.}
\]
By \cite[(4.9)]{FuZh2}, we have
$$y_k\star x_k=v^{\Lambda(\mathbf{i}_k^\ast,{\bf e}_k^\ast)-\lr{\mathbf{p}_k,{\bf e}_k}}u_{\operatorname{rad}P_k[1]}+v^{\Lambda(\mathbf{i}_k^\ast,{\bf e}_k^\ast)}u_{(I_k/S_k)[-1]}.$$
According to \cite[(4.11),(4.12)]{FuZh2}, we get
$$u_{\operatorname{rad}P_k[1]}=v^{\sum_{i<j}a_ia_j\lambda_{ji}}\prod\limits_{i=1}^mx_i^{a_i}~\text{and}~u_{(I_k/S_k)[-1]}=v^{\sum_{i<j}a'_ia'_j\lambda_{ji}}\prod\limits_{i=1}^mx_i^{a_i'},$$
where $a_i=[-b_{ik}]_+=r_{ik}$ and $a'_i=[b_{ik}]_+=r'_{ik}$.
Hence, the composition algebra $\mathcal {C}$ satisfies the conditions of the algebra $\mathfrak{A}$ in \eqref{diyigx} and \eqref{diergx}.
Let $w = u_M + \mathcal{C}$.
By \eqref{mozuoy}, for each $i\in \operatorname{supp} M$, we have $x_i. w = 0$ in the $\mathcal{C}$-module $V$.

If $Q[\operatorname{supp} M]$ contains an edge, then there exists adjacent vertices $i,j\in \operatorname{supp} M$ such that
$x_i. w=x_j. w=0$. Using Lemma \ref{lemmaxy}, we obtain
$w = 0$ in the $\mathcal{C}$-module $V$. It follows that $u_M \in \mathcal{C}$.

If $Q[\operatorname{supp} M]$ has no edges, then $M$ is semisimple. Write
$M \cong \bigoplus_{i \in \operatorname{supp} M} S_i^{\oplus t_i}$ for some $t_i\in\mathbb{N}^+$.
In this case, $\Ext^1_{{\A}}(S_i,S_j)=0$ for any $i,j\in\operatorname{supp} M$. Then by the Hall multiplication formula \eqref{lgx3}, we get
$u_M$ is a nonzero scalar multiple of $\prod\limits_{i\in\operatorname{supp} M} y_i^{t_i}$, and then $u_M \in \mathcal{C}$.
Hence, we conclude $\mathcal{H} = \mathcal{C}$.
\end{proof}

\begin{corollary}
The Hall algebra $\mathcal{DH}_{\Lambda}^{\rm cl}(\A)$ is isomorphic to the specialized quantum cluster algebra $\mathcal{A}_q(\Lambda,B(Q))$ and $\mathcal{A}_q(\Lambda,B(Q))= \mathcal{AH}_{\Lambda}^{\circ}(Q)$.
\end{corollary}
\begin{proof}
    The algebra isomorphism is a direct consequence of \cite[Theorem 4.16]{FuZh2} and Theorem \ref{xdzhuyao}, and the identity follows from \cite[Proposition 4.2]{FuZh2} and Theorem \ref{xdzhuyao}.
\end{proof}
\begin{remark}
During the preparation of this manuscript, Professor~Ming Ding
kindly informed us that they  \cite{CDX26} had
independently obtained the equality
\[
    \mathcal{A}_q(\Lambda,B(Q))
    =\mathcal{AH}_{\Lambda}^{\circ}(Q)
\]
for acyclic quantum cluster algebras with invertible coefficients. In Corollary \ref{fatl}, we extend this equality to
acyclic quantum cluster algebras with principal coefficients,
without requiring the coefficients to be invertible.  We also
explain how to establish the equality
for arbitrary invertible coefficients in Remark \ref{rem:invertible-coefficients}.
\end{remark}

\section{Comparison of Hall algebras for cluster categories via derived equivalences}
In this section, for weighted projective lines $\mathbb{X}$ with two weights, we establish the algebra isomorphism between the Hall algebras $\mathcal{DH}_\Lambda^{\rm cl}(\A)$ and $\mathcal {D}\mathcal {H}_{\mathbbl{\Lambda}}^{{\rm cl}}(\mathcal{C}_{d})$ using the derived equivalence $ \mathcal{D}^b(\mathcal{C}_{d})\simeq\mathcal{D}^b(\A)$.

\subsection{The setting for the comparison}\label{s71setting}
In what follows, we assume that there is an acyclic quiver $Q$ such that
the path algebra $\mathbb{F}_{q^d}Q$ is derived equivalent to the category $\mathcal{C}_{d}$ of coherent shaves of the weighted projective line $\mathbb{X}$ over $\mathbb{F}_{q^d}$.
It turns out that the weight sequence of $\mathbb{X}$ is of the form $\mathbf{p}=(p,q)$ with odd integers $p,q$, and $Q$ is an affine quiver of type $\widetilde{A}_{p,q}$ with the vertex set denoted by $\{1,2,\ldots,m\}$, where $m=p+q$. We can equip $Q$ with a valuation $\mathbf{d}$ by setting $d_i=d$ for each vertex $i$ of $Q$. Thus, the category of finite-dimensional representations of $Q$ over $\mathbb{F}_{q^d}$ can be identified with the category of finite-dimensional representations of the valued quiver $(Q,\mathbf{d})$ over $\mathbb{F}_q$.
Denote by $\A$  the category of finite-dimensional representations of $(Q,\mathbf{d})$ over $\mathbb{F}_q$.

The derived equivalence $\Phi: \mathcal{D}^b(\mathcal{C}_{d})\to \mathcal{D}^b(\A)$ induces an isometry $\Phi: K(\C_{d})\xrightarrow{\sim}K(\A)$.  Denote by $\lr{-,-}:=\lr{-,-}_Q$ the Euler form of $\A$ over $\mathbb{F}_q$, i.e., for any $M,N\in \A$,
 \begin{equation*}
 \lr{M,N}_Q=\dim_{\mathbb{F}_q}\Hom(M,N)-\dim_{\mathbb{F}_q}\Ext^1(M,N).
 \end{equation*}
 It follows that for any $\M,\N\in \mathcal{C}_{d}$,
\begin{equation}\label{dengju}
\lr{\M,\N}_d=\lr{\Phi(\M),\Phi(\N)}_Q.\end{equation}

 Let $S_i$ be the simple representation of $(Q,\mathbf{d})$ corresponding to the vertex $i$.
Since $\Phi: K(\C_{d})\xrightarrow{}K(\A)$ is an isomorphism, there is an integral matrix $G$, which is invertible over $\mathbb{Z}$, such that
\[
\Phi(\hat{\mathcal{O}},\hat{S}_{\mu},\hat{S}_{12},\ldots,\hat{S}_{1p},\hat{S}_{22},\ldots, \hat{S}_{2q})=(\hat{S}_1,\ldots, \hat{S}_{p+q})G.
\]
As in Section \ref{ss:hall-algebra-acyclic-quiver}, we can associate integral matrices $E:=E(Q)$ and $E'(Q)$ to $(Q,\mathbf{d})$ such that  $dE$ is the metric matrix of $\lr{-,-}_Q$ under the basis $\hat{S}_1,\ldots, \hat{S}_{p+q}$, and
set $B:=E^{\rm tr}-E$.
Then we have $\mathbb{B}=G^{\rm tr}BG$, where we recall that $\mathbb{B}$ is the skew-symmetric matrix associated to the weighted projective line $\mathbb{X}$ over $\mathbb{F}_{q^d}$. Let $\Lambda=G\mathbbl{\Lambda} G^{\rm tr}\in {\rm M}_{m}(\mathbb{Z})$. Then, clearly, we have $\Lambda B=-dI_{m}$.
For any $\mathcal{X}\in\mathcal{C}_d$, denote the dimension vector of $\Phi(\mathcal{X})$ by $\Phi({\bf x})$. Then $\Phi({\bf x})=G{\bf x}$. Thus, we have the following.
\begin{lemma}\label{lmddyy}
For any $\mathcal{X},\mathcal{Y}\in\mathcal{C}_d$, we have
$\Lambda((\Phi{\bf x})^\ast,(\Phi{\bf y})^\ast)=\mathbbl{\Lambda}({\bf x}^\ast,{\bf y}^\ast).$
\end{lemma}
\begin{proof}
By \eqref{dengju}, we get $\mathbb{E}=G^{\rm tr}EG$. It follows that
\begin{flalign*}
\Lambda((\Phi{\bf x})^\ast,(\Phi{\bf y})^\ast)=(E^{\rm tr}G{\bf x})^{\rm tr}\Lambda E^{\rm tr}G{\bf y}={\bf x}^{\rm tr}G^{\rm tr}E \Lambda E^{\rm tr}G{\bf y}.
\end{flalign*}
Noting that $\Lambda=G\mathbbl{\Lambda} G^{\rm tr}$, we have
\begin{flalign*}
\Lambda((\Phi{\bf x})^\ast,(\Phi{\bf y})^\ast)={\bf x}^{\rm tr}G^{\rm tr}EG\mathbbl{\Lambda}G^{\rm tr}E^{\rm tr}G{\bf y}={\bf x}^{\rm tr}\mathbb{E}\mathbbl{\Lambda}\mathbb{E}^{\rm tr}{\bf y}=\mathbbl{\Lambda}({\bf x}^\ast,{\bf y}^\ast).
\end{flalign*}
Hence, we finish the proof.
\end{proof}

\subsection{Algebra isomorphisms between $\mathcal {D}\mathcal {H}_\mathbbl{\Lambda}^{{\rm cl}}({\C_{d}})$ and $\mathcal {D}\mathcal {H}_{\Lambda}^{{\rm cl}}({\A})$}
Denote by $\overline{\tau}$ the AR-translation of $\mathcal{D}^b(\A)$. Let $X=\bigoplus\limits_{i\in I}X_i[i]\in \mathcal{D}^b(\A)$ for some finite subset $I$ of $\mathbb{Z}$, we write ${\bf x}:={\Dim}X=\sum\limits_{i\in I}(-1)^i{\bf x}_i$, called the {\em dimension vector} of $X$; and write $\overline{\tau}{\bf x}$ as the dimension vector of $\overline{\tau}X$.
By \cite[Lemma 6.4]{CDZ} and Lemma \ref{sjishu}, we have
\begin{equation}\Lambda((\overline{\tau}{\bf x})^\ast,(\overline{\tau}{\bf y})^\ast)=\Lambda({\bf x}^\ast,{\bf y}^\ast)\end{equation}
for any $X,Y\in \mathcal{D}^b(\A)$. Recall that $\mathcal {D}\mathcal {H}_\Lambda(\A)$ is the $\Lambda$-twisted derived Hall algebra of $\A$.
Similarly, we define the $\mathbbl{\Lambda}$-twisted derived Hall algebra $\mathcal {D}\mathcal {H}_{\mathbbl{\Lambda}}(\C_d)$ of $\C_{d}$.  Then the AR-translation $\overline{\tau}$ of $\mathcal{D}^b(\A)$ provides an algebra automorphism
of $\mathcal {D}\mathcal {H}_\Lambda(\A)$. Similarly, the AR-translation $\uptau$ of $\mathcal{D}^b(\C_d)$ provides an algebra automorphism of $\mathcal {D}\mathcal {H}_{\mathbbl{\Lambda}}(\C_d)$.
\begin{lemma}\label{dhdstg}
The derived equivalence $\Phi: \mathcal{D}^b(\mathcal{C}_{d})\to \mathcal{D}^b(\A)$ induces an algebra isomorphism
$$\Phi:\mathcal {D}\mathcal {H}_{\mathbbl{\Lambda}}(\C_d)\longrightarrow\mathcal {D}\mathcal {H}_\Lambda(\A)$$
defined by $u_{\M}\longmapsto u_{\Phi(\M)}$ for any $\M\in D^b(\C_d)$.
\end{lemma}
\begin{proof}
Since $\Phi$ is a triangle equivalence, it is easy to see that $\Phi$ induces an algebra isomorphism of the derived Hall algebras.
Then by \eqref{dengju} and Lemma \ref{lmddyy}, it also induces an algebra isomorphism from $\mathcal {D}\mathcal {H}_{\mathbbl{\Lambda}}(\C_d)$ to $\mathcal {D}\mathcal {H}_\Lambda(\A)$.
\end{proof}

In what follows, for each $\M\in\mathcal{C}_{d}$, we fix an integer $n_{\M}<<0$ such that for any $r\leq n_{\M}$, $\overline{\tau}^r\Phi(\M)$ belongs to ${\A}$ and has no nonzero projective direct summands. Recall that we have an algebra automorphism $\sigma$ of $\mathcal {D}\mathcal {H}_{\Lambda}^{{\rm cl}}({\A})$ defined in Theorem \ref{thmm6.3}.

\begin{proposition}\label{dsttqz}
The map $\theta:\mathcal {H}_\mathbbl{\Lambda}(\mathcal{C}_{d})\longrightarrow\mathcal {D}\mathcal {H}_{\Lambda}^{{\rm cl}}({\A})$ defined by
$\theta(u_\M)=\sigma^{-r}(u_{\overline{\tau}^r\Phi(\M)})$ for any $\M\in\mathcal{C}_{d}$, is an algebra homomorphism, where $r\leq n_{\M}$.
\end{proposition}
\begin{proof}
We first show that the definition of $\theta$ is independent of the choice of $r$. In fact, for any integer $t<r$ we have
\begin{flalign*}\sigma^{-t}(u_{\overline{\tau}^t\Phi(\M)})=\sigma^{-r}(\sigma^{r-t}(u_{\overline{\tau}^t\Phi(\M)})).\end{flalign*}
Since $\overline{\tau}^t\Phi(\M), \overline{\tau}^{t+1}\Phi(\M),\ldots,\overline{\tau}^{r-1}\Phi(\M)$ have no nonzero projective direct summands, by the definition of $\sigma$, we obtain $\sigma^{r-t}(u_{\overline{\tau}^t\Phi(\M)})=u_{\overline{\tau}^r\Phi(\M)}$. Thus, we get
 \begin{flalign*}\sigma^{-t}(u_{\overline{\tau}^t\Phi(\M)})=\sigma^{-r}(u_{\overline{\tau}^r\Phi(\M)}).\end{flalign*}

For any $\M,\N\in\mathcal{C}_{d}$,
\begin{flalign}\label{cohhall}
u_{\M}\star u_{\N}=q^{\frac{1}{2}\mathbbl{\Lambda}({\bf m}^\ast,{\bf n}^\ast)+\lr{{\bf m},{\bf n}}_d}\sum_{[\L]}\frac{|\mathrm{Ext}^{1}(\M,\N)_{\L}|}{|\mathrm{Hom}(\M,\N)|}u_\L.\end{flalign}
Take an integer $r<<0$ such that $\overline{\tau}^r\Phi(\M),\overline{\tau}^r\Phi(\N), \overline{\tau}^r\Phi(\L)$ belong to ${\A}$ and have no nonzero projective direct summands for all $[\L]$ in \eqref{cohhall}. Thus, we obtain
\begin{flalign*}
\theta(u_{\M}\star u_{\N})=q^{\frac{1}{2}\mathbbl{\Lambda}({\bf m}^\ast,{\bf n}^\ast)+\lr{{\bf m},{\bf n}}_d}\sum_{[\L]}\frac{|\mathrm{Ext}^{1}(\M,\N)_{\L}|}{|\mathrm{Hom}(\M,\N)|}{\sigma^{-r}(u_{\overline{\tau}^r\Phi(\L)})}.\end{flalign*}

On the other hand,
\begin{flalign*}
&\theta(u_{\M})\star\theta(u_{\N})=\sigma^{-r}(u_{\overline{\tau}^r\Phi(\M)})\star\sigma^{-r}(u_{\overline{\tau}^r\Phi(\N)})
=\sigma^{-r}(u_{\overline{\tau}^r\Phi(\M)}\star u_{\overline{\tau}^r\Phi(\N)})\\
&=q^{\frac{1}{2}\Lambda({(\overline{\tau}^r\Phi\bf m)}^\ast,{(\overline{\tau}^r\Phi\bf n)}^\ast)+\lr{{\overline{\tau}^r\Phi\bf m},{\overline{\tau}^r\Phi\bf n}}}\sum_{[\L]}\frac{|\mathrm{Ext}_{{\A}}^{1}(\overline{\tau}^r\Phi(\M),\overline{\tau}^r\Phi(\N))_{\overline{\tau}^r\Phi(\L)}|}{|\mathrm{Hom}_{{\A}}(\overline{\tau}^r\Phi(\M),\overline{\tau}^r\Phi(\N))|}\sigma^{-r}(u_{\overline{\tau}^r\Phi(\L)})
\\&=q^{\frac{1}{2}\mathbbl{\Lambda}({\bf m}^\ast,{\bf n}^\ast)+\lr{{\bf m},{\bf n}}_d}\sum_{[\L]}\frac{|\mathrm{Ext}^{1}(\M,\N)_{\L}|}{|\mathrm{Hom}(\M,\N)|}\sigma^{-r}(u_{\overline{\tau}^r\Phi(\L)}).
\end{flalign*}
Hence, we conclude $\theta(u_{\M}\star u_{\N})=\theta(u_{\M})\star\theta(u_{\N})$, i.e. $\theta$ is an algebra homomorphism.
\end{proof}

\begin{proposition}\label{daxita}
The map $\Theta:\mathcal {D}\mathcal {H}_\mathbbl{\Lambda}^{{\rm cl}}({\C_{d}})\longrightarrow\mathcal {D}\mathcal {H}_{\Lambda}^{{\rm cl}}({\A})$ defined by
$\Theta(u_\M)=\sigma^{-r}(u_{\overline{\tau}^r\Phi(\M)})$ for any $\M\in\C_{d}$, is an algebra homomorphism, where $r\leq n_{\M}$.
\end{proposition}
\begin{proof}
  In order to prove $\Theta$ is an algebra homomorphism, by Proposition \ref{dsttqz}, we only need to show that for any $\M,\N\in\C_{d}$,
the relation \begin{equation}\label{idealgx}
u_{\M\oplus \N}=\sum\limits_{\begin{smallmatrix}[\F],[\G]\end{smallmatrix}}v^{\mathbbl{\Lambda}(({\bf m}+{\bf n})^*,{\bf g}^*)+\lr{{\bf m}-{\bf g},{\bf n}}_d}|_{\F}\Hom(\N,\uptau \M)_{\uptau \G}|u_{\G}\star u_{\F}\end{equation}
of $\mathcal {D}\mathcal {H}_\mathbbl{\Lambda}^{{\rm cl}}(\C_{d})$ is preserved under $\theta$.

Take an integer $r<<0$ such that the following objects $$\overline{\tau}^r\Phi(\M),\overline{\tau}^r\Phi(\N), \overline{\tau}^r\Phi(\uptau\M),\overline{\tau}^r\Phi(\uptau\G), \overline{\tau}^r\Phi(\F),\overline{\tau}^r\Phi(\G)$$ belong to ${\A}$ and have no nonzero projective direct summands.
Then, by definition, we have
\begin{equation}\label{cohlhs}
\begin{split}
\theta(u_{\M\oplus \N})&=\sigma^{-r}(u_{\overline{\tau}^r\Phi(\M)\oplus \overline{\tau}^r\Phi(\N)})\\&=
\sum\limits_{\begin{smallmatrix}[D],[A],[I]\end{smallmatrix}}v^{\Lambda((\overline{\tau}^r\Phi{\bf m}+\overline{\tau}^r\Phi{\bf n})^*,{\bf a}^*)+\lr{\overline{\tau}^r\Phi{\bf m}-{\bf a},\overline{\tau}^r\Phi{\bf n}}}\\&\quad\quad|_D\Hom(\overline{\tau}^r\Phi (\N),\tau \overline{\tau}^r\Phi(\M))_{\tau A\oplus I}|\sigma^{-r}(u_{A})\star \sigma^{-r}(u_{D\oplus I[-1]}),
\end{split}\end{equation}
where each $A$ has no nonzero projective direct summands.
Note that
\begin{flalign*}
\Hom(\overline{\tau}^r\Phi (\N),\tau \overline{\tau}^r\Phi(\M))=\Hom(\overline{\tau}^r\Phi (\N), \overline{\tau}^r\Phi(\uptau \M))\cong\Hom(\N, \uptau \M).
\end{flalign*}
Given $f\in\Hom(\N, \uptau \M)$,
let
\begin{flalign*}
\xymatrix{\overline{\tau}^r\Phi (\N)\ar[r]^{\overline{\tau}^r\Phi(f)}&\overline{\tau}^r\Phi(\uptau\M)\ar[r]&\Ker \overline{\tau}^r\Phi(f)[1]\oplus\Coker\overline{\tau}^r\Phi(f)}
\end{flalign*}
be a triangle in $\mathcal{D}^b({\A})$, and
\begin{flalign}\label{fsanjiao}
\xymatrix{\N\ar[r]^{f}&\uptau\M\ar[r]&\Ker f[1]\oplus\Coker f}
\end{flalign}
be a triangle in $\mathcal{D}^b({\C}_{d})$. Applying the triangle equivalence $\overline{\tau}^r\Phi$ to \eqref{fsanjiao}, we have the triangle in $\mathcal{D}^b({\A})$
\begin{flalign*}
\xymatrix{\overline{\tau}^r\Phi (\N)\ar[r]^{\overline{\tau}^r\Phi(f)}&\overline{\tau}^r\Phi(\uptau\M)\ar[r]&\overline{\tau}^r\Phi(\Ker f)[1]\oplus\overline{\tau}^r\Phi(\Coker f)}.
\end{flalign*}
Thus, we obtain $\Ker \overline{\tau}^r\Phi(f)\cong\overline{\tau}^r\Phi(\Ker f)$ and $\Coker\overline{\tau}^r\Phi(f)\cong\overline{\tau}^r\Phi(\Coker f)$. Hence, we conclude that each $D$ and $\tau A\oplus I$ in \eqref{cohlhs}
are equal to $\overline{\tau}^r\Phi(\F)$ and $\overline{\tau}^r\Phi(\uptau\G)$ for some $[\F], [\G]$ in \eqref{idealgx}, respectively. Since $\overline{\tau}^r\Phi(\G)$ has no nonzero projective direct summands, we get that $\overline{\tau}^r\Phi(\uptau\G)=\tau\overline{\tau}^r\Phi(\G)$ has no nonzero injective direct summands. That is, in \eqref{cohlhs}, each $I$ is equal to zero, each $A=\tau^{-1}\overline{\tau}^r\Phi(\uptau\G)=\overline{\tau}^r\Phi(\G)$. Thus, we get
\begin{flalign*}
\theta(u_{\M\oplus \N})&=
\sum\limits_{\begin{smallmatrix}[\F],[\G]\end{smallmatrix}}v^{\Lambda((\overline{\tau}^r\Phi{\bf m}+\overline{\tau}^r\Phi{\bf n})^*,(\overline{\tau}^r\Phi{\bf g})^*)+\lr{\overline{\tau}^r\Phi{\bf m}-\overline{\tau}^r\Phi{\bf g},\overline{\tau}^r\Phi{\bf n}}}\\&\qquad|_{\overline{\tau}^r\Phi(\F)}\Hom(\overline{\tau}^r\Phi (\N),\tau \overline{\tau}^r\Phi(\M))_{\overline{\tau}^r\Phi(\uptau\G)}|\sigma^{-r}(u_{\overline{\tau}^r\Phi(\G)})\star \sigma^{-r}(u_{\overline{\tau}^r\Phi(\F)})
\\&=\sum\limits_{\begin{smallmatrix}[\F],[\G]\end{smallmatrix}}v^{\mathbbl{\Lambda}(({\bf m}+{\bf n})^*,{\bf g}^*)+\lr{{\bf m}-{\bf g},{\bf n}}_d}|_{\F}\Hom(\N,\uptau \M)_{\uptau \G}|\theta(u_{\G})\star \theta(u_{\F}).
\end{flalign*}
Hence, the map $\Theta$ is an algebra homomorphism.
\end{proof}

    The tilting object $\mathcal {T}_{\text{can}}$ induces a split torsion pair $(\mathfrak{T},\mathfrak{F})$ of $\mathcal{C}_{d}$, where
    \[
    \mathfrak{T}=\{\M\in \mathcal{C}_{d}\mid \Hom(\mathcal {T}_{\text{can}},\M)\neq 0\}~~\text{and}~~
    \mathfrak{F}=\{\N\in \mathcal{C}_{d}\mid \Hom(\mathcal {T}_{\text{can}},\N)=0\}.
    \]
    Let $\mathcal A^+$ be the full subcategory of $\mathcal A$ consisting of all representations without nonzero preinjective direct summands, and let $\mathcal A^-$ be the full subcategory consisting of all preinjective representations. Clearly, the restrictions of $\Phi$ give the equivalences of categories
     \begin{equation}\mathfrak{T}\xrightarrow{\sim} \A^+~~\text{and}~~\mathfrak{F}\xrightarrow{\sim }\A^-[-1].\end{equation}
      We remark that $(\A^-,\A^+)$ is also a split torsion pair of $\A$. That is, for any $M\in\A$, $M=M_+\oplus M_-$ for some $M_+\in\A^+$ and $M_-\in\A^-$, where $M_+$ and $M_-$ can be zero. Moreover, $\Phi^{-1}( M_+)\in\mathfrak{T}$ and $\Phi^{-1}( M_-[-1])\in\mathfrak{F}$; for any $P\in\P_{{\A}}$, set $I=\nu(P)\in\I_{{\A}}$ and $\mathcal {T}_P:=\Phi^{-1}(P)\in{\rm add}\,\mathcal{T}_{\rm can}$, then $$\Phi^{-1}(I[-1])=\Phi^{-1}(\overline{\tau}P)=\uptau\Phi^{-1}(P)=\uptau \mathcal {T}_P.$$

The maps in Propositions \ref{dsttqz} and \ref{daxita} have the following more explicit description.
    \begin{corollary}\label{cor:action-indecomposable-objects}
    \begin{itemize}
        \item[(1)]  For any $\M\in \mathfrak{T}$, $\Theta(u_{\M})=\sigma(u_{\bar{\tau}^{-1}\Phi(\M)})=u_{\Phi(\M)}$.
        \item[(2)]  For any indecomposable sheaf $\N\in \mathfrak{F}$, $\Theta(u_\N)=u_{\bar{\tau}^{-1}\Phi(\N)[1]}$.
    \end{itemize}
    \end{corollary}
    \begin{proof}
       For any $\M\in \mathfrak{T}$, $\bar{\tau}^{-1}\Phi(\M)\in \A^+$ and has no nonzero projective direct summands.  It follows that $\Theta(u_{\M})=\sigma(u_{\bar{\tau}^{-1}\Phi(\M)})=u_{\Phi(\M)}$.

       For any indecomposable sheaf $\N\in \mathfrak{F}$, let $r< 0$ be the integer such that $P:=\bar{\tau}^r\Phi(N)$ is a projective representation.
       If $r=-1$, then $\bar{\tau}^{-1}\Phi(\N)[1]=P[1]$. Thus, we get $$\Theta(u_\N)=\sigma^2(u_{\bar{\tau}^{-2}\Phi(N)})=\sigma(\sigma(u_{\bar{\tau}^{-1}P}))=\sigma(u_{P})=u_{\nu P[-1]}=u_{P[1]}=u_{\bar{\tau}^{-1}\Phi(\N)[1]}.$$ If $r=-2$, then $\bar{\tau}^{-1}\Phi(\N)[1]=\nu P$.
       Thus, we have
       \[
       \Theta(u_\N)=\sigma^{3}(u_{\bar{\tau}^{-3}\Phi(\N)})=\sigma^2(u_{P})=\sigma(u_{\nu P[-1]})=u_{\nu P}=u_{\bar{\tau}^{-1}\Phi(\N)[1]}.
       \]
       Finally, assume that $r\leq -3$, then
       \[\Theta(u_\N)=\sigma^{-r+1}(u_{\bar{\tau}^{r-1}\Phi(\N)})=\sigma^{-r}(u_P)=\sigma^{-r-2}u_{\nu P}=u_{\bar{\tau}^{-r-2}\nu P}=u_{\bar{\tau}^{-r-1}P[1]}=u_{\bar{\tau}^{-1}\Phi(\N)[1]}.
       \]
       Therefore, we complete the proof.
    \end{proof}

    In what follows, we will show that the algebra homomorphism $\Theta$ in Proposition \ref{daxita} is an isomorphism. For this end, we need to construct the inverse map.
\begin{proposition}
The map $\theta':\mathcal {D}\mathcal {H}_{\Lambda}^{\rm ec}({\A})\longrightarrow\mathcal {D}\mathcal {H}_\mathbbl{\Lambda}^{{\rm cl}}({\C_{d}})$ defined by
\begin{flalign*}&\theta'(u_{I[-1]\oplus M\oplus P[1]})=\\&v^{\Lambda({\bf i}^\ast,({\bf m}-{\bf p})^\ast)+\Lambda({\bf m}^\ast,{\bf p}^\ast)-\Lambda({\bf m}_+^\ast,{\bf m}_-^\ast)}u_{\Phi^{-1}(I[-1])}\star u_{\Phi^{-1}( M_+)}\star u_{\uptau\Phi^{-1}(M_-[-1])}\star u_{\Phi^{-1}(\nu(P)[-1])}\end{flalign*} for any $M=M_+\oplus M_-$, $I\in\I_{{\A}}$ and $P\in\P_{{\A}}$, where $M_+\in\A^+$ and $M_-\in\A^-$, is a homomorphism of algebras.
\end{proposition}
\begin{proof}
It suffices to prove the relations \eqref{lgx2}-\eqref{lgx8} are preserved under the map $\theta'$.
(1)~The Hall multiplication relation:
\begin{flalign}\label{hhcfgx}
u_{M}\star u_{N}=q^{\frac{1}{2}\Lambda({\bf m}^\ast,{\bf n}^\ast)+\lr{{\bf m},{\bf n}}}\sum_{[L]}\frac{|\mathrm{Ext}_{{\A}}^{1}(M,N)_{L}|}{|\mathrm{Hom}_{{\A}}(M,N)|}u_L.\end{flalign}
By Lemma \ref{dhdstg}, the triangle equivalence $\Phi^{-1}:\mathcal{D}^b(\A)\to \mathcal{D}^b(\mathcal{C}_{d})$ induces the algebra isomorphism  $\Phi^{-1}:\mathcal {D}\mathcal {H}_{\Lambda}({\A})\rightarrow\mathcal {D}\mathcal {H}_{\mathbbl{\Lambda}}(\mathcal{C}_{d})$ defined by $u_X\mapsto u_{\Phi^{-1}(X)}$ for any $X\in D^b(\A)$.

(i)~If $M,N\in\A^+$, by the algebra isomorphism $\Phi^{-1}$, the relation \eqref{hhcfgx} is preserved under the map $\theta'$.

(ii)~If $M,N\in\A^-$, similarly, since $\uptau\Phi^{-1}[-1]$ induces an algebra isomorphism from $\mathcal {D}\mathcal {H}_{\Lambda}({\A})$ to $\mathcal {D}\mathcal {H}_{\mathbbl{\Lambda}}(\mathcal{C}_{d})$, the relation \eqref{hhcfgx} is preserved under the map $\theta'$.

(iii)~If $M\in\A^+$ and $N\in\A^-$, then $\Ext_{\A}^1(M,N)=0$, thus the relation \eqref{hhcfgx} becomes $u_{M}\star u_{N}=v^{\Lambda({\bf m}^\ast,{\bf n}^\ast)}u_{M\oplus N}$. By the definition of $\theta'$, the relation \eqref{hhcfgx} is preserved under the map $\theta'$.

(iv)~If $M\in\A^-$ and $N\in\A^+$, write $\Phi^{-1}( M)=\mathcal {F}[1]$ and $\Phi^{-1}( N)=\mathcal {E}$ for some $\mathcal {E},\mathcal {F}\in\mathcal{C}_{d}$, then we get
$\theta'(u_M)\star\theta'(u_N)=u_{\uptau \mathcal {F}}\star u_{\mathcal {E}}$. Noting that $$\Ext^1(\uptau \mathcal {F},\mathcal {E})\cong\Hom_{D^b(\A)}(\tau M[-1],N[1])=0,$$
we obtain
$\theta'(u_M)\star\theta'(u_N)=v^{\mathbbl{\Lambda}((\uptau{\bf f})^\ast,{\bf e}^\ast)}u_{\mathcal {E}\oplus\uptau \mathcal {F}}.$ Using the ideal relation of $\mathcal {D}\mathcal {H}_\mathbbl{\Lambda}^{{\rm cl}}({\C_{d}})$, we get
\begin{flalign*}
\theta'(u_M)\star\theta'(u_N)&=v^{\mathbbl{\Lambda}((\uptau{\bf f})^\ast,{\bf e}^\ast)}\sum\limits_{\begin{smallmatrix}[\K],[\G]\end{smallmatrix}}v^{\mathbbl{\Lambda}((\uptau{\bf f}+{\bf e})^*,{\bf g}^*)+\lr{{\bf e}-{\bf g},\uptau{\bf f}}_d}|_{\uptau \K}\Hom(\uptau \F,\uptau \E)_{\uptau \G}|u_{\G}\star u_{\uptau \K}\\
&=v^{\mathbbl{\Lambda}((\uptau{\bf f})^\ast,{\bf e}^\ast)}\sum\limits_{\begin{smallmatrix}[\K],[\G]\end{smallmatrix}}v^{\mathbbl{\Lambda}((\uptau{\bf f}+{\bf e})^*,{\bf g}^*)+\lr{{\bf e}-{\bf g},\uptau{\bf f}}_d}|_{\K}\Hom(\F,\E)_{\G}|u_{\G}\star u_{\uptau \K}.
\end{flalign*}
Since $\mathbbl{\Lambda}((\uptau{\bf f})^\ast,{\bf e}^\ast)=\mathbbl{\Lambda}(^\ast(\uptau{\bf f}),{^\ast{\bf e}})=-\mathbbl{\Lambda}({\bf f}^\ast,{{\bf e}^\ast)-\lr{{\bf f},{\bf e}}_d}$, we get
\begin{flalign*}
&\mathbbl{\Lambda}((\uptau{\bf f})^\ast,{\bf e}^\ast)+\mathbbl{\Lambda}((\uptau{\bf f}+{\bf e})^*,{\bf g}^*)+\lr{{\bf e}-{\bf g},\uptau{\bf f}}_d\\
&=-\mathbbl{\Lambda}({\bf f}^\ast,{{\bf e}^\ast})-\lr{{\bf f},{\bf e}}_d-\mathbbl{\Lambda}({\bf f}^\ast,{{\bf g}^\ast})-\lr{{\bf f},{\bf g}}_d+\mathbbl{\Lambda}({\bf e}^\ast,{{\bf g}^\ast)}-\lr{{\bf f},{\bf e}-{\bf g}}_d\\
&=-\mathbbl{\Lambda}({\bf f}^\ast,{{\bf e}^\ast})-2\lr{{\bf f},{\bf e}}_d+\mathbbl{\Lambda}({\bf e}^\ast-{\bf f}^\ast,{{\bf g}^\ast})\\
&=-\mathbbl{\Lambda}({\bf f}^\ast,{{\bf e}^\ast})-2\lr{{\bf f},{\bf e}}_d+\mathbbl{\Lambda}({\bf g}^\ast,{{\bf k}^\ast})\\
&=\Lambda({\bf m}^\ast,{\bf n}^\ast)+2\lr{{\bf m},{\bf n}}+\mathbbl{\Lambda}({\bf g}^\ast,{{\bf k}^\ast}).\end{flalign*}

Noting that $\mathrm{Hom}_{{\A}}(M,N)=0$, we have
\begin{flalign*}
&q^{\frac{1}{2}\Lambda({\bf m}^\ast,{\bf n}^\ast)+\lr{{\bf m},{\bf n}}}\sum_{[L]}\frac{|\mathrm{Ext}_{{\A}}^{1}(M,N)_{L}|}{|\mathrm{Hom}_{{\A}}(M,N)|}\theta'(u_L)\\
&=v^{\Lambda({\bf m}^\ast,{\bf n}^\ast)+2\lr{{\bf m},{\bf n}}}\sum_{[L]}{|\mathrm{Ext}_{{\A}}^{1}(M,N)_{L}|}v^{-\Lambda({\bf l}_+^\ast,{\bf l}_-^\ast)}u_\G\star u_{\uptau \K},
\end{flalign*}
where $\Phi^{-1}(L_+)=\G\in\mathcal{C}_{d}$ and $\Phi^{-1}(L_-[-1])=\K\in\mathcal{C}_{d}$.
Since \begin{flalign*}|\mathrm{Ext}_{{\A}}^{1}(M,N)_{L}|=|\Hom_{D^b(\A)}(M[-1],N)_L|=|\Hom_{D^b(\mathcal{C}_{d})}(\F,\E)_{\G\oplus \K[1]}|\end{flalign*}
and $-\Lambda({\bf l}_+^\ast,{\bf l}_-^\ast)=\mathbbl{\Lambda}({\bf g}^\ast,{\bf k}^\ast)$, we obtain
\begin{flalign*}
&q^{\frac{1}{2}\Lambda({\bf m}^\ast,{\bf n}^\ast)+\lr{{\bf m},{\bf n}}}\sum_{[L]}\frac{|\mathrm{Ext}_{{\A}}^{1}(M,N)_{L}|}{|\mathrm{Hom}_{{\A}}(M,N)|}\theta'(u_L)\\
&=v^{\Lambda({\bf m}^\ast,{\bf n}^\ast)+2\lr{{\bf m},{\bf n}}}\sum_{[\G],[\K]}{|_\K\Hom(\F,\E)_{\G}|}v^{\mathbbl{\Lambda}({\bf g}^\ast,{\bf k}^\ast)}u_\G\star u_{\uptau \K}.
\end{flalign*}
Hence, the relation \eqref{hhcfgx} is preserved under the map $\theta'$.

(2)~~The relation~between $u_M$~and~$u_{I[-1]}$~:

\begin{flalign}\label{hhcfgx2}
u_{M}\star u_{I[-1]}=q^{-\frac{1}{2}\Lambda({\bf m}^\ast,{\bf i}^\ast)-\lr{{\bf m},{\bf i}}}
\sum\limits_{[G],[I']}v^{\Lambda({{\bf i}'}^\ast,{\bf g}^\ast)}|{}_{G}\Hom_{{\A}}(M,I)_{I'}|u_{I'[-1]}\star u_{G}.\end{flalign}

(i)~If $M\in\A^+$, then \begin{flalign*}\theta'(u_{M})\star \theta'(u_{I[-1]})&=u_{\Phi^{-1}(M)}\star u_{\Phi^{-1}(I[-1])}\\
&=q^{-\frac{1}{2}\Lambda({\bf m}^\ast,{\bf i}^\ast)-\lr{{\bf m},{\bf i}}}\sum_{[\L]}\frac{|\mathrm{Ext}^{1}(\Phi^{-1}(M),\Phi^{-1}(I[-1]))_{\L}|}{|\mathrm{Hom}(\Phi^{-1}(M),\Phi^{-1}(I[-1]))|}u_\L\\
&=q^{-\frac{1}{2}\Lambda({\bf m}^\ast,{\bf i}^\ast)-\lr{{\bf m},{\bf i}}}\sum_{[\L]}{|\mathrm{Hom}_{D^b({\A})}(M,I)_{\Phi(\L[1])}|}u_\L.\end{flalign*}
Write $\Phi(\L[1])=G[1]\oplus I'$ for some $G\in\A$ and $I'\in\I_{{\A}}$.
Then $\L=\Phi^{-1}(G)\oplus \Phi^{-1}(I'[-1])$ and $|\mathrm{Hom}_{D^b({\A})}(M,I)_{\Phi(\L[1])}|=|\mathrm{Hom}_{D^b({\A})}(M,I)_{G[1]\oplus I'}|=|_G\mathrm{Hom}_{\A}(M,I)_{I'}|$.
Since we have the exact sequence $0\to G\to M\to I\to I'\to 0$ and $M\in\A^+$, we remark that $G\in\A^+$.
Thus, we get
\begin{flalign*}\theta'(u_{M})\star \theta'(u_{I[-1]})=q^{-\frac{1}{2}\Lambda({\bf m}^\ast,{\bf i}^\ast)-\lr{{\bf m},{\bf i}}}\sum_{[G],[I']}{|_G\mathrm{Hom}_{\A}(M,I)_{I'}|}u_{\Phi^{-1}(G)\oplus \Phi^{-1}(I'[-1])}.\end{flalign*}
Since $\Ext^1(\Phi^{-1}(I'[-1]),\Phi^{-1}(G))\cong\Hom_{D^b(\A)}(I'[-1],G[1])=0$, we have
$$u_{\Phi^{-1}(I'[-1])}\star u_{\Phi^{-1}(G)}=v^{-\Lambda({{\bf i}'}^\ast,{\bf g}^\ast)}u_{\Phi^{-1}(G)\oplus \Phi^{-1}(I'[-1])}.$$
Thus, we have
\begin{flalign*}\theta'(u_{M})\star \theta'(u_{I[-1]})&=q^{-\frac{1}{2}\Lambda({\bf m}^\ast,{\bf i}^\ast)-\lr{{\bf m},{\bf i}}}\sum_{[G],[I']}v^{\Lambda({{\bf i}'}^\ast,{\bf g}^\ast)}{|_G\mathrm{Hom}_{\A}(M,I)_{I'}|}u_{\Phi^{-1}(I'[-1])}\star u_{\Phi^{-1}(G)}\\
&=q^{-\frac{1}{2}\Lambda({\bf m}^\ast,{\bf i}^\ast)-\lr{{\bf m},{\bf i}}}\sum_{[G],[I']}v^{\Lambda({{\bf i}'}^\ast,{\bf g}^\ast)}{|_G\mathrm{Hom}_{\A}(M,I)_{I'}|}\theta'(u_{I'[-1]})\star \theta'(u_{G}).\end{flalign*}
Hence, the relation \eqref{hhcfgx2} is preserved under the map $\theta'$.

(ii)~If $M\in\A^-$, then $\theta'(u_{M})\star \theta'(u_{I[-1]})=u_{\uptau \Phi^{-1}(M[-1])}\star u_{\Phi^{-1}(I[-1])}$. Set $\nu^{-1}(I)=P$.
Since \begin{flalign*}\Ext^1(\uptau \Phi^{-1}(M[-1]),\Phi^{-1}(I[-1]))&\cong\Ext^1(\Phi^{-1}(M[-1]),\uptau ^{-1}\Phi^{-1}(I[-1]))\\
&\cong\Ext^1(\Phi^{-1}(M[-1]),\Phi^{-1}(\overline{\tau} ^{-1}I[-1]))\\
&\cong\Hom_{D^b(\A)}(M[-1],P[1])\\&=0,
\end{flalign*}
we get \begin{flalign*}\theta'(u_{M})\star \theta'(u_{I[-1]})&=u_{\uptau \Phi^{-1}(M[-1])}\star u_{\Phi^{-1}(I[-1])}\\
&=v^{\mathbbl{\Lambda}((\uptau \Phi^{-1}{\bf m})^\ast,(\Phi^{-1}{\bf i})^\ast)}u_{\uptau \Phi^{-1}(M[-1])\oplus \Phi^{-1}(I[-1])}\\
&=v^{-\Lambda({\bf m}^\ast,{\bf p}^\ast)}u_{\uptau \Phi^{-1}(M[-1])\oplus \Phi^{-1}(I[-1])}.\end{flalign*}
Using the ideal relation of $\mathcal {D}\mathcal {H}_\mathbbl{\Lambda}^{{\rm cl}}({\C_{d}})$, we obtain
\begin{flalign*}\theta'(u_{M})\star \theta'(u_{I[-1]})=v^{-\Lambda({\bf m}^\ast,{\bf p}^\ast)}&\sum\limits_{\begin{smallmatrix}[\K],[\G']\end{smallmatrix}}v^{-\mathbbl{\Lambda}((\Phi^{-1}{\bf i})^\ast+(\uptau\Phi^{-1}{\bf m})^*,{{\bf g}'}^*)+\lr{\Phi^{-1}{\bf i}+{\bf g}',\uptau\Phi^{-1}{\bf m}}_d}\\&|_{\uptau \K}\Hom(\uptau \Phi^{-1}(M[-1]),\uptau \Phi^{-1}(I[-1]))_{\uptau \G'}|u_{\G'}\star u_{\uptau \K}.
\end{flalign*}
Note that \begin{flalign*}|_{\uptau \K}\Hom(\uptau \Phi^{-1}(M[-1]),\uptau \Phi^{-1}(I[-1]))_{\uptau \G'}|&=
|_{ \K}\Hom( \Phi^{-1}(M[-1]), \Phi^{-1}(I[-1]))_{ \G'}|\\
&=|\Hom_{\A}( M, I)_{\Phi( \K[1])[1]\oplus \Phi(\G'[1])}|.\end{flalign*}
Write $\Phi( \K)= X_+\oplus G_-[-1]$ and $\Phi(\G')= G_+\oplus Y_-[-1]$ for some $X_+,G_+\in\A^+$ and $G_-,Y_-\in\A^-$. Then
$$\Phi( \K[1])[1]\oplus \Phi(\G'[1])= X_+[2]\oplus G_-[1]\oplus G_+[1]\oplus Y_-.$$
While we have the triangle $M\to I\to(\Ker f)[1]\oplus\Coker f$ in $D^b(\A)$ for any morphism $f:M\to I$ in $\A$. It follows that $X_+=0$.
Thus, we get $$|\Hom_{\A}( M, I)_{\Phi( \K[1])[1]\oplus \Phi(\G'[1])}|=|_G\Hom_{\A}( M, I)_{I'}|,$$
where $G=G_+\oplus G_-$ and $I'=Y_-\in\I_{\A}$. Hence, we obtain
\begin{flalign*}\theta'(u_{M})\star \theta'(u_{I[-1]})=\sum\limits_{\begin{smallmatrix}[G],[I']\end{smallmatrix}}v^{t_0}|_G\Hom_{\A}( M, I)_{I'}|u_{\Phi^{-1}(G_+)\oplus \Phi^{-1}(I'[-1])}\star u_{\uptau\Phi^{-1}(G_-[-1])},
\end{flalign*}
where \begin{flalign*}t_0&=-\mathbbl{\Lambda}((\Phi^{-1}{\bf i})^\ast+(\uptau\Phi^{-1}{\bf m})^*,{(\Phi^{-1}{\bf g}_+)}^\ast-{(\Phi^{-1}{\bf i}')}^*)+\lr{\Phi^{-1}({\bf i}+{\bf g}_+-{\bf i}'),\uptau\Phi^{-1}{\bf m}}_d-\Lambda({\bf m}^\ast,{\bf p}^\ast)\\
&=-{\Lambda}({\bf i}^\ast,{\bf g}_+^\ast-{{\bf i}'}^*)-{\Lambda}((\overline{\tau}{\bf m})^\ast,{\bf g}_+^\ast-{{\bf i}'}^*)+\lr{{\bf i}+{\bf g}_+-{\bf i}',\overline{\tau}{\bf m}}-\Lambda({\bf m}^\ast,{^\ast{\bf i}})\\
&=-{\Lambda}({\bf i}^\ast,{\bf g}_+^\ast-{{\bf i}'}^*)+{\Lambda}({\bf m}^\ast,{^\ast{\bf g}_+}-{^*{\bf i}'})-\lr{{\bf m},{\bf i}+{\bf g}_+-{\bf i}'}-\Lambda({\bf m}^\ast,{^\ast{\bf i}}).\end{flalign*}
Using ${\bf g}={\bf g}_{+}+{\bf g}_-={\bf m}-{\bf i}+{\bf i}'$ and $\Lambda({\bf x}^*,{^\ast{\bf y}})=\Lambda({\bf x}^\ast,{\bf y}^\ast)+\lr{{\bf x},{\bf y}}$, we get
\begin{flalign*}
t_0&=-\Lambda({\bf i}^\ast,{\bf g}_+^\ast)+\Lambda({\bf i}^\ast,{{\bf i}'}^\ast)+\Lambda({\bf m}^\ast,{\bf g}_+^\ast)-\Lambda({\bf m}^\ast,{{\bf i}'}^\ast)-\Lambda({\bf m}^\ast,{\bf i}^\ast)-2\lr{{\bf m},{\bf i}}\\
&=\Lambda({{\bf i}'}^\ast,{\bf g}^\ast)-\Lambda({\bf g}_+^\ast,{\bf g}_-^\ast)-\Lambda({{\bf i}'}^\ast,{\bf g}_+^\ast)-\Lambda({\bf m}^\ast,{\bf i}^\ast)-2\lr{{\bf m},{\bf i}}.
\end{flalign*}

On the other hand,
\begin{flalign*}
&q^{-\frac{1}{2}\Lambda({\bf m}^\ast,{\bf i}^\ast)-\lr{{\bf m},{\bf i}}}
\sum\limits_{[G],[I']}v^{\Lambda({{\bf i}'}^\ast,{\bf g}^\ast)}|{}_{G}\Hom_{{\A}}(M,I)_{I'}|\theta'(u_{I'[-1]})\star \theta'(u_{G})\\
&=v^{a_0}\sum\limits_{[G],[I']}v^{\Lambda({{\bf i}'}^\ast,{\bf g}^\ast)}|{}_{G}\Hom_{{\A}}(M,I)_{I'}|v^{-\Lambda({\bf g}_+^\ast,{\bf g}_-^\ast)}u_{\Phi^{-1}(I'[-1])}\star u_{\Phi^{-1}(G_+)}\star u_{\uptau\Phi^{-1}(G_-[-1])}\\
&=v^{a_0}
\sum\limits_{[G],[I']}v^{\Lambda({{\bf i}'}^\ast,{\bf g}^\ast)-\Lambda({\bf g}_+^\ast,{\bf g}_-^\ast)-\Lambda({{\bf i}'}^\ast,{\bf g}_+^\ast)}|{}_{G}\Hom_{{\A}}(M,I)_{I'}|u_{\Phi^{-1}(G_+)\oplus \Phi^{-1}(I'[-1])}\star u_{\uptau\Phi^{-1}(G_-[-1])},\end{flalign*}
where $a_0=-\Lambda({\bf m}^\ast,{\bf i}^\ast)-2\lr{{\bf m},{\bf i}}$ and $G=G_+\oplus G_-$.
Hence, the relation \eqref{hhcfgx2} is preserved under the map $\theta'$.

(3)~~The relation between $u_{P[1]}$~and~$u_{M}$~:
\begin{flalign}\label{pmlgx7}u_{P[1]}\star u_{M}=q^{-\frac{1}{2}\Lambda({\bf p}^\ast,{\bf m}^\ast)-\lr{{\bf p},{\bf m}}}
\sum\limits_{[F],[P']}v^{\Lambda({\bf f}^\ast,{{\bf p}'}^\ast)}|{}_{P'}\Hom_{{\A}}(P,M)_F|u_{F}\star u_{P'[1]}.
\end{flalign}

(i)~If $M\in\A^+$, set $I=\nu(P)$, then $$\theta'(u_{P[1]})\star \theta'(u_{M})= u_{\Phi^{-1}(I[-1])}\star u_{\Phi^{-1}(M)}=v^{-\Lambda({\bf i}^\ast,{\bf m}^\ast)}u_{\Phi^{-1}(I[-1])\oplus \Phi^{-1}(M)}.$$
Using the ideal relation of $\mathcal {D}\mathcal {H}_\mathbbl{\Lambda}^{{\rm cl}}({\C_{d}})$, we obtain
\begin{flalign*}
\theta'(u_{P[1]})\star \theta'(u_{M})=v^{-\Lambda({\bf i}^\ast,{\bf m}^\ast)}&\sum\limits_{\begin{smallmatrix}[\K],[\F']\end{smallmatrix}}v^{\mathbbl{\Lambda}((\Phi^{-1}({\bf m}-{\bf i}))^\ast,{{\bf f}'}^\ast)-\lr{\Phi^{-1}{\bf m}-{\bf f}',\Phi^{-1}{\bf i}}_d}\\&|_{\uptau \K}\Hom(\Phi^{-1}(I[-1]),\uptau \Phi^{-1}(M))_{\uptau \F'}|u_{\F'}\star u_{\uptau \K}.
\end{flalign*}
Note that \begin{flalign*}|_{\uptau \K}\Hom(\Phi^{-1}(I[-1]),\uptau \Phi^{-1}(M))_{\uptau \F'}|&=
|\Hom(\Phi^{-1}(I[-1]),\uptau \Phi^{-1}(M))_{\uptau \K[1]\oplus \uptau \F'}|\\
&=|\Hom(\uptau^{-1}\Phi^{-1}(I[-1]), \Phi^{-1}(M))_{ \K[1]\oplus \F'}|\\
&=|\Hom_{D^b(\A)}(P, M)_{ \Phi(\K[1])\oplus \Phi(\F')}|.\end{flalign*}
Write $\Phi( \K)=X_+\oplus F_-[-1]$ and $\Phi(\F')= F_+\oplus Y_-[-1]$ for some $X_+,F_+\in\A^+$ and $F_-,Y_-\in\A^-$. Then
$\Phi(\K[1])\oplus \Phi(\F')= X_+[1]\oplus F_-\oplus F_+\oplus Y_-[-1].$ Thus, $Y_-=0$.
Hence, $$|_{\uptau \K}\Hom(\Phi^{-1}(I[-1]),\uptau \Phi^{-1}(M))_{\uptau \F'}|=|_{P'}\Hom_{\A}( P, M)_{F}|,$$
where $P'=X_+\in\P_{\A}$ and $F=F_+\oplus F_-$. So, we obtain
$$\theta'(u_{P[1]})\star \theta'(u_{M})=\sum\limits_{\begin{smallmatrix}[P'],[F]\end{smallmatrix}}v^{s_0}|_{P'}\Hom_{\A}( P, M)_{F}|u_{\Phi^{-1}(F_+)}\star u_{\uptau \Phi^{-1}(P'\oplus F_{-}[-1])},$$
where
\begin{flalign*}s_0&=\Lambda({\bf m}^\ast,{\bf i}^\ast)+\mathbbl{\Lambda}((\Phi^{-1}({\bf m}-{\bf i}))^\ast,(\Phi^{-1}{\bf f}_+)^\ast)-\lr{\Phi^{-1}({\bf m}-{\bf f}_+),\Phi^{-1}{\bf i}}_d\\
&=\Lambda({\bf m}^\ast,{\bf i}^\ast)+\mathbbl{\Lambda}({\bf m}^\ast-{\bf i}^\ast,{\bf f}_+^\ast)-\lr{{\bf m}-{\bf f}_+,{\bf i}}.\end{flalign*}
Set $I'=\nu(P')$. Since \begin{flalign*}u_{\uptau \Phi^{-1}(P'\oplus F_{-}[-1])}&=u_{\uptau \Phi^{-1}(F_{-}[-1])\oplus \Phi^{-1}(I'[-1])}\\&=v^{-\mathbbl{\Lambda}((\uptau \Phi^{-1}{\bf f}_-)^\ast,(\Phi^{-1}{{\bf i}'})^\ast)}u_{\uptau \Phi^{-1}( F_{-}[-1])}\star u_{ \Phi^{-1}( I'[-1])}\\&=v^{\mathbbl{\Lambda}({\bf f}_-^\ast,{^\ast{\bf i}'})}u_{\uptau \Phi^{-1}( F_{-}[-1])}\star u_{ \Phi^{-1}( I'[-1])},\end{flalign*}
we get
$$\theta'(u_{P[1]})\star \theta'(u_{M})=\sum\limits_{\begin{smallmatrix}[P'],[F]\end{smallmatrix}}v^{s_1}|_{P'}\Hom_{\A}( P, M)_{F}|u_{\Phi^{-1}(F_+)}\star u_{\uptau \Phi^{-1}( F_{-}[-1])}\star u_{ \Phi^{-1}( I'[-1])},$$
where
\begin{flalign*}
s_1&=\Lambda({\bf m}^\ast,{\bf i}^\ast)+\mathbbl{\Lambda}({\bf m}^\ast-{\bf i}^\ast,{\bf f}_+^\ast)-\lr{{\bf m}-{\bf f}_+,{\bf i}}+\Lambda({\bf f}^\ast-{\bf f}_+^\ast,{^\ast{\bf i}'})\\
&=\Lambda({\bf m}^\ast,{\bf p}^\ast)-\lr{{\bf m},{\bf i}}+\mathbbl{\Lambda}({\bf m}^\ast-{\bf p}^\ast,{\bf f}_+^\ast)-\lr{{\bf f}_+,{\bf i}}-\lr{{\bf m}-{\bf f}_+,{\bf i}}+\Lambda({\bf f}^\ast-{\bf f}_+^\ast,{{\bf p}'}^\ast).
\end{flalign*}

On the other hand,
\begin{flalign*}
&q^{-\frac{1}{2}\Lambda({\bf p}^\ast,{\bf m}^\ast)-\lr{{\bf p},{\bf m}}}
\sum\limits_{[F],[P']}v^{\Lambda({{\bf f}}^\ast,{{\bf p}'}^\ast)}|{}_{P'}\Hom_{{\A}}(P,M)_{F}|\theta'(u_{F})\star \theta'(u_{P'[1]})\\
&=\sum\limits_{[F],[P']}v^{s'_1}|{}_{P'}\Hom_{{\A}}(P,M)_{F}|u_{\Phi^{-1}(F_+)}\star u_{\uptau \Phi^{-1}(F_-[-1])}\star u_{\Phi^{-1}({I'}[-1])},\end{flalign*}
where $s'_1=-\Lambda({\bf p}^\ast,{\bf m}^\ast)-2\lr{{\bf p},{\bf m}}+\Lambda({{\bf f}}^\ast,{{\bf p}'}^\ast)-\Lambda({\bf f}_+^\ast,{\bf f}_-^\ast)$, $I'=\nu(P')$ and $F=F_+\oplus F_-$. It is easy to see that $s_1=s'_1$.
Thus, the relation \eqref{pmlgx7} is preserved under the map $\theta'$.

(ii)~If $M\in\A^-$, set $I=\nu(P)$, then
\begin{flalign*}&\theta'(u_{P[1]})\star \theta'(u_{M})= u_{\Phi^{-1}(I[-1])}\star u_{\uptau\Phi^{-1}(M[-1])}\\&=q^{\frac{1}{2}\mathbbl{\Lambda}((\Phi^{-1}{\bf i})^\ast,(\uptau\Phi^{-1}{\bf m})^\ast)
+\lr{\Phi^{-1}{\bf i},\uptau\Phi^{-1}{\bf m}}_d}\sum_{[\L]}{|\mathrm{Ext}^{1}(\Phi^{-1}(I[-1]),\uptau\Phi^{-1}(M[-1]))_{\uptau \L}|}u_{\uptau \L},\end{flalign*}
since $\Hom(\Phi^{-1}(I[-1]),\uptau\Phi^{-1}(M[-1]))\cong\Hom_{D^b(\A)}(P,M[-1])=0$.
Noting that \begin{flalign*}|\mathrm{Ext}^{1}(\Phi^{-1}(I[-1]),\uptau\Phi^{-1}(M[-1]))_{\uptau \L}|&=|\mathrm{Ext}^{1}(\Phi^{-1}(P),\Phi^{-1}(M[-1]))_{\L}|\\
&=|\Hom_{D^b(\A)}(P,M)_{\Phi(\L)[1]}|,\end{flalign*}
we get
\begin{flalign*}\theta'(u_{P[1]})\star \theta'(u_{M})=q^{\frac{1}{2}{\Lambda}({\bf i}^\ast,(\overline{\tau}{\bf m})^\ast)
+\lr{{\bf i},\overline{\tau}{\bf m}}}\sum_{[\L]}{|\Hom_{D^b(\A)}(P,M)_{\Phi(\L)[1]}|}u_{\uptau \L}.\end{flalign*}
Write $\Phi(\L)=X_+\oplus F[-1]$ for some $X_+\in\A^+$ and $F\in\A^-$, then $\Phi(\L[1])=X_+[1]\oplus F$.
Since we have the exact sequence $0\to X_+\to P\to M\to F\to 0$, we conclude that $X_+=P'$ for some $P'\in\P_{\A}$.
Thus, we have $$\uptau \L=\uptau \Phi^{-1}(P')\oplus\uptau\Phi^{-1}(F[-1])=\Phi^{-1}(I'[-1])\oplus\uptau\Phi^{-1}(F[-1]),$$ where $I'=\nu(P')$. Hence, we get
\begin{flalign*}\theta'(u_{P[1]})\star \theta'(u_{M})=v^{-{\Lambda}({^\ast{\bf i}},{\bf m}^\ast)
-2\lr{{\bf m},{\bf i}}}\sum_{[P'],[F]}{|_{P'}\Hom_{\A)}(P,M)_{F}|}u_{\Phi^{-1}(I'[-1])\oplus\uptau\Phi^{-1}(F[-1])}.\end{flalign*}
Since \begin{flalign*}\Ext^1(\uptau\Phi^{-1}(F[-1]),\Phi^{-1}(I'[-1]))&\cong\Ext^1(\Phi^{-1}(F[-1]),\Phi^{-1}(P'))\\
&\cong\Hom_{D^b(\A)}(F[-1],P'[1])=0,\end{flalign*}
we have
\begin{flalign}\label{fxyjh}
\theta'(u_{P[1]})\star \theta'(u_{M})=\sum_{[P'],[F]}v^{s_2}{|_{P'}\Hom_{\A}(P,M)_{F}|}u_{\uptau\Phi^{-1}(F[-1])}\star u_{\Phi^{-1}(I'[-1])},\end{flalign}
where $s_2=-{\Lambda}({^\ast{\bf i}},{\bf m}^\ast)
-2\lr{{\bf m},{\bf i}}-\Lambda((\overline{\tau}{\bf f})^\ast,{{\bf i}'}^\ast)=-{\Lambda}({{\bf p}^\ast},{\bf m}^\ast)-2\lr{{\bf p},{\bf m}}+\Lambda({\bf f}^\ast,{{\bf p}'}^\ast)$.
Since $M\in\A^-$, we conclude that $F\in\A^-$ in \eqref{fxyjh}. It follows that
\begin{flalign*}
\theta'(u_{P[1]})\star \theta'(u_{M})=q^{-\frac{1}{2}\Lambda({\bf p}^\ast,{\bf m}^\ast)-\lr{{\bf p},{\bf m}}}
\sum\limits_{[F],[P']}v^{\Lambda({{\bf f}}^\ast,{{\bf p}'}^\ast)}|{}_{P'}\Hom_{{\A}}(P,M)_{F}|\theta'(u_{F})\star \theta'(u_{P'[1]}).\end{flalign*}
Hence, the relation \eqref{pmlgx7} is preserved under the map $\theta'$.

(3)~~The relations between $u_{P[1]}$ and $u_{I[-1]}$~:
\begin{flalign}\label{pqlgx2}
u_{P[1]}\star u_{Q[1]}=q^{\frac{1}{2}\Lambda({\bf p}^\ast,{\bf q}^\ast)}
u_{(P\oplus Q)[1]}
=q^{\Lambda({\bf p}^\ast,{\bf q}^\ast)}u_{Q[1]}\star u_{P[1]};\end{flalign}
\begin{flalign}\label{iplgx8}u_{I[-1]}\star u_{P[1]}=q^{\Lambda({\bf i}^\ast,{\bf p}^\ast)-\lr{{\bf p},{\bf i}}}u_{P[1]}\star u_{I[-1]}.\end{flalign}
For \eqref{pqlgx2},
set $I=\nu(P)$ and $J=\nu(Q)$. Noting that \begin{flalign*}\theta'(u_{P[1]})\star \theta'(u_{Q[1]})&=u_{\Phi^{-1}(I[-1])}\star u_{\Phi^{-1}(J[-1])}\\
&=v^{\mathbbl{\Lambda}((\Phi^{-1}{\bf i})^\ast,(\Phi^{-1}{\bf j})^\ast)}u_{\Phi^{-1}(I[-1])\oplus\Phi^{-1}(J[-1])}\\
&=v^{\mathbbl{\Lambda}({\bf p}^\ast,{\bf q}^\ast)}u_{\Phi^{-1}((I\oplus J)[-1])}\\
&=q^{\frac{1}{2}\Lambda({\bf p}^\ast,{\bf q}^\ast)}\theta'(u_{(P\oplus Q)[1]}),\end{flalign*}
we easily get the relation \eqref{pqlgx2} is preserved under the map $\theta'$. Similarly, we obtain that the relation \begin{flalign}\label{ijlgx1}u_{I[-1]}\star u_{J[-1]}=
q^{\frac{1}{2}\Lambda({\bf i}^\ast,{\bf j}^\ast)}u_{(I\oplus J)[-1]}
=q^{\Lambda({\bf i}^\ast,{\bf j}^\ast)}u_{J[-1]}\star u_{I[-1]}\end{flalign}
is preserved under the map $\theta'$.

For \eqref{iplgx8}, set $J=\nu(P)$. Then
\begin{flalign*}\theta'(u_{I[-1]})\star \theta'(u_{P[1]})=u_{\Phi^{-1}(I[-1])}\star u_{\Phi^{-1}(J[-1])}=v^{\Lambda({\bf i}^\ast,{\bf j}^\ast)}u_{\Phi^{-1}((I\oplus J)[-1])}\end{flalign*}
and
\begin{flalign*}q^{\Lambda({\bf i}^\ast,{\bf p}^\ast)-\lr{{\bf p},{\bf i}}}\theta'(u_{P[1]})\star \theta'(u_{I[-1]})&=v^{2\Lambda({\bf i}^\ast,{\bf p}^\ast)-2\lr{{\bf p},{\bf i}}}u_{\Phi^{-1}(J[-1])}\star u_{\Phi^{-1}(I[-1])}\\
&=v^{2\Lambda({\bf i}^\ast,{\bf p}^\ast)-2\lr{{\bf p},{\bf i}}+\Lambda({\bf j}^\ast,{\bf i}^\ast)}u_{\Phi^{-1}((I\oplus J)[-1])}\\
&=v^{\Lambda({\bf i}^\ast,{\bf j}^\ast)}u_{\Phi^{-1}((I\oplus J)[-1])}.\end{flalign*}
Hence, the relation \eqref{iplgx8} is preserved under the map $\theta'$.

In what follows, let us illustrate the arguments above are sufficient to conclude that $\theta'$ is an algebra homomorphism.
Set $A_1={\rm span}\{u_{I[-1]}~|~I\in\I_{\A}\}$, $A_2={\rm span}\{u_{M_+}~|~M_+\in{\A}_+\}$, $A_3={\rm span}\{u_{M_-}~|~M_-\in{\A}_-\}$
and $A_4={\rm span}\{u_{P[1]}~|~P\in\P_{\A}\}$. It is easy to see that each $A_i$ is a unital subalgebra
of $\mathcal {D}\mathcal {H}_{\Lambda}^{\rm ec}({\A})$, and the multiplication induces an isomorphism of $\mathbb{Q}(v)$-linear spaces
$$A_1\otimes A_2\otimes A_3\otimes A_4\longrightarrow\mathcal {D}\mathcal {H}_{\Lambda}^{\rm ec}({\A}),$$
where $\otimes$ is the tensor product over $\mathbb{Q}(v)$. By the definition of Hall multiplications, clearly, the condition (b) in Lemma \ref{lem:criterion-algebra-homomorphism}
also holds for these subalgebras here. According to the arguments above, the map $\theta'$ satisfies
the conditions (i), (ii) and (iii) in Lemma \ref{lem:criterion-algebra-homomorphism}. Therefore, using Lemma \ref{lem:criterion-algebra-homomorphism}, we complete the proof.
\end{proof}

\begin{theorem}
The map $\Theta':\mathcal {D}\mathcal {H}_{\Lambda}^{\rm cl}({\A})\longrightarrow\mathcal {D}\mathcal {H}_\mathbbl{\Lambda}^{{\rm cl}}({\C_{d}})$ defined by
\begin{flalign*}&\Theta'(u_{I[-1]\oplus M\oplus P[1]})=\\&v^{\Lambda({\bf i}^\ast,({\bf m}-{\bf p})^\ast)+\Lambda({\bf m}^\ast,{\bf p}^\ast)-\Lambda({\bf m}_+^\ast,{\bf m}_-^\ast)}u_{\Phi^{-1}(I[-1])}\star u_{\Phi^{-1}( M_+)}\star u_{\uptau\Phi^{-1}(M_-[-1])}\star u_{\Phi^{-1}(\nu(P)[-1])}\end{flalign*} for any $M=M_+\oplus M_-$, $I\in\I_{{\A}}$ and $P\in\P_{{\A}}$, where $M_+\in\A^+$ and $M_-\in\A^-$, is an isomorphism of algebras.
\end{theorem}
\begin{proof}
In order to prove that the algebra homomorphism $\theta'$ induces the algebra homomorphism $\Theta'$, since it is clear that $\theta'(u_{\nu^{-1}(I)[1]})=\theta'(u_{I[-1]})=u_{\Phi^{-1}(I[-1])}$ for any $I\in\I_{\A}$, we only need to show that the ideal relation of $\mathcal {D}\mathcal {H}_{\Lambda}^{\rm cl}({\A})$
\begin{flalign}\label{mlxdygx}
u_{M\oplus N}=\sum\limits_{\begin{smallmatrix}[D],[A],[I]\end{smallmatrix}}v^{\Lambda(({\bf m}+{\bf n})^*,{\bf a}^*)+\lr{{\bf m}-{\bf a},{\bf n}}}|_D\Hom_{{\A}}(N,\tau M)_{\tau A\oplus I}|u_{A}\star u_{D\oplus I[-1]}\end{flalign}
is preserved under the map $\theta'$, where each $A$ has the same maximal projective direct summand $P'$ as $M$, and each $I\in\I_{\A}$.
According to Proposition \ref{lxyuehua}, it suffices to proceed the proof in the following steps.

(i)~If $M,N\in\A^+$, then $\theta'(u_{M\oplus N})=u_{\Phi^{-1}(M)\oplus \Phi^{-1}(N)}$. Using the ideal relation of $\mathcal {D}\mathcal {H}_\mathbbl{\Lambda}^{{\rm cl}}({\C_{d}})$, we have
\begin{flalign*}
\theta'(u_{M\oplus N})=\sum\limits_{\begin{smallmatrix}[\F],[\G]\end{smallmatrix}}&v^{\mathbbl{\Lambda}((\Phi^{-1}{\bf m}+\Phi^{-1}{\bf n})^*,(\uptau^{-1}{\bf g})^*)+\lr{\Phi^{-1}{\bf m}-\uptau^{-1}{\bf g},\Phi^{-1}{\bf n}}_d}\\&|_{\F}\Hom(\Phi^{-1}(N),\uptau \Phi^{-1}(M))_{\G}|u_{\uptau^{-1}\G}\star u_{\F}.
\end{flalign*}
Write $\Phi(\F)=D\oplus X_-[-1]$ and $\Phi(\G)=Y_+\oplus Y_-[-1]$ for some $D,Y_+\in\A^+$ and $X_-,Y_-\in\A^-$.
Then we have
\begin{flalign*}|_{\F}\Hom(\Phi^{-1}(N),\uptau \Phi^{-1}(M))_{\G}|&=|\Hom(\Phi^{-1}(N),\uptau \Phi^{-1}(M))_{\F[1]\oplus\G}|\\
&=|\Hom_{D^b(\A)}(N,\overline{\tau} M)_{Y_-[-1]\oplus X_-\oplus Y_+\oplus D[1]}|\\
&=|\Hom_{D^b(\A)}(N,\tau M'\oplus I'[-1])_{D[1]\oplus X_-\oplus Y_+\oplus Y_-[-1]}|,\end{flalign*}
where $I'=\nu(P')$, $P'$ is the maximal projective direct summand of $M$ and $M'\oplus P'= M$.
By the exact sequence
$$0\to D\to N\to \tau M'\to X_-\oplus Y_+\to0\to I'\to Y_-\to0,$$
we conclude that $Y_-\cong I'$.

Write $X_-=X_-'\oplus I$ such that $I$ is the maximal injective direct summand of $X_-$. Since $X_-', Y_+$ have no nonzero injective direct summands, we can write $\tau^{-1}X_-'=A_-'$ and $\tau^{-1}Y_+=A_+'$ for some $A_-'\in\A^-$ and $A_+'\in\A^+$, where $A_+', A_-'$ have no nonzero projective direct summands. Thus, $ X_-\oplus Y_+=\tau A'\oplus I$, where $A'=A_+'\oplus A_-'$. Hence, we obtain
\begin{flalign*}|\Hom_{D^b(\A)}(N,\tau M'\oplus I'[-1])_{D[1]\oplus X_-\oplus Y_+\oplus Y_-[-1]}|&=|\Hom_{D^b(\A)}(N,\tau M')_{D[1]\oplus \tau A'\oplus I}|\\&=|_D\Hom_\A{(N,\tau M')_{\tau A'\oplus I}}|.\end{flalign*}

Noting that $\uptau^{-1}\G=\uptau^{-1}\Phi^{-1}(\overline{\tau}A'_+)\oplus\uptau^{-1}\Phi^{-1}(I'[-1])=\Phi^{-1}(A'_+)\oplus\Phi^{-1}(P')$ and
\begin{flalign*}&\mathbbl{\Lambda}((\Phi^{-1}{\bf m}+\Phi^{-1}{\bf n})^*,(\uptau^{-1}{\bf g})^*)+\lr{\Phi^{-1}{\bf m}-\uptau^{-1}{\bf g},\Phi^{-1}{\bf n}}_d\\&=\Lambda({\bf m}^\ast+{\bf n}^\ast,{{\bf a}_+'}^\ast+{{\bf p}'}^\ast)+\lr{{\bf m}-{\bf a}'_+-{{\bf p}'},{\bf n}},\end{flalign*}
we get
\begin{flalign*}
\theta'(u_{M\oplus N})=\sum\limits_{\begin{smallmatrix}[D],[A'],[I]\end{smallmatrix}}&v^{\Lambda({\bf m}^\ast+{\bf n}^\ast,{{\bf a}_+'}^\ast+{{\bf p}'}^\ast)+\lr{{\bf m}-{\bf a}'_+-{{\bf p}'},{\bf n}}}|_D\Hom_\A{(N,\tau M')_{\tau A'\oplus I}}|\\&u_{\Phi^{-1}(A'_+)\oplus\Phi^{-1}(P')}\star u_{\Phi^{-1}(D)\oplus \Phi^{-1}(\tau A'_-[-1])\oplus \Phi^{-1}(I[-1])}.
\end{flalign*}

On the other hand,
\begin{flalign*}&\sum\limits_{\begin{smallmatrix}[D],[A],[I]\end{smallmatrix}}v^{\Lambda(({\bf m}+{\bf n})^*,{\bf a}^*)+\lr{{\bf m}-{\bf a},{\bf n}}}|_D\Hom_{{\A}}(N,\tau M)_{\tau A\oplus I}|\theta'(u_{A})\star \theta'(u_{D\oplus I[-1]})\\
&=\sum\limits_{\begin{smallmatrix}[D],[A],[I]\end{smallmatrix}}v^{t'_0}|_D\Hom_{{\A}}(N,\tau M')_{\tau A'\oplus I}|u_{\Phi^{-1}(A'_+\oplus P')}\star u_{\uptau\Phi^{-1}(A'_-[-1])}\star u_{\Phi^{-1}(I[-1])}\star u_{\Phi^{-1}(D)},
\end{flalign*}
where $t'_0=\Lambda(({\bf m}+{\bf n})^*,{\bf a}^*)+\lr{{\bf m}-{\bf a},{\bf n}}-\Lambda(({\bf a}'_++{\bf p}')^\ast,{{\bf a}'_-}^\ast)+\Lambda({\bf i}^\ast,{\bf d}^\ast)$, we recall that $M=M'\oplus P'$, $A=A'\oplus P'$, $P'$ is the maximal projective direct summand of $M$, $A'$ has no nonzero projective direct summands and write $A'=A'_+\oplus A'_-$ for some $A'_+\in\A^+$ and $A'_-\in\A^-$.
Since \begin{flalign*}&u_{\uptau\Phi^{-1}(A'_-[-1])}\star u_{\Phi^{-1}(I[-1])}\star u_{\Phi^{-1}(D)}\\&=v^{\Lambda((\tau{\bf a}'_-)^\ast,{\bf i}^\ast)-\Lambda((\tau{\bf a}'_-)^\ast+{\bf i}^\ast,{\bf d}^\ast)}u_{\uptau\Phi^{-1}(A'_-[-1])\oplus \Phi^{-1}(I[-1])\oplus\Phi^{-1}(D)}
\\&=v^{-\Lambda({{\bf a}'_-}^\ast,{^\ast{\bf i}})+\Lambda({{\bf a}'_-}^\ast,{^\ast{\bf d}})-\Lambda({\bf i}^\ast,{\bf d}^\ast)}u_{\Phi^{-1}(D)\oplus \Phi^{-1}(\tau A'_-[-1])\oplus \Phi^{-1}(I[-1])},\end{flalign*}
we obtain
\begin{flalign*}&\sum\limits_{\begin{smallmatrix}[D],[A],[I]\end{smallmatrix}}v^{\Lambda(({\bf m}+{\bf n})^*,{\bf a}^*)+\lr{{\bf m}-{\bf a},{\bf n}}}|_D\Hom_{{\A}}(N,\tau M)_{\tau A\oplus I}|\theta'(u_{A})\star \theta'(u_{D\oplus I[-1]})\\
&=\sum\limits_{\begin{smallmatrix}[D],[A],[I]\end{smallmatrix}}v^{t_0}|_D\Hom_{{\A}}(N,\tau M')_{\tau A'\oplus I}|u_{\Phi^{-1}(A'_+\oplus P')}\star u_{\Phi^{-1}(D)\oplus \Phi^{-1}(\tau A'_-[-1])\oplus \Phi^{-1}(I[-1])},
\end{flalign*}
where $t_0=\Lambda(({\bf m}+{\bf n})^*,{\bf a}^*)+\lr{{\bf m}-{\bf a},{\bf n}}-\Lambda(({\bf a}'_++{\bf p}')^\ast,{{\bf a}'_-}^\ast)-\Lambda({{\bf a}'_-}^\ast,{^\ast{\bf i}})+\Lambda({{\bf a}'_-}^\ast,{^\ast{\bf d}}).$
Note that \begin{flalign*}&t_0-\Lambda({\bf m}^\ast+{\bf n}^\ast,{{\bf a}_+'}^\ast+{{\bf p}'}^\ast)-\lr{{\bf m}-{\bf a}'_+-{{\bf p}'},{\bf n}}\\
&=\Lambda({\bf m}^\ast+{\bf n}^\ast,{{\bf a}_-'}^\ast)-\lr{{\bf a}'_-,{\bf n}}-\Lambda(({\bf a}'_++{\bf p}')^\ast,{{\bf a}'_-}^\ast)+\Lambda({^\ast{\bf i}},{{\bf a}'_-}^\ast)-\Lambda({^\ast{\bf d}},{{\bf a}'_-}^\ast)\\
&=\Lambda(({{\bf m}'}-{\bf a}'_+)^\ast+{\bf n}^\ast+{^\ast{\bf i}}-{^\ast{\bf d}},{{\bf a}_-'}^\ast)-\lr{{\bf a}'_-,{\bf n}}.
\end{flalign*}
Since ${\bf d}-{\bf n}-{\bf i}=\tau{\bf a}'-\tau{\bf m}'$, we have ${{\bf m}'}^\ast-{{\bf a}'}^\ast={^\ast{\bf d}}-{^\ast{\bf n}}-{^\ast{\bf i}}.$
Then it follows that $t_0=\Lambda({\bf m}^\ast+{\bf n}^\ast,{{\bf a}_+'}^\ast+{{\bf p}'}^\ast)+\lr{{\bf m}-{\bf a}'_+-{{\bf p}'},{\bf n}}$. Hence, the relation \eqref{mlxdygx} is preserved under the map $\theta'$.

(ii)~If $M,N\in\A^-$, then $\theta'(u_{M\oplus N})=u_{\uptau\Phi^{-1}(M[-1])\oplus \uptau\Phi^{-1}(N[-1])}$. We remark that in this case $M$ has no non-zero projective direct summands. Using the ideal relation of $\mathcal {D}\mathcal {H}_\mathbbl{\Lambda}^{{\rm cl}}({\C_{d}})$, we have
\begin{flalign*}
\theta'(u_{M\oplus N})=\sum\limits_{\begin{smallmatrix}[\F],[\G]\end{smallmatrix}}&v^{-\mathbbl{\Lambda}((\uptau\Phi^{-1}({\bf m}+{\bf n}))^*,{\bf g}^*)+\lr{\uptau\Phi^{-1}{\bf m}+{\bf g},\uptau\Phi^{-1}{\bf n}}_d}\\&|_{\uptau\F}\Hom(\uptau\Phi^{-1}(N[-1]),\uptau\uptau \Phi^{-1}(M[-1]))_{\tau\G}|u_{\G}\star u_{\uptau\F}.
\end{flalign*}
Write $\Phi(\F)=X_+\oplus D_-[-1]$ and $\Phi(\G)=D_+\oplus Y_-[-1]$ for some $X_+,D_+\in\A^+$ and $D_-,Y_-\in\A^-$.
Then we have
\begin{flalign*}|_{\uptau\F}\Hom(\uptau\Phi^{-1}(N[-1]),\uptau\uptau \Phi^{-1}(M[-1]))_{\tau\G}|&=|\Hom(\uptau\Phi^{-1}(N[-1]),\uptau\uptau \Phi^{-1}(M[-1]))_{\tau(\F[1]\oplus\G)}|\\
&=|\Hom_{D^b(\A)}(N[-1],\overline{\tau}M[-1])_{\Phi(\F[1])\oplus\Phi(\G)}|\\
&=|\Hom_{D^b(\A)}(N,{\tau}M)_{X_+[2]\oplus D_-[1]\oplus D_+[1]\oplus Y_-}|.\end{flalign*}
By the exact sequence
$$0\to X_+\to0\to0\to D_+\oplus D_-\to N\to \tau M\to Y_-\to 0,$$
we get that $X_+=0$. Write $Y_-=Y_-'\oplus I$ such that $I$ is the maximal injective direct summand of $Y_-$.
Since $Y_-'$ has no non-zero injective direct summands, we can write $\tau^{-1}Y'_-=A$ for some $A\in\A^-$ without non-zero projective direct summands.
Set $D=D_+\oplus D_-$.
Thus, we have
\begin{flalign*}|\Hom_{D^b(\A)}(N,{\tau}M)_{X_+[2]\oplus D_-[1]\oplus D_+[1]\oplus Y_-}|&=|\Hom_{D^b(\A)}(N,\tau M)_{D[1]\oplus \tau A\oplus I}|\\&=|_D\Hom_\A{(N,\tau M)_{\tau A\oplus I}}|.\end{flalign*}

Noting that $\G=\Phi^{-1}(D_+)\oplus\Phi^{-1}(\overline{\tau}A[-1])\oplus \Phi^{-1}(I[-1])=\Phi^{-1}(D_+)\oplus\uptau\Phi^{-1}(A[-1])\oplus \Phi^{-1}(I[-1])$, $\uptau\F=\uptau\Phi^{-1}(D_-[-1])$ and
\begin{flalign*}&-\mathbbl{\Lambda}((\uptau\Phi^{-1}({\bf m}+{\bf n}))^*,{\bf g}^*)+\lr{\uptau\Phi^{-1}{\bf m}+{\bf g},\uptau\Phi^{-1}{\bf n}}_d\\&=-\mathbbl{\Lambda}((\tau{\bf m}+\tau{\bf n})^*,{\bf d}_+^*-(\tau{\bf a})^\ast-{\bf i}^\ast)+\lr{\tau{\bf m}+{\bf d}_+-\tau{\bf a}-{\bf i},\tau{\bf n}}\\
&=\Lambda({\bf m}^\ast+{\bf n}^\ast,{^\ast{\bf d}_+}+{\bf a}^\ast-{^\ast{\bf i}})+\lr{{\bf m},{\bf n}}-\lr{{\bf n},{\bf d}_+}-\lr{{\bf a},{\bf n}}+\lr{{\bf n},{\bf i}}=:t_1,\end{flalign*}
we get
\begin{flalign*}
\theta'(u_{M\oplus N})=\sum\limits_{\begin{smallmatrix}[D],[A],[I]\end{smallmatrix}}&v^{t_1}|_D\Hom_\A{(N,\tau M)_{\tau A\oplus I}}|u_{\Phi^{-1}(D_+)\oplus\uptau\Phi^{-1}(A[-1])\oplus\Phi^{-1}(I[-1])}\star u_{\uptau\Phi^{-1}(D_-[-1])}.
\end{flalign*}

On the other hand,
\begin{flalign*}&\sum\limits_{\begin{smallmatrix}[D],[A],[I]\end{smallmatrix}}v^{\Lambda(({\bf m}+{\bf n})^*,{\bf a}^*)+\lr{{\bf m}-{\bf a},{\bf n}}}|_D\Hom_{{\A}}(N,\tau M)_{\tau A\oplus I}|\theta'(u_{A})\star \theta'(u_{D\oplus I[-1]})\\
&=\sum\limits_{\begin{smallmatrix}[D],[A],[I]\end{smallmatrix}}v^{t''_1}|_D\Hom_{{\A}}(N,\tau M)_{\tau A\oplus I}|u_{\uptau\Phi^{-1}(A[-1])}\star u_{\Phi^{-1}(I[-1])}\star u_{\Phi^{-1}(D_+)}\star u_{\uptau\Phi^{-1}(D_-[-1])},
\end{flalign*}
where $t''_1=\Lambda(({\bf m}+{\bf n})^*,{\bf a}^*)+\lr{{\bf m}-{\bf a},{\bf n}}+\Lambda({\bf i}^\ast,{\bf d}^\ast)-\Lambda({\bf d}_+^\ast,{\bf d}_-^\ast)$.
Since \begin{flalign*}&u_{\uptau\Phi^{-1}(A[-1])}\star u_{\Phi^{-1}(I[-1])}\star u_{\Phi^{-1}(D_+)}\\&=v^{\mathbbl{\Lambda}((\uptau\Phi^{-1}{\bf a})^\ast,(\Phi^{-1}{\bf i})^\ast)-\mathbbl{\Lambda}((\uptau\Phi^{-1}{\bf a}+\Phi^{-1}{\bf i})^\ast,(\Phi^{-1}{\bf d}_+)^\ast)}u_{\uptau\Phi^{-1}(A[-1])\oplus \Phi^{-1}(I[-1])\oplus \Phi^{-1}(D_+)}
\\&=v^{-\Lambda({\bf a}^\ast,{^\ast{\bf i}})+\Lambda({\bf a}^\ast,{^\ast{\bf d}_+})-\Lambda({\bf i}^\ast,{\bf d}_+^\ast)}u_{\uptau\Phi^{-1}(A[-1])\oplus \Phi^{-1}(I[-1])\oplus \Phi^{-1}(D_+)},\end{flalign*}
we obtain
\begin{flalign*}&\sum\limits_{\begin{smallmatrix}[D],[A],[I]\end{smallmatrix}}v^{\Lambda(({\bf m}+{\bf n})^*,{\bf a}^*)+\lr{{\bf m}-{\bf a},{\bf n}}}|_D\Hom_{{\A}}(N,\tau M)_{\tau A\oplus I}|\theta'(u_{A})\star \theta'(u_{D\oplus I[-1]})\\
&=\sum\limits_{\begin{smallmatrix}[D],[A],[I]\end{smallmatrix}}v^{t'_1}|_D\Hom_{{\A}}(N,\tau M)_{\tau A\oplus I}|u_{\uptau\Phi^{-1}(A[-1])\oplus \Phi^{-1}(I[-1])\oplus \Phi^{-1}(D_+)}\star u_{\uptau\Phi^{-1}(D_-[-1])},
\end{flalign*}
where $t'_1=t''_1-\Lambda({\bf a}^\ast,{^\ast{\bf i}})+\Lambda({\bf a}^\ast,{^\ast{\bf d}_+})-\Lambda({\bf i}^\ast,{\bf d}_+^\ast).$

Noting that ${\bf d}-{\bf i}=\tau({\bf a}-{\bf m})+{\bf n}$, we get ${^\ast{\bf d}}-{^\ast{\bf i}}={\bf m}^\ast-{\bf a}^\ast+{^\ast{\bf n}}$. Thus, we have \begin{flalign*}-\Lambda({\bf d}_+^\ast,{\bf d}_-^\ast)+\Lambda({\bf a}^\ast,{^\ast{\bf d}_+})-\Lambda({\bf i}^\ast,{\bf d}_+^\ast)&=\Lambda({^\ast{\bf d}}+{\bf a}^\ast-{^\ast{\bf i}},{^\ast{\bf d}_+})\\&=\Lambda({\bf m}^\ast+{^\ast{\bf n}},{^\ast{\bf d}_+})\\&=\Lambda({\bf m}^\ast+{{\bf n}^\ast},{^\ast{\bf d}_+})-\lr{{\bf n},{\bf d}_+}\end{flalign*}
and $\Lambda({\bf i}^\ast,{\bf d}^\ast)-\Lambda({\bf a}^\ast,{^\ast{\bf i}})=-\Lambda({\bf a}^\ast+{^\ast{\bf d}},{^\ast{\bf i}})=-\Lambda({\bf m}^\ast+{^\ast{\bf n}},{^\ast{\bf i}})=-\Lambda({\bf m}^\ast+{{\bf n}^\ast},{^\ast{\bf i}})+\lr{{\bf n},{\bf i}}.$
Hence, $t_1=t'_1$ and the relation \eqref{mlxdygx} is preserved under the map $\theta'$.

(iii)~If $M\in\A^-$ and $N\in\A^+$, then $\theta'(u_{M\oplus N})=v^{-\Lambda({\bf n}^\ast,{\bf m}^\ast)}u_{\Phi^{-1}(N)}\star u_{\uptau\Phi^{-1}(M[-1])}$. Noting that $\Hom(\Phi^{-1}(N),\uptau\Phi^{-1}(M[-1]))\cong\Hom_{D^b(\A)}(N,\tau M[-1])=0$, we get
\begin{flalign*}
\theta'(u_{M\oplus N})&=v^{-\Lambda({\bf n}^\ast,{\bf m}^\ast)-\Lambda({\bf n}^\ast,(\tau{\bf m})^\ast)-2\lr{{\bf n},\tau{\bf m}}}
\sum\limits_{[\L]}|\Ext^1(\Phi^{-1}(N),\uptau\Phi^{-1}(M[-1]))_{\L}|u_{\L}\\
&=v^{\lr{{\bf m},{\bf n}}}
\sum\limits_{[\L]}|\Hom(N,\tau M)_{\Phi(\L[1])}|u_{\L}.
\end{flalign*}
Write $\Phi(\L)=D\oplus X_-[-1]$ for some $D\in\A^{+}$ and $X_-\in\A^-$. Furthermore, let us write $X_-=\tau A\oplus I$ such that $I$ is the maximal injective direct summand of $X_-$ and $A$ has no nonzero projective direct summands. Thus, $\Phi(\L[1])=D[1]\oplus \tau A\oplus I$, and we obtain
\begin{flalign*}
\theta'(u_{M\oplus N})=v^{\lr{{\bf m},{\bf n}}}
\sum\limits_{[D],[A],[I]}|_D\Hom(N,\tau M)_{\tau A\oplus I}|u_{\Phi^{-1}(D)\oplus\tau\Phi^{-1}(A[-1])\oplus\Phi^{-1}(I[-1])}.
\end{flalign*}

On the other hand,
\begin{flalign*}&\sum\limits_{\begin{smallmatrix}[D],[A],[I]\end{smallmatrix}}v^{\Lambda(({\bf m}+{\bf n})^*,{\bf a}^*)+\lr{{\bf m}-{\bf a},{\bf n}}}|_D\Hom_{{\A}}(N,\tau M)_{\tau A\oplus I}|\theta'(u_{A})\star \theta'(u_{D\oplus I[-1]})\\
&=\sum\limits_{\begin{smallmatrix}[D],[A],[I]\end{smallmatrix}}v^{t'_2}|_D\Hom_{{\A}}(N,\tau M)_{\tau A\oplus I}|u_{\uptau\Phi^{-1}(A[-1])}\star u_{\Phi^{-1}(I[-1])}\star u_{\Phi^{-1}(D)}\\
&=\sum\limits_{\begin{smallmatrix}[D],[A],[I]\end{smallmatrix}}v^{t_2}|_D\Hom_{{\A}}(N,\tau M)_{\tau A\oplus I}|u_{\uptau\Phi^{-1}(A[-1])\oplus \Phi^{-1}(I[-1])\oplus \Phi^{-1}(D)},
\end{flalign*}
where $t'_2=\Lambda(({\bf m}+{\bf n})^*,{\bf a}^*)+\lr{{\bf m}-{\bf a},{\bf n}}+\Lambda({\bf i}^\ast,{\bf d}^\ast)$ and \begin{flalign*}t_2&=t'_2+\Lambda((\tau{\bf a})^\ast,{\bf i}^\ast)-\Lambda((\tau{\bf a})^\ast+{\bf i}^\ast,{\bf d}^\ast)\\
&=\Lambda(({\bf m}+{\bf n})^*,{\bf a}^*)+\lr{{\bf m}-{\bf a},{\bf n}}+\Lambda({\bf a}^\ast,{^\ast {\bf d}}-{^\ast {\bf i}}).\end{flalign*}
Noting that ${\bf d}-{\bf i}={\bf n}-\tau({\bf m}-{\bf a})$, we have ${^\ast {\bf d}}-{^\ast {\bf i}}={^\ast {\bf n}}-{^\ast (\tau{\bf m})}+{^\ast (\tau{\bf a})}={^\ast {\bf n}}+{\bf m}^\ast-{\bf a}^\ast$.
Thus, we obtain $t_2=\lr{{\bf m},{\bf n}}$ and the relation \eqref{mlxdygx} is preserved under the map $\theta'$.

(iv)~If $M\in\A^+$ and $N\in\A^-$, then $\Ext_{\A}^1(M,N)=0$. Thus, $\Hom_{\A}(N,\tau M)=0$. In this case, the relation \eqref{mlxdygx} becomes
$u_{M\oplus N}=v^{-\Lambda({\bf m}^\ast,{\bf n}^\ast)}u_{M}\star u_{N}$. By the definition of $\theta'$, we have $\theta'(u_{M\oplus N})=v^{-\Lambda({\bf m}^\ast,{\bf n}^\ast)}u_{\Phi^{-1}(M)}\star u_{\uptau\Phi^{-1}(N[-1])}=v^{-\Lambda({\bf m}^\ast,{\bf n}^\ast)}\theta'(u_{M})\star \theta'(u_{N}),$ i.e. the relation \eqref{mlxdygx} is preserved under the map $\theta'$.

Hence, the map $\Theta'$ is an algebra homomorphism.

By Corollary \ref{cor:action-indecomposable-objects}, it is easy to see that $\Theta'\circ\Theta(u_\M)=u_\M$ for any $\M\in \mathfrak{T}$. For any indecomposable $\N\in \mathfrak{F}$, we have $\Theta'\circ\Theta(u_\N)=\Theta'(u_{\bar{\tau}^{-1}\Phi(\N)[1]})$.
If $\Phi(\N)[1]=I$ for some indecomposable $I\in\I_{\A}$, set $P=\nu^{-1}(I)$, then $$\Theta'\circ\Theta(u_\N)=\Theta'(u_{P[1]})=u_{\Phi^{-1}(I[-1])}=u_{\N}.$$
If $\Phi(\N)[1]=N$ for some indecomposable non-injective $N\in\A^-$, then $$\Theta'\circ\Theta(u_\N)=\Theta'(u_{\bar{\tau}^{-1}N})=u_{\uptau\Phi^{-1}(\bar{\tau}^{-1}N[-1])}=u_{\Phi^{-1}(N)[-1]}=u_{\N}.$$
Thus, we obtain $\Theta'\circ\Theta(u_\N)=u_{\N}$.
Noting that $\{u_{\N}\mid \text{$\N\in \mathfrak{F}$ is indecomposable} \}\cup\{u_\M\mid \M\in \mathfrak{T}\}$ forms a generator set of $\mathcal{DH}_{\mathbbl{\Lambda}}^{\rm cl}(\mathcal{C}_{d})$, we conclude that $\Theta'\circ\Theta={\rm Id}$.

On the other hand, for any $M\in \A^+$, we have $\Phi^{-1}(M)\in \mathfrak{T}$. It follows that
\[
\Theta\circ\Theta'(u_M)=\Theta(u_{\Phi^{-1}(M)})=u_M.
\]
For any indecomposable $N\in \A^-$, $\uptau \Phi^{-1}(N[-1])\in \mathfrak{F}$. Thus, we get
\[
\Theta\circ\Theta'(u_N)=\Theta(u_{\uptau\Phi^{-1}(N[-1])})=u_N.
\]
For any $P\in \mathcal{P}_\A$, set $I=\nu(P)$, then
\[
\Theta\circ\Theta'(u_{P[1]})=\Theta(u_{\Phi^{-1}(I[-1])})=u_{\bar{\tau}^{-1}I}=u_{P[1]}.
\]
Similarly, since $\{u_M\mid M\in \A^+\}\cup\{N\in \A^-\mid \text{$N$ is indecomposable}\}\cup \{u_{P[1]}\mid P\in \mathcal{P}_\A\}$ forms a generator set of $\mathcal{DH}_\Lambda^{\rm cl}(\A)$, we obtain that $\Theta\circ \Theta'={\rm Id}$. Therefore, both $\Theta$ and $\Theta'$ are isomorphisms.
\end{proof}
\subsection{Applications}
Let $\mathcal{A}_q({\Lambda},{B})$ be the specialized quantum cluster algebra associated with the compatible pair $({\Lambda},{B})$ given in the subsection \ref{s71setting}. Recall that $\mathcal{A}_{\mathbbl{\Lambda}}(\mathbb{X})$ is the $\mathbb{Q}(v)$-subalgebra of $\hat{\mathcal{T}}_{\mathbbl{\Lambda}}$ generated by the quantum cluster characters $X_{\M}$ for all exceptional objects $\M\in \mathcal{C}_{d}$, and $\mathcal{AH}_{\mathbbl{\Lambda}}(\mathbb{X})$ the $\mathbb{Q}(v)$-subalgebra generated by the quantum cluster characters $X_{\M}$ for all objects $\M\in \mathcal{C}_{d}$. Clearly, $\mathcal{A}_{\mathbbl{\Lambda}}(\mathbb{X})\subseteq \mathcal{AH}_{\mathbbl{\Lambda}}(\mathbb{X})$.

According to \cite[Theorem 4.16]{FuZh2}, we have an algebra embedding $$\varphi'_0: \mathcal{A}_q({\Lambda},B)\rightarrowtail \mathcal{DH}_{\Lambda}^{\rm cl}(\mathcal{A}).$$ Composing the following homomorphisms, we obtain
 \[
 \Gamma:\mathcal{A}_q({\Lambda},B)\xrightarrow{\varphi'_0}\mathcal{DH}_{\Lambda}^{\rm cl}(\mathcal{A})\xrightarrow{\Theta'}\mathcal{DH}_{\mathbbl{\Lambda}}^{\rm cl}(\mathcal{C}_d)\xrightarrow{\xi}\hat{\mathcal{T}}_{\mathbbl{\Lambda}}
 \]
\begin{theorem}
    The homomorphism $\Gamma:\mathcal{A}_q({\Lambda},B)\rightarrow\hat{\mathcal{T}}_{\mathbbl{\Lambda}}$ is injective, $\mathcal{CH}_{\mathbbl{\Lambda}}^{\rm cl}(\mathcal{C}_d)=\mathcal{DH}_{\mathbbl{\Lambda}}^{\rm cl}(\mathcal{C}_d)$ and $\mathcal{A}_{\mathbbl{\Lambda}}(\mathbb{X})=\mathcal{AH}_{\mathbbl{\Lambda}}(\mathbb{X})$.  As a consequence, $\mathcal{A}_q({\Lambda},B)\cong \mathcal{A}_{\mathbbl{\Lambda}}(\mathbb{X})$ as algebras.
\end{theorem}
\begin{proof}
Clearly, the algebra isomorphism $\Theta'$ restricts to an algebra isomorphism from $\mathcal{CH}_{{\Lambda}}^{\rm cl}(\mathcal{A})$ to $\mathcal{CH}_{\mathbbl{\Lambda}}^{\rm cl}(\mathcal{C}_d)$.
By Theorem \ref{xdzhuyao}, we have $\mathcal{CH}_{{\Lambda}}^{\rm cl}(\mathcal{A})=\mathcal{DH}_{\Lambda}^{\rm cl}(\mathcal{A})$.
Thus, using the isomorphism $\Theta'$, we get $\mathcal{CH}_{\mathbbl{\Lambda}}^{\rm cl}(\mathcal{C}_d)=\mathcal{DH}_{\mathbbl{\Lambda}}^{\rm cl}(\mathcal{C}_d)$.
Consequently, using the homomorphism $\xi$, we obtain $\mathcal{A}_{\mathbbl{\Lambda}}(\mathbb{X})=\mathcal{AH}_{\mathbbl{\Lambda}}(\mathbb{X})$.
Let $X_1,\ldots, X_m$ be the initial cluster variables of $\A_q(\Lambda, B)$.
According to \cite[Lemma 3.10]{XY}, $\Gamma(X_1),\ldots, \Gamma(X_m)$ are  algebraically independent.
It follows that $\Gamma$ is injective by Lemma \ref{lem:criterion-injective}. Noting that $\im \varphi'_0=\mathcal{CH}_{\Lambda}^{\rm cl}(\mathcal{A})$,
we obtain $\im \Gamma=\mathcal{A}_{\mathbbl{\Lambda}}(\mathbb{X})$.
Hence, $\mathcal{A}_q({\Lambda},B)\cong \mathcal{A}_{\mathbbl{\Lambda}}(\mathbb{X})$.
\end{proof}

\begin{lemma}\label{lem:criterion-injective}
Let  $\{X_1,\ldots, X_m\}$ be the initial cluster variables of $\A_q(\Lambda,B)$, and let $\mathcal{B}$ be any $\mathbb{Q}(v)$-algebra. For any  $\mathbb{Q}(v)$-linear homomorphism  $f:\A_q(\Lambda,B)\to \mathcal{B}$ of algebras, if the order monomials \[\{f(X_1)^{a_1}\cdots f(X_m)^{a_m}\mid (a_1,\ldots, a_m)\in \mathbb{N}^m\}\] are $\mathbb{Q}(v)$-linearly independent, then $f$ is injective.
\end{lemma}
\begin{proof}
By the Laurent phenomenon, we know that $\A_q(\Lambda,B)\subseteq \bigoplus_{\alpha\in \mathbb{Z}^m}\mathbb{Q}(v)X^{\alpha}$. Let $z\in \Ker f$, we write
\[
z=\sum_{\alpha\in S}c_\alpha X^{\alpha}
\]
for some finite set $S$, where $c_v\in \mathbb{Q}(v)$. Choosing a vector $\beta\in \mathbb{N}^m$ such that $\alpha+\beta\in \mathbb{N}^m$
for all $\alpha\in S$. Thus, we have
\[
X^\beta z=\sum_{\alpha\in S}c_{\alpha}v^{\Lambda(\beta,\alpha)}X^{\alpha+\beta}.
\]
Note that $\beta\in \mathbb{N}^m$ implies that $X^\beta\in \A_q(\Lambda,B)$. By applying $f$, we obtain
\[
0=f(X^\beta)f(z)=\sum_{\alpha\in S}c_\alpha v^{\Lambda(\beta, \alpha)}f(X^{\alpha+\beta}).
\]
By the condition that $\{f(X_1)^{a_1}\cdots f(X_m)^{a_m}\mid (a_1,\ldots, a_m)\in \mathbb{N}^m\}$  are $\mathbb{Q}(v)$-linearly independent,
we conclude that $\{f(X^{\alpha+\beta})\mid \alpha\in S\}$ are $\mathbb{Q}(v)$-linearly independent. It follows that $c_\alpha=0$ for any $\alpha\in S$,
and then $z=0$. Therefore, $f$ is injective.
\end{proof}

\appendix
\section{Composition subalgebras for principal coefficient quivers}
In this section, we generalize Theorem \ref{xdzhuyao} to the setting of principal coefficient quivers.
Let $Q$ be an acyclic valued quiver with vertex set $\{1,\ldots,n\}$. For each vertex $i$ of $Q$, denote by $d_i$ the associated valuation.
Let $\widetilde{Q}$ be the valued quiver obtained from $Q$ by attaching additional vertices $n+1,\ldots, m:=2n$ to $Q$, adding the arrow $n+i\to i$, and setting the valuation of the $(n+i)$-th vertex to be $d_{n+i}=d_i$ for each $1\leq i\leq n$.
In this case, $\widetilde{Q}$ is called a {\em principal coefficient quiver}. Denote by $\A$ and  $\widetilde{\A}$ the categories of finite-dimensional representations of $Q$  and $\widetilde{Q}$ over $\mathbb{F}_q$, respectively.  We may identify $\mathcal{A}$ with the full subcategory of $\widetilde{\mathcal{A}}$ consisting of representations with supports on $Q$. Denote by $\mathcal{P}_{\widetilde{\A}}$ and $\mathcal{I}_{\widetilde{\A}}$ the full
subcategories of $\widetilde{\A}$ consisting of all projective and injective
representations, respectively.
Applying the construction of Section \ref{ss:hall-algebra-acyclic-quiver}, we obtain the matrices  $R(\widetilde{Q})$, $R'(\widetilde{Q})$, $E(\widetilde{Q})$, $E'(\widetilde{Q})$, $B(\widetilde{Q})$ and $\Lambda:=\Lambda(\widetilde{Q})=(\lambda_{ij})$ for $\widetilde{Q}$ such that \begin{equation*}\Lambda B(\widetilde{Q})=-\operatorname{diag}\{d_1,\cdots, d_m\}.\end{equation*} Let $\widetilde{B}$ be the left $m\times n$ submatrix of $B(\widetilde{Q})$. Thus, we have the specialized quantum cluster algebra $\A_q(\Lambda, \widetilde{B})$ and the Hall algebra
$\mathcal{DH}_{\Lambda}^{\rm cl}(\widetilde{\A})$.

Let $\mathfrak{A}_0$ be a $\mathbb{Q}(v)$-algebra associated with $(\Lambda,\widetilde{Q})$. Assume that there exist elements $x_1,\ldots, x_m, y_1,\ldots, y_n$ in $\mathfrak{A}_0$ such that the following conditions hold:
\begin{flalign}
&x_kx_\ell=q^{\lambda_{k\ell}}x_\ell x_k,~1\leq k,\ell\leq m;\label{diyigx-extend}\\
&y_kx_k=v^{c_k}\prod\limits_{l=1}^mx_\ell^{r_{\ell k}}+v^{c'_k}\prod\limits_{\ell=1}^mx_\ell^{r'_{\ell k}},~1\leq k\leq n~\text{and}~c_k,c'_k\in\mathbb{Z}\label{diergx-extend},
\end{flalign}
where $r_{\ell k}$ and $r'_{\ell k}$ are given in \eqref{rijdy} and \eqref{drijdy} for $\widetilde{Q}$, respectively.
\begin{lemma}\label{lemmaxy2} Let $W$ be a left $\mathfrak{A}_0$-module and $w\in W$. If there exists adjacent vertices $i,j$ of ${Q}$ such that
$x_i. w=x_j. w=0$, then $w = 0$.
\end{lemma}
\begin{proof}
For any nonzero element $\alpha\in W$, define
$$S_\alpha=\{q^c(x_1^{a_1} \cdots x_n^{a_n} ).\alpha~|~c\in \mathbb{Z}, a_1,\ldots,a_n\in\mathbb{N}\}~~\text{and}~~
N(\alpha) := \{ i ~|~1\leq i\leq n~\text{and}~ x_i .\alpha = 0\}.$$
Suppose $w \neq 0$.
Choose a nonzero $w_0\in S_w$ such that $|N(w_0)|$ is maximal among the numbers $|N(s)|$ for all nonzero $s\in S_w$. Using similar arguments for proving the claim in Lemma \ref{lemmaxy}, we claim that
there is not a nonzero monomial $f$ of the variables $x_i$ with $1\leq i\leq n$ and $i \notin N(w_0)$ such that $f$ annihilates $w_0$.

Denote by $Q[N(w_0)]$ the full sub-quiver of $Q$ corresponding to the vertices in $N(w_0)$. Similar to Lemma \ref{lemmaxy}, we take a sink vertex $k\in N(w_0)$ of a connected component of the quiver $Q[N(w_0)]$, which satisfies that there is not an arrow $k\longrightarrow \ell$ for any $\ell\in N(w_0)$. Then we get $\prod\limits_{\ell=1}^mx_\ell^{r_{\ell k}}.w_0 = 0.$
According to the assumption of the orientation of $\widetilde{Q}$, there is not an arrow $k\longrightarrow \ell$ for any $\ell>n$. Thus, we get $\prod\limits_{\ell=1}^nx_\ell^{r_{\ell k}}.w_0 = 0.$
Note that if $\prod\limits_{\ell=1}^nx_\ell^{r_{\ell k}}$ is a non-constant monomial, then its all nontrivial univariate factors can only be $x_l$ with $l \notin N(w_0)$, this contradicts the claim above; if there is no an arrow $k\longrightarrow \ell$ for any $1\leq \ell\leq n$, then $\prod\limits_{\ell=1}^nx_\ell^{r_{\ell k}}.w_0=0$ is just $w_0=0$, this is also a contradiction.
Therefore, we conclude  $w=0$.
\end{proof}
\begin{remark}\label{rmk35}
For Lemma \ref{lemmaxy2}, if we assume that the variables $x_{n+1},\ldots,x_m$ are invertible in $\mathfrak{A}_0$, then we do not need to assume that the acyclic quiver $\widetilde{Q}$ is a principal coefficient quiver. Because for the equation $\prod\limits_{i=1}^mx_i^{r_{ik}}.w_0 = 0$ in the proof of Lemma \ref{lemmaxy2},
by the invertible property of the variables $x_{n+1},\ldots,x_m$, we also have $\prod\limits_{\ell=1}^nx_\ell^{r_{\ell k}}.w_0 = 0$. Thus, the proof of Lemma \ref{lemmaxy2} still holds.
\end{remark}
Let $\mathcal {D}\mathcal {H}_\Lambda^{\rm {\tilde{c}l}}({\A})$ be the subspace of $\mathcal {D}\mathcal {H}_\Lambda^{{\rm cl}}(\widetilde{\A})$ spanned by the elements $u_{I[-1]\oplus M\oplus P[1]}$ with $M\in\A$, $I\in\mathcal{I}_{\widetilde{\A}}$ and $P\in\mathcal{P}_{\widetilde{\A}}$. It is easy to see that $\mathcal {D}\mathcal {H}_\Lambda^{\rm {\tilde{c}l}}({\A})$ is a subalgebra of $\mathcal {D}\mathcal {H}_\Lambda^{\rm {cl}}(\widetilde{\A})$.
Let $\mathcal {C}\mathcal {H}_\Lambda^{\rm {\tilde{c}l}}({\A})$ be the subalgebra of $\mathcal {D}\mathcal {H}_\Lambda^{\rm \tilde{c}l}({\A})$ generated by the elements $u_{I_i[-1]}$ and $u_{S_j}$, where $1\leq i\leq m$ and $1\leq j\leq n$, called the {\em composition subalgebra} of $\mathcal {D}\mathcal {H}_\Lambda^{\rm \tilde{c}l}({\A})$.
It is well-known that $u_M\in\mathcal {C}\mathcal {H}_\Lambda^{\rm {\tilde{c}l}}({\A})$ for any rigid $M\in\A$ (cf. \cite[Theorem 2]{ZhangP}). That is, the composition subalgebra $\mathcal {C}\mathcal {H}_\Lambda^{\rm {\tilde{c}l}}({\A})$ is generated by the elements $u_M$ and $u_{I[-1]}$, where $M\in \A$ is indecomposable and rigid, and $I\in \mathcal{I}_{\widetilde{\A}}$ is indecomposable.

\begin{theorem}\label{xdzhuyao2}
It holds that
$\mathcal {D}\mathcal {H}_\Lambda^{\rm {\tilde{c}l}}({\A})=\mathcal {C}\mathcal {H}_\Lambda^{\rm {\tilde{c}l}}({\A}).$
\end{theorem}
\begin{proof}
It is proved by Lemma \ref{lemmaxy2} and similar arguments to those used in proving Theorem \ref{xdzhuyao}.
\end{proof}
Define $\mathcal{A}\mathcal{H}_\Lambda(Q)$ to be the subalgebra of $\mathcal{T}_\Lambda$ generated by the quantum cluster characters $X_M, X_{I[-1]}$ for all $M\in\A, I\in\mathcal{I}_{\widetilde{\A}}$.
\begin{corollary}\label{fatl}
The Hall algebra $\mathcal {D}\mathcal {H}_\Lambda^{\rm {\tilde{c}l}}({\A})$ is isomorphic to the specialized quantum cluster algebra $\A_q(\Lambda,\widetilde{B})$ and $\A_q(\Lambda,\widetilde{B}) = \mathcal{A}\mathcal{H}_\Lambda(Q)$.
\end{corollary}
\begin{proof}
The isomorphism is a direct consequence of \cite[Theorem 4.16]{FuZh2} and Theorem \ref{xdzhuyao2}, and the identity follows from \cite[Proposition 4.2]{FuZh2} and Theorem \ref{xdzhuyao2}.
\end{proof}
\begin{remark}\label{rem:invertible-coefficients}
If we consider the quantum cluster algebras with invertible frozen variables, then for any acyclic quiver $\widetilde{Q}$, by Remark \ref{rmk35}, we can also obtain that the subalgebra of $\mathcal{T}_\Lambda$ generated by the quantum cluster characters $X_M, X_{I[-1]}$ for all $M\in\A, I\in\mathcal{I}_{\widetilde{\A}}$ equals to the specialized quantum cluster algebra.
\end{remark}

\section{Reductions of the proof of the homomorphism $\theta'$}
In this section, we give the following lemma for reductions of the proof of the homomorphism $\theta'$.
\begin{lemma}\label{lem:criterion-algebra-homomorphism}
Let $A$ and $B$ be unital associative algebras over a field $\mathbb{F}$,
and let $A_1,\ldots,A_n$ be unital subalgebras of $A$.
Assume that the following conditions hold:
\begin{itemize}
    \item[(a)] The multiplication map
    \[
        A_1\otimes_\mathbb{F}\cdots\otimes_\mathbb{F} A_n
        \longrightarrow A
    \]
    is an isomorphism of $\mathbb{F}$-linear spaces.

    \item[(b)] For any $1\leq i<j\leq n$, we have
    \[
        A_jA_i\subseteq A_iA_{i+1}\cdots A_j,
    \]
    where $A_iA_{i+1}\cdots A_j$ denotes the $\mathbb{F}$-subspace
    of $A$ spanned by all products $a_i a_{i+1}\cdots a_j$
    with $a_k\in A_k$ for $i\leq k\leq j$.
\end{itemize}
Let $f:A\to B$ be an $\mathbb{F}$-linear map satisfying the following
conditions:
\begin{itemize}
    \item[(i)] For each $1\leq i\leq n$, the restriction
    $f|_{A_i}$ is a homomorphism of unital algebras.

    \item[(ii)] For any $a_i\in A_i$, $1\leq i\leq n$, we have
    \[
        f(a_1\cdots a_n)=f(a_1)\cdots f(a_n).
    \]

    \item[(iii)] For any $1\leq i<j\leq n$ and any
    $a_i\in A_i$, $a_j\in A_j$, we have
    \[
        f(a_ja_i)=f(a_j)f(a_i).
    \]
\end{itemize}
Then $f$ is an algebra homomorphism.
\end{lemma}

\begin{proof}
For any $1\leq i\leq j\leq n$, set
\[
    A_{[i,j]}:=A_iA_{i+1}\cdots A_j
\]
and $A_{[i,i-1]}:=\mathbb{F}1_A$.
It follows from the condition~(ii) and the linearity of $f$ that
\begin{equation}\label{eq:ordered-product}
    f(xy)=f(x)f(y)
\end{equation}
for any $x\in A_{[i,k]}$ and $y\in A_{[k+1,j]}$,
where $i\leq k<j$.

\noindent{\bf Claim :} For any $1\leq i\leq j\leq n$, $A_{[i,j]}$ is a subalgebra of $A$ and the restriction
$f|_{A_{[i,j]}}$ is an algebra homomorphism.
We shall prove the claim by induction on $j-i$.

For $i=j$, it follows immediately from the condition~(i).
For $i<j$, suppose that the assertion in the claim holds for all
intervals of length strictly smaller than $j-i$.

We first show that $A_{[i,j]}$ is a subalgebra of $A$.
By the condition~(b) and the induction hypothesis, we have
\begin{align*}
    A_jA_{[i,j-1]}
    = A_jA_iA_{[i+1,j-1]}
    \subseteq A_iA_{[i+1,j]}A_{[i+1,j-1]}
    \subseteq A_iA_{[i+1,j]}
    = A_{[i,j]}.
\end{align*}
Here the second inclusion follows from the induction hypothesis that
$A_{[i+1,j]}$ is a subalgebra and
$A_{[i+1,j-1]}\subseteq A_{[i+1,j]}$.
Consequently, we obtain
\begin{align*}
    A_{[i,j]}A_{[i,j]}
    = A_{[i,j-1]}A_jA_{[i,j-1]}A_j
    &\subseteq A_{[i,j-1]}A_{[i,j]}A_j\\
    &= A_{[i,j-1]}A_{[i,j-1]}A_jA_j\\
    &\subseteq A_{[i,j-1]}A_j\\
    &= A_{[i,j]},
\end{align*}
where the last inclusion follows from the induction
hypothesis and the fact that $A_j$ is a subalgebra.
Thus, $A_{[i,j]}$ is a subalgebra of $A$.

In what follows, for proving the restriction
$f|_{A_{[i,j]}}$ is an algebra homomorphism, we first show that
\begin{equation}\label{eq:reverse-product}
    f(ab)=f(a)f(b)
\end{equation}
for any $a\in A_j$ and $b\in A_{[i,j-1]}$.
In fact, if $j=i+1$, this follows from the condition (iii); if $j>i+1$, by the linearity of $f$, it suffices to assume that
$b=b_i b_{i+1}\cdots b_{j-1},$
where $b_k\in A_k$ for $i\leq k\leq j-1$.
Set $b'=b_{i+1}\cdots b_{j-1}$.
By the condition~(b), we can write
$ab_i=\sum_t c_{i,t}c_{i+1,t}\cdots c_{j,t},$
where $c_{k,t}\in A_k$ for $i\leq k\leq j$.
For each $t$, set
$d_t=c_{i+1,t}\cdots c_{j,t}.$
Note that both $d_t$ and $b'$ belong to the subalgebra
$A_{[i+1,j]}$.
By the induction hypothesis, the restriction
$f|_{A_{[i+1,j]}}$ is an algebra homomorphism.
Thus, $f(d_tb')=f(d_t)f(b').$
Then by \eqref{eq:ordered-product}, we get
\begin{align*}
    f(ab)
    = \sum_t f(c_{i,t}d_tb')
    &= \sum_t f(c_{i,t})f(d_tb')\\
    &= \sum_t f(c_{i,t})f(d_t)f(b')\\
    &= \sum_t f(c_{i,t}d_t)f(b')\\
    &= f(ab_i)f(b').
\end{align*}
Using the condition~(iii), we obtain
\begin{align*}
    f(ab)= f(a)f(b_i)f(b')
    = f(a)f(b).
\end{align*}

Now, we use \eqref{eq:reverse-product} to show that $f|_{A_{[i,j]}}$ is an algebra
homomorphism.
Set
\[
    C=A_{[i,j-1]},\qquad D=A_j.
\]
By the induction hypothesis, both $f|_C$ and $f|_D$
are algebra homomorphisms.
Moreover, by \eqref{eq:ordered-product} and
\eqref{eq:reverse-product}, we have
\[
    f(cd)=f(c)f(d),\qquad
    f(dc)=f(d)f(c)
\]
for any $c\in C$ and $d\in D$.

Since $A_{[i,j]}=CD$ is a subalgebra of $A$, for any
$c,c'\in C$ and $d,d'\in D$, we can write
\[
    dc'=\sum_t u_tv_t,
    \qquad u_t\in C,\quad v_t\in D.
\]
It follows that
\begin{align*}
    f((cd)(c'd'))
    &= \sum_t f(cu_tv_td')\\
    &= \sum_t f(cu_t)f(v_td')\\
    &= \sum_t f(c)f(u_t)f(v_t)f(d')\\
    &= f(c)\left(\sum_t f(u_tv_t)\right)f(d')\\
    &= f(c)f(dc')f(d')\\
    &= f(c)f(d)f(c')f(d')\\
    &= f(cd)f(c'd').
\end{align*}
Since the products $cd$ with $c\in C$ and $d\in D$
span $A_{[i,j]}$, the linearity of $f$ implies that
$f|_{A_{[i,j]}}$ is an algebra homomorphism.
Hence, we finish the proof of the claim.

Since the condition~(a) implies that $A=A_{[1,n]}$, by the claim,
we conclude that $f$ is an algebra homomorphism. Therefore, we complete the proof.
\end{proof}

\section{Reductions of the proof of the homomorphism $\Theta'$}
In this section, let us give an equivalent characterization of the ideal $\mathfrak{J}$.
Recall that $\mathfrak{J}$ is the two-sided ideal of the Hall algebra $\mathcal {D}\mathcal {H}_\Lambda^{{\rm cl}_1}({\A})$ generated by the elements
\[\{r(M,N):=u_{M\oplus N}-s(M,N)~|~M,N\in{\A}\},\]
where $$s(M,N):=\sum\limits_{\begin{smallmatrix}[D],[A],[I]\end{smallmatrix}}v^{\Lambda(({\bf m}+{\bf n})^*,{\bf a}^*)+\lr{{\bf m}-{\bf a},{\bf n}}}|_D\Hom_{\A}(N,\tau M)_{\tau A\oplus I}|u_{A}\star u_{D\oplus I[-1]}$$
satisfies that each $A$ has the same maximal projective direct summand as $M$ and $I\in\I_{\A}$.

Let $\mathfrak{J}'$ be the two-sided ideal of the Hall algebra $\mathcal {D}\mathcal {H}_\Lambda^{{\rm cl}_1}({\A})$ generated by the elements $$r(M_\epsilon,N_\eta),\quad\text{for~any}~M_\epsilon\in\A_\epsilon, N_\eta\in\A_\eta,~\text{where}~\epsilon,\eta\in\{+,-\}.$$
Define \begin{equation*}\mathscr{D}\mathscr{H}_\Lambda^{{\rm cl}}(\A):=\mathcal {D}\mathcal {H}_\Lambda^{{\rm cl}_1}({\A})/{\mathfrak{J}'}.\end{equation*}

Let $\mathscr{H}$ be the subalgebra of the $\Lambda$-twisted derived Hall algebra $\mathcal {D}\mathcal {H}_\Lambda(\A)$ spanned by the elements $u_{M\oplus N[-1]}$ for all $M,N\in\A$. Set $$\mathscr{H}_+={\rm span}\{u_M~|~M\in\A\}~~\text{and}~~\mathscr{H}_-={\rm span}\{u_{N[-1}]~|~N\in\A\}.$$
Clearly, $\mathscr{H}_+$ and $\mathscr{H}_-$ are also subalgebras. Noting that $$u_{M\oplus N[-1]}=v^{-\Lambda({\bf m}^\ast,{\bf n}^\ast)}u_{N[-1]}\star u_M$$ for any $M,N\in\A$, we conclude that the multiplication induces the isomorphism of linear spaces
$\mathscr{H}_-\otimes \mathscr{H}_+\cong\mathscr{H}.$

Composing the natural embedding  $\mathscr{H}_+\hookrightarrow\mathcal {D}\mathcal {H}_\Lambda^{ec}(\A)$ with the natural epimorphism $\mathcal {D}\mathcal {H}_\Lambda^{ec}(\A)\rightarrow\mathscr{D}\mathscr{H}_\Lambda^{{\rm cl}}(\A)$, we get an algebra homomorphism $$\alpha:\mathscr{H}_+\longrightarrow\mathscr{D}\mathscr{H}_\Lambda^{{\rm cl}}(\A)$$ such that $\alpha(u_M)=u_M$ for any $M\in\A$.
Similarly, noting that the triangle equivalence $\bar{\tau}^{-1}[1]$ induces an algebra automorphism of $\mathcal {D}\mathcal {H}_\Lambda(\A)$ and considering the restriction of this automorphism, we obtain an algebra homomorphism $$\beta:\mathscr{H}_-\longrightarrow\mathscr{D}\mathscr{H}_\Lambda^{{\rm cl}}(\A)$$ such that $\beta(u_{N[-1]})=u_{\bar{\tau}^{-1}N}$ for any $N\in\A$.
In particular, for any $I\in\I_{\A}$, set $P=\nu^{-1}I$, then we have $\beta(u_{I[-1]})=u_{\bar{\tau}^{-1}I}=u_{P[1]}=u_{I[-1]}$ in $\mathscr{D}\mathscr{H}_\Lambda^{{\rm cl}}(\A)$.

Let us define the $\mathbb{Q}(v)$-linear map $$\mathscr{L}:\mathscr{H}\longrightarrow\mathscr{D}\mathscr{H}_\Lambda^{{\rm cl}}(\A)$$
such that $\mathscr{L}(y\star x)=\beta(y)\star\alpha(x)$ for any $x\in\mathscr{H}_+$ and $y\in\mathscr{H}_-$.
\begin{lemma}\label{ylA.1}
For any $x\in\mathscr{H}_+$, $y\in\mathscr{H}_-$ and $z\in\mathscr{H}$, in $\mathscr{D}\mathscr{H}_\Lambda^{{\rm cl}}(\A)$ we have
$$\mathscr{L}(y\star z\star x)=\beta(y)\star\mathscr{L}(z)\star\alpha(x).$$
\end{lemma}
\begin{proof}
Write $z=\sum_ic_iy_i\star x_i$, where each $c_i\in\mathbb{Q}(v)$, $x_i\in\mathscr{H}_+$ and $y_i\in\mathscr{H}_-$. Then
\begin{flalign*}
\mathscr{L}(y\star z\star x)&=\sum_ic_i\mathscr{L}(y\star y_i\star x_i\star x)\\&=\sum_ic_i\beta(y\star y_i)\star\alpha( x_i\star x)\\
&=\beta(y)\star(\sum_ic_i\beta(y_i)\star\alpha( x_i))\star \alpha(x)\\
&=\beta(y)\star\mathscr{L}(z)\star\alpha(x).
\end{flalign*}
\end{proof}
\begin{lemma}\label{ylA.2}
Let $M,N\in\A$. Assume that $M$ has no nonzero projective direct summands. Then in $\mathscr{D}\mathscr{H}_\Lambda^{{\rm cl}}(\A)$ we have
$$s(M,N)=v^{\Lambda({\bf m}^\ast,{\bf n}^\ast)}\mathscr{L}(u_N\star u_{\tau M[-1]}).$$
\end{lemma}
\begin{proof}
Note that in $\mathscr{H}$ we have
\begin{flalign}\label{A.1}
u_N\star u_{\tau M[-1]}=v^{-\Lambda({\bf n}^\ast,(\tau {\bf m})^\ast)-2\lr{{\bf n},{\tau {\bf m}}}}\sum\limits_{[D],[L]}v^{\Lambda({\bf l}^\ast,{\bf d}^\ast)}|_D\Hom_{\A}(N,\tau M)_L|u_{L[-1]}\star u_{D}.
\end{flalign}
Writing each $L=\tau A\oplus I$ in \eqref{A.1} for some $A\in\A$ without nonzero projective direct summands and $I\in\I_{\A}$, we get
\begin{flalign}\label{A.2}
u_N\star u_{\tau M[-1]}=\sum\limits_{[D],[A],[I]}v^{a_0}|_D\Hom_{\A}(N,\tau M)_{\tau A\oplus I}|u_{(\tau A\oplus I)[-1]}\star u_D,
\end{flalign}
where $a_0=\Lambda({^\ast{\bf n}},{\bf m}^\ast)+2\lr{{\bf m},{{\bf n}}}-\Lambda({\bf a}^\ast,{^\ast{\bf d}})+\Lambda({{\bf i}^\ast},{{\bf d}^\ast})$.

In \eqref{A.2}, set $P=\nu^{-1}I$, we have
\begin{flalign*}
\mathscr{L}(u_{(\tau A\oplus I)[-1]}\star u_D)&=\beta(u_{(\tau A\oplus I)[-1]})\star\alpha(u_D)\\
&=u_{A\oplus P[1]}\star u_D\\
&=v^{\Lambda({\bf a}^\ast,{\bf p}^\ast)}u_A\star u_{P[1]}\star u_D.
\end{flalign*}
Since $u_{P[1]}=u_{I[-1]}$ in $\mathscr{D}\mathscr{H}_\Lambda^{{\rm cl}}(\A)$, we get
$$\mathscr{L}(u_{(\tau A\oplus I)[-1]}\star u_D)=v^{\Lambda({\bf a}^\ast,{\bf p}^\ast)}u_A\star u_{I[-1]}\star u_D=v^{\Lambda({\bf a}^\ast,{^\ast{\bf i}})-\Lambda({\bf i}^\ast,{\bf d}^\ast)}u_A\star u_{D\oplus I[-1]}.$$
Hence, we obtain
\begin{flalign*}\mathscr{L}(u_N\star u_{\tau M[-1]})=\sum\limits_{[D],[A],[I]}v^{a_1}|_D\Hom_{\A}(N,\tau M)_{\tau A\oplus I}|u_A\star u_{D\oplus I[-1]},
\end{flalign*}
where $a_1=\Lambda({^\ast{\bf n}},{\bf m}^\ast)+2\lr{{\bf m},{{\bf n}}}-\Lambda({\bf a}^\ast,{^\ast{\bf d}})+\Lambda({\bf a}^\ast,{^\ast{\bf i}}).$

By ${\bf d}-{\bf i}={\bf n}+\tau{\bf a}-\tau{\bf m}$, we get $a_1=\Lambda(({\bf m}+{\bf n})^*,{\bf a}^*)+\lr{{\bf m}-{\bf a},{\bf n}}-\Lambda({\bf m}^\ast,{\bf n}^\ast).$
Thus, $$\mathscr{L}(u_N\star u_{\tau M[-1]})=v^{-\Lambda({\bf m}^\ast,{\bf n}^\ast)}s(M,N).$$
Therefore, we finish the proof.
\end{proof}

\begin{lemma}\label{ylA.3}
Let $M\in\A_+$ and $N\in\A_-$. Then in $\mathscr{D}\mathscr{H}_\Lambda^{{\rm cl}}(\A)$ we have
$$\mathscr{L}(u_M\star u_{N[-1]})=u_M\star\beta(u_{N[-1]}).$$
\end{lemma}
\begin{proof}
(i)~Suppose that $N$ has no nonzero injective direct summands. Set $B=\tau^{-1}N$, and then $B\in\A_-$. Thus, we have $\mathscr{L}(u_M\star u_{N[-1]})=\mathscr{L}(u_M\star u_{\tau B[-1]})$. By Lemma \ref{ylA.2}, we get
$\mathscr{L}(u_M\star u_{N[-1]})=v^{-\Lambda({\bf b}^\ast,{\bf m}^\ast)}s(B,M).$
Using the ideal relation of type $(-,+)$ in $\mathscr{D}\mathscr{H}_\Lambda^{{\rm cl}}(\A)$, we get $s(B,M)=u_{B\oplus M}$.

On the other hand, since $\Ext_{\A}^1(M,B)=0$, we have $u_{B\oplus M}=v^{-\Lambda({\bf m}^\ast,{\bf b}^\ast)}u_M\star u_B$.
Thus, we obtain $\mathscr{L}(u_M\star u_{N[-1]})=u_M\star u_B=u_M\star\beta(u_{N[-1]})$.

(ii)~Suppose that $N=I$ for some $I\in\I_{\A}$. By \eqref{lgx6}, we have
\begin{flalign*}u_{M}\star u_{I[-1]}=q^{-\frac{1}{2}\Lambda({\bf m}^\ast,{\bf i}^\ast)-\lr{{\bf m},{\bf i}}}
\sum\limits_{[G],[I']}v^{\Lambda({{\bf i}'}^\ast,{\bf g}^\ast)}|{}_{G}\Hom_{\A}(M,I)_{I'}|u_{I'[-1]}\star u_{G},\end{flalign*}
where each $G\in\A_+$ and $I'\in\I_{\A}$. According to the definition of the linear map $\mathscr{L}$, we have
\begin{flalign*}\mathscr{L}(u_{M}\star u_{I[-1]})&=q^{-\frac{1}{2}\Lambda({\bf m}^\ast,{\bf i}^\ast)-\lr{{\bf m},{\bf i}}}
\sum\limits_{[G],[I']}v^{\Lambda({{\bf i}'}^\ast,{\bf g}^\ast)}|{}_{G}\Hom_{\A}(M,I)_{I'}|\beta(u_{I'[-1]})\star \alpha(u_{G})\\&
=q^{-\frac{1}{2}\Lambda({\bf m}^\ast,{\bf i}^\ast)-\lr{{\bf m},{\bf i}}}
\sum\limits_{[G],[I']}v^{\Lambda({{\bf i}'}^\ast,{\bf g}^\ast)}|{}_{G}\Hom_{\A}(M,I)_{I'}|u_{I'[-1]}\star u_{G}\\
&=u_{M}\star u_{I[-1]}\\
&=u_{M}\star \beta(u_{I[-1]}).\end{flalign*}

(iii)~Suppose that $N=N'\oplus I$ for some $N'\in\A_-$ without nonzero injective direct summands and $I\in\I_{\A}$. Then
$u_{N[-1]}=v^{-\Lambda({{\bf n}'}^\ast,{\bf i}^\ast)}u_{N'[-1]}\star u_{I[-1]}.$
Note that in $\mathscr{H}$ we have
\begin{flalign*}u_{M}\star u_{N'[-1]}=q^{-\frac{1}{2}\Lambda({\bf m}^\ast,{{\bf n}'}^\ast)-\lr{{\bf m},{\bf n}'}}
\sum\limits_{[G],[K]}v^{\Lambda({{\bf k}}^\ast,{\bf g}^\ast)}|{}_{G}\Hom_{\A}(M,N')_{K}|u_{K[-1]}\star u_{G},\end{flalign*}
where each $G\in\A_+$ and $K\in\A_-$. Then we obtain
\begin{flalign*}u_{M}\star u_{N[-1]}=v^{t_0}
\sum\limits_{[G],[K]}v^{\Lambda({{\bf k}}^\ast,{\bf g}^\ast)}|{}_{G}\Hom_{\A}(M,N')_{K}|u_{K[-1]}\star u_{G}\star u_{I[-1]},\end{flalign*}
where $t_0=-\Lambda({\bf m}^\ast,{{\bf n}'}^\ast)-2\lr{{\bf m},{\bf n}'}-\Lambda({{\bf n}'}^\ast,{\bf i}^\ast)$. Using Lemma \ref{ylA.1}, we get
\begin{flalign*}\mathscr{L}(u_{M}\star u_{N[-1]})=v^{t_0}
\sum\limits_{[G],[K]}v^{\Lambda({{\bf k}}^\ast,{\bf g}^\ast)}|{}_{G}\Hom_{\A}(M,N')_{K}|\beta(u_{K[-1]})\star \mathscr{L}(u_{G}\star u_{I[-1]}).\end{flalign*}
Then according to (ii), we conclude that
\begin{flalign*}\mathscr{L}(u_{M}\star u_{N[-1]})&=v^{t_0}
\sum\limits_{[G],[K]}v^{\Lambda({{\bf k}}^\ast,{\bf g}^\ast)}|{}_{G}\Hom_{\A}(M,N')_{K}|\beta(u_{K[-1]})\star u_{G}\star \beta(u_{I[-1]})\\
&=v^{-\Lambda({{\bf n}'}^\ast,{\bf i}^\ast)}\mathscr{L}(u_{M}\star u_{N'[-1]})\star \beta(u_{I[-1]}).\end{flalign*}
According to (i), we have $\mathscr{L}(u_{M}\star u_{N'[-1]})=u_{M}\star\beta(u_{N'[-1]}).$ Thus, we obtain
\begin{flalign*}\mathscr{L}(u_{M}\star u_{N[-1]})&=v^{-\Lambda({{\bf n}'}^\ast,{\bf i}^\ast)}u_{M}\star\beta(u_{N'[-1]})\star \beta(u_{I[-1]})\\
&=v^{-\Lambda({{\bf n}'}^\ast,{\bf i}^\ast)}u_{M}\star\beta(u_{N'[-1]}\star u_{I[-1]})\\
&=u_{M}\star\beta(u_{N[-1]}).\end{flalign*}
Therefore, we complete the proof.
\end{proof}

\begin{lemma}\label{ylA.4}
For any $z_1=u_{N[-1]}\star u_{M}$ and $z_2=u_{N'[-1]}\star u_{M'}$ in $\mathscr{H}$, if $M\in\A_+$ and $N'\in\A_-$, then $\mathscr{L}(z_1\star z_2)=\mathscr{L}(z_1)\star\mathscr{L}(z_2)$.
\end{lemma}
\begin{proof}
By Lemma \ref{ylA.1}, we have
\begin{flalign*}\mathscr{L}(z_1\star z_2)&=\mathscr{L}(u_{N[-1]}\star u_{M}\star u_{N'[-1]}\star u_{M'})\\&=\beta(u_{N[-1]})\star\mathscr{L}(u_{M}\star u_{N'[-1]})\star\alpha(u_{M'}).\end{flalign*}
Using Lemma \ref{ylA.3}, we get \begin{flalign*}\mathscr{L}(z_1\star z_2)&=\beta(u_{N[-1]})\star \alpha(u_{M})\star \beta(u_{N'[-1]})\star\alpha(u_{M'})\\&=\mathscr{L}(z_1)\star\mathscr{L}(z_2).\end{flalign*}
Hence, we finish the proof.
\end{proof}
\begin{lemma}\label{lem:homomorphism+-}
    Let $M,M',N,N'\in \A$ with $N\in \A_+$ and $M'\in \A_-$. Set $z_1=u_N\star u_{M[-1]}, z_2=u_{N'}\star u_{M'[-1]}\in \mathscr{H}$. Then $\mathscr{L}(z_1\star z_2)=\mathscr{L}(z_1)\star \mathscr{L}(z_2)$.
\end{lemma}
\begin{proof}
    In $\mathscr{H}$, we have
    \begin{align*}
        u_N\star u_{M[-1]}&=\sum_{X,Y}v^{-\Lambda(\mathbf{n}^\ast,\mathbf{m}^\ast)-2\lr{\mathbf{n},\mathbf{m}}+\Lambda(\mathbf{y},\mathbf{x})}|_X\Hom_{\A}(N,M)_Y|u_{Y[-1]}\star u_X\\
        &:=\sum_{X,Y}b_{X,Y}u_{Y[-1]}\star u_X,\\
        u_{N'}\star u_{M'[-1]}&=\sum_{X',Y'}v^{-\Lambda(\mathbf{n'}^\ast,\mathbf{m'}^\ast)-2\lr{\mathbf{n'},\mathbf{m'}}+\Lambda(\mathbf{y'},\mathbf{x'})}|_{X'}\Hom_{\A}(N',M')_{Y'}|u_{Y'[-1]}\star u_{X'}\\
        &:=\sum_{X',Y'}c_{X',Y'}u_{Y'[-1]}\star u_{X'}.
    \end{align*}
    Since $N\in \A_+$ and $M'\in \A_-$, $X\in \A_+$ and $Y'\in \A_-$. It follows that
    \begin{align*}
        \mathscr{L}(z_1\star z_2)&=\sum_{X,Y,X',Y'}b_{X,Y}c_{X',Y'}\mathscr{L}(u_{Y[-1]}\star u_X\star u_{Y'[-1]}\star u_{X'})\\
        &=\sum_{X,Y,X',Y'}b_{X,Y}c_{X',Y'}\mathscr{L}(u_{Y[-1]}\star u_X)\star \mathscr{L}(u_{Y'[-1]}\star u_{X'})\\
        &=\mathscr{L}(z_1)\star \mathscr{L}(z_2).
    \end{align*}
    Therefore, we complete the proof.
\end{proof}

\begin{lemma}\label{ylA.5}
For any $M,N\in\A$, in $\mathscr{D}\mathscr{H}_\Lambda^{{\rm cl}}(\A)$ we have
$$s(M,N)=v^{-\Lambda({\bf m}_+^\ast+{\bf n}_+^\ast,{\bf m}_-^\ast+{\bf n}_-^\ast)}s(M_+,N_+)\star s(M_-,N_-),$$
where $M_+,N_+\in\A_+$ and $M_-,N_-\in\A_-$ satisfy that $M_+\oplus M_-=M$ and $N_+\oplus N_-=N$.
\end{lemma}
\begin{proof}
(i)~Suppose that $M$ has no nonzero projective direct summands. Write $M=M_+\oplus M_-$ and $N=N_+\oplus N_-$ for some $M_+,N_+\in\A_+$ and $M_-,N_-\in\A_-$.
Noting that $\Ext_{\A}^1(M_+,M_-)=0$, we have $u_M=v^{-\Lambda({\bf m}_+^\ast,{\bf m}_-^\ast)}u_{M_+}\star u_{M_-}$.
It follows that $u_{\tau M[-1]}=v^{-\Lambda({\bf m}_+^\ast,{\bf m}_-^\ast)}u_{\tau M_+[-1]}\star u_{\tau M_-[-1]}$, since $\bar{\tau}[-1]$ induces
an algebra automorphism of $\mathcal {D}\mathcal {H}_{\Lambda}({\A})$. Similarly, we have $u_N=v^{-\Lambda({\bf n}_+^\ast,{\bf n}_-^\ast)}u_{N_+}\star u_{N_-}$. Thus, in $\mathscr{H}$ we have
\begin{flalign*}
u_N\star u_{\tau M[-1]}=v^{-\Lambda({\bf m}_+^\ast,{\bf m}_-^\ast)-\Lambda({\bf n}_+^\ast,{\bf n}_-^\ast)}u_{N_+}\star u_{N_-}\star u_{\tau M_+[-1]}\star u_{\tau M_-[-1]}.
\end{flalign*}
Since $\Hom_{\A}(N_-,\tau M_+)=0$, we get \begin{flalign*}u_{N_-}\star u_{\tau M_+[-1]}&=v^{-\Lambda({\bf n}_-^\ast,(\tau{\bf m}_+)^\ast)-2\lr{{\bf n}_{\color{red}-},{\tau{\bf m}_+}}}u_{N_-\oplus\tau M_+[-1]}\\
&=v^{\Lambda({^\ast{\bf n}_-},{\bf m}_+^\ast)+2\lr{{\bf m}_+,{{\bf n}_{\color{red}-}}}}u_{N_-\oplus\tau M_+[-1]}.\end{flalign*}
While $u_{\tau M_+[-1]}\star u_{N_-}=v^{-\Lambda((\tau{\bf m}_+)^\ast,{\bf n}_-^\ast)}u_{N_-\oplus\tau M_+[-1]}=v^{\Lambda({\bf m}_+^\ast,{^\ast{\bf n}_-})}u_{N_-\oplus\tau M_+[-1]}.$
Thus, we conclude that $u_{N_-}\star u_{\tau M_+[-1]}=v^{2\Lambda({^\ast{\bf n}_-},{\bf m}_+^\ast)+2\lr{{\bf m}_+,{{\bf n}_{\color{red}-}}}}u_{\tau M_+[-1]}\star u_{N_-}.$
Hence, we have
\begin{flalign*}
u_N\star u_{\tau M[-1]}=v^{a_0}u_{N_+}\star u_{\tau M_+[-1]}\star u_{N_-}\star u_{\tau M_-[-1]},
\end{flalign*}
where $a_0=-\Lambda({\bf m}_+^\ast,{\bf m}_-^\ast)-\Lambda({\bf n}_+^\ast,{\bf n}_-^\ast)-2\Lambda({{\bf m}_+^\ast},{\bf n}_-^\ast).$
Using Lemma \ref{lem:homomorphism+-}, we get
\begin{flalign*}
\mathscr{L}(u_N\star u_{\tau M[-1]})=v^{a_0}\mathscr{L}(u_{N_+}\star u_{\tau M_+[-1]})\star \mathscr{L}(u_{N_-}\star u_{\tau M_-[-1]}).
\end{flalign*}
By Lemma \ref{ylA.2}, in $\mathscr{D}\mathscr{H}_\Lambda^{{\rm cl}}(\A)$ we have \begin{flalign*}v^{-\Lambda({\bf m}^\ast,{\bf n}^\ast)}s(M,N)=v^{a'_0}s(M_+,N_+)\star s(M_-,N_-),\end{flalign*}
where $a'_0=a_0-\Lambda({\bf m}_+^\ast,{\bf n}_+^\ast)-\Lambda({\bf m}_-^\ast,{\bf n}_-^\ast)$. It is easy to see that
$a'_0+\Lambda({\bf m}^\ast,{\bf n}^\ast)=-\Lambda({\bf m}_+^\ast+{\bf n}_+^\ast,{\bf m}_-^\ast+{\bf n}_-^\ast)$. So, we finish the proof in this case.

(ii)~Suppose $M=M'\oplus P$ such that $P$ is the maximal projective direct summand of $M$. Recall that
$$s(M',N)=\sum\limits_{\begin{smallmatrix}[D],[A'],[I]\end{smallmatrix}}v^{\Lambda(({\bf m}'+{\bf n})^*,{{\bf a}'}^*)+\lr{{\bf m}'-{\bf a}',{\bf n}}}
|_D\Hom_{\A}(N,\tau M')_{\tau A'\oplus I}|u_{A'}\star u_{D\oplus I[-1]},$$
where $A'$ has no nonzero projective direct summands.  Thus,
\begin{flalign*}u_P\star s(M',N)&=\sum\limits_{\begin{smallmatrix}[D],[A'],[I]\end{smallmatrix}}v^{\Lambda(({\bf m}'+{\bf n})^*,{{\bf a}'}^*)+\lr{{\bf m}'-{\bf a}',{\bf n}}}
|_D\Hom_{\A}(N,\tau M')_{\tau A'\oplus I}|u_P\star u_{A'}\star u_{D\oplus I[-1]}\\
&=\sum\limits_{\begin{smallmatrix}[D],[A],[I]\end{smallmatrix}}v^{\Lambda(({\bf m}'+{\bf n})^*,{{\bf a}'}^*)+\lr{{\bf m}'-{\bf a}',{\bf n}}+\Lambda({\bf p}^\ast,{{\bf a}'}^\ast)}
|_D\Hom_{\A}(N,\tau M)_{\tau A\oplus I}|u_A\star u_{D\oplus I[-1]},\end{flalign*}
where each $A$ has the same maximal projective direct summand as $M$. It follows that
\begin{flalign}\label{gsa.3}
u_P\star s(M',N)=v^{-\Lambda({\bf m}^\ast+{\bf n}^\ast,{\bf p}^\ast)}s(M,N)=v^{-\Lambda({{\bf m}'}^\ast+{\bf n}^\ast,{\bf p}^\ast)}s(M,N).\end{flalign}
Write $M'=M'_+\oplus M'_-$ for some $M'_+\in\A_+$ and $M'_-\in\A_-$. Set $M_+=M'_+\oplus P$ and $M_-=M'_-$. Then $M=M_+\oplus M_-.$ By (i), we have
$$s(M',N)=v^{-\Lambda({{\bf m}'_+}^\ast+{\bf n}_+^\ast,{{{\bf m}'_-}^\ast}+{\bf n}_-^\ast)}s(M'_+,N_+)\star s(M'_-,N_-).$$
Using \eqref{gsa.3}, we obtain
\begin{flalign*}
s(M,N)&=v^{\Lambda({{\bf m}'}^\ast+{\bf n}^\ast,{\bf p}^\ast)}u_P\star s(M',N)\\
&=v^{\Lambda({{\bf m}'}^\ast+{\bf n}^\ast,{\bf p}^\ast)-\Lambda({{\bf m}'_+}^\ast+{\bf n}_+^\ast,{{{\bf m}'_-}^\ast}+{\bf n}_-^\ast)}
u_P\star s(M'_+,N_+)\star s(M'_-,N_-).\end{flalign*}
Using \eqref{gsa.3} again, we get
\begin{flalign*}
s(M,N)=v^{b_0}
s(M_+,N_+)\star s(M_-,N_-),\end{flalign*}
where $b_0=\Lambda({{\bf m}'}^\ast+{\bf n}^\ast,{\bf p}^\ast)-\Lambda({{\bf m}'_+}^\ast+{\bf n}_+^\ast,{{{\bf m}'_-}^\ast}+{\bf n}_-^\ast)
-\Lambda({{\bf m}'_+}^\ast+{\bf n}_+^\ast,{\bf p}^\ast).$ It is easy to see that
$b_0=-\Lambda({\bf m}_+^\ast+{\bf n}_+^\ast,{\bf m}_-^\ast+{\bf n}_-^\ast).$

Therefore, we complete the proof.
\end{proof}

\begin{proposition}\label{lxyuehua}
It holds that $\mathfrak{J}=\mathfrak{J}'$.
\end{proposition}
\begin{proof}
Clearly, $\mathfrak{J}'\subseteq\mathfrak{J}$. We only need to show that $$r(M,N)=u_{M\oplus N}-s(M,N)\in\mathfrak{J}'$$ for any $M,N\in\A$, i.e.
$r(M,N)=0$ in $\mathscr{D}\mathscr{H}_\Lambda^{{\rm cl}}(\A)$.

Write $M=M_+\oplus M_-$ and $N=N_+\oplus N_-$ for some $M_+,N_+\in\A_+$ and $M_-,N_-\in\A_-$. Since $\Ext^1_{\A}(M_+\oplus N_+,M_-\oplus N_-)=0$, we have
$$u_{M\oplus N}=v^{a_0}u_{M_+\oplus N_+}\star u_{M_-\oplus N_-},$$
where $a_0=-\Lambda({\bf m}^\ast_++{\bf n}^\ast_+,{\bf m}^\ast_-+{\bf n}^\ast_-)$. Thus, we get
\begin{flalign*}
r(M,N)&=v^{a_0}u_{M_+\oplus N_+}\star u_{M_-\oplus N_-}-s(M,N)\\
&=v^{a_0}u_{M_+\oplus N_+}\star u_{M_-\oplus N_-}-v^{a_0}s(M_+,N_+)\star u_{M_-\oplus N_-}+v^{a_0}s(M_+,N_+)\star u_{M_-\oplus N_-}\\
&\quad-v^{a_0}s(M_+,N_+)\star s(M_-,N_-)+v^{a_0}s(M_+,N_+)\star s(M_-,N_-)-s(M,N)\\
&=v^{a_0}r(M_+,N_+)\star u_{M_-\oplus N_-}+v^{a_0}s(M_+,N_+)\star r(M_-,N_-)\\&\quad+(v^{a_0}s(M_+,N_+)\star s(M_-,N_-)-s(M,N)).
\end{flalign*}
Hence, in $\mathscr{D}\mathscr{H}_\Lambda^{{\rm cl}}(\A)$ we have $r(M,N)=v^{a_0}s(M_+,N_+)\star s(M_-,N_-)-s(M,N).$
Using Lemma \ref{ylA.5}, we get that $r(M,N)=0$ in $\mathscr{D}\mathscr{H}_\Lambda^{{\rm cl}}(\A)$.
Therefore, we finish the proof.
\end{proof}


\section*{Declaration of AI Use}
The authors used AI tools for language editing and grammar
checking. Some of the ideas in
Sections~\ref{ss:exceptional-hall-subalgebra},
\ref{ss:realization-quantum-cluster-algebra},
and~\ref{ss:hall-algebra-acyclic-quiver} were developed
through discussions with ChatGPT. In particular, these
discussions contributed to the key ideas underlying the
formulation of Lemmas~\ref{lem:line-bundle-equality},
\ref{lem:regular-left-right}, and~\ref{lemmaxy}.
We wrote the proofs ourselves and take full responsibility for
the mathematical content of this paper.

\section*{Acknowledgments}
We are grateful to Professor Fan Xu for informing us of his ongoing joint
work with his collaborators on quantum cluster algebras associated with weighted projective
lines, especially they also have obtained $\mathcal{A}_{\mathbbl{\Lambda}}(\mathbb{X})=\mathcal{AH}_{\mathbbl{\Lambda}}(\mathbb{X})$ independently.
C. Fu was partially supported by the National Natural Science Foundation of China (Nos. 12471037, 12571040). H. Zhang was partially supported by the National Natural Science Foundation of China (No. 12271257) and the Natural Science Foundation of Jiangsu Province of China (No. BK20240137).

\end{document}